\documentclass[11pt,a4paper]{article}
\usepackage[T1]{fontenc}
\usepackage[a4paper,textwidth=155mm,textheight=236mm,centering,headsep=15pt]{geometry}
\usepackage{amsmath,amssymb,amsthm,mathtools}
\usepackage{lmodern}
\usepackage{microtype,xcolor,mathrsfs}
\usepackage{booktabs,tabularx,enumitem}
\usepackage{tocloft,needspace}
\setlist[enumerate]{leftmargin=*,topsep=4pt,itemsep=2pt,parsep=1pt}
\newcolumntype{Y}{>{\raggedright\arraybackslash}X}
\definecolor{navy}{RGB}{23,58,91}
\usepackage[colorlinks,linkcolor=navy,citecolor=navy,urlcolor=navy,bookmarksnumbered]{hyperref}
\hypersetup{pdftitle={Nested critical point theory},pdfauthor={Yuxuan Qin and Yong Li}}
\usepackage{bookmark}
\newcommand{\resultmark}[1]{\bookmark[level=3,dest=\csname @currentHref\endcsname]{\thethm\space #1}}
\numberwithin{equation}{section}
\mathtoolsset{showonlyrefs=true}
\newtheorem{thm}{Theorem}[section]
\newtheorem{prop}[thm]{Proposition}
\newtheorem{lem}[thm]{Lemma}
\newtheorem{cor}[thm]{Corollary}
\theoremstyle{definition}
\newtheorem{assum}[thm]{Assumption}
\newtheorem{defn}[thm]{Definition}
\theoremstyle{remark}
\newtheorem{rem}[thm]{Remark}
\newcommand{\step}[2]{\par\addvspace{.52\baselineskip}\noindent
  \textbf{Step #1.}\enspace\textit{#2.}\enspace\ignorespaces}
\newcommand{\R}{\mathbb R}
\newcommand{\T}{\mathbb T}
\newcommand{\Z}{\mathbb Z}
\newcommand{\C}{\mathbb C}
\newcommand{\ii}{\mathrm i}
\newcommand{\dd}{\,\mathrm d}
\newcommand{\doi}[1]{\href{https://doi.org/#1}{doi:\nolinkurl{#1}}}
\DeclareMathOperator{\Lip}{Lip}
\newcommand{\N}{\mathbb{N}}
\newcommand{\Id}{\mathrm{Id}}
\newcommand{\dist}{\mathrm{dist}}

\newcommand{\Xalg}{X_{\mathrm{alg}}}
\newcommand{\Ueff}{U_{\infty}^{\mathrm{eff}}}
\newcommand{\norm}[1]{\lVert #1\rVert}
\newcommand{\abs}[1]{\lvert #1\rvert}

\newcommand{\dJinf}{D_{\infty}J}

\newcommand{\PS}{\mathrm{PS}}
\DeclareMathOperator{\cat}{cat}
\DeclareMathOperator{\ind}{ind}

\allowdisplaybreaks[2]

\begin{document}

\pdfbookmark[0]{Abstract}{abs}
\begin{center}
{\LARGE\bfseries Nested critical point theory\par}
\medskip
{\large Yuxuan Qin\textsuperscript{1} and Yong Li\textsuperscript{2}\par}
\smallskip
{\footnotesize
\textsuperscript{1}School of Mathematics and Statistics, Northeast Normal University, Changchun, 130024, P.R. China\\
\href{mailto:yxqin888@nenu.edu.cn}{\nolinkurl{yxqin888@nenu.edu.cn}}\\[3pt]
\textsuperscript{2}School of Mathematics, Jilin University, Changchun, 130012, P.R. China\\
\href{mailto:liyong@jlu.edu.cn}{\nolinkurl{liyong@jlu.edu.cn}}\par}
\end{center}

\begin{abstract}
\noindent
We establish a critical point theory for $C^1$ functionals on nested
scales of Banach spaces with loss of regularity. We select almost
critical points independently at each level. On prescribed regions we
choose weights $Q_n$ so that $Q_n(u)\|J_n'(u)\|$ bounds both the
norm of the correction between levels and the auxiliary residual.
We formulate the compactness requirement in the weighted
Palais--Smale condition in terms of finite coverings. Under this
condition at $c$, every sequence in these regions with $J_n(u_n)\to c$
and $Q_n(u_n)\|J_n'(u_n)\|\to0$ has a subsequence converging strongly
in a common ambient space. If the first variations are weakly
compatible, every such limit is a limiting critical point.
We prove mountain-pass and linking theorems and, for numerical
weights, distinguish the sharp thresholds for subsequential
compactness and for the existence of a common compactness control.
Under the weighted Palais--Smale condition and the corresponding
deformation and topological hypotheses, we obtain lower bounds for the
category, genus and $\T^d$-equivariant cohomological index of the
limiting critical set at coalescing minimax levels.
We also treat selection from finitely many action
values, degenerate Nehari fibers, and deformations and iterations
between levels. \textcolor{black}{To our knowledge, this is the first critical point
theory on nested Banach scales developed to address small-divisor
problems and to establish the existence of quasiperiodic solutions
in the presence of a loss of regularity.}
\end{abstract}



\bigskip
\pdfbookmark[0]{Principal results}{results}
\noindent{\large\bfseries Principal results}\par
\smallskip
\begingroup
\small
\renewcommand{\arraystretch}{1.14}
\newcommand{\resline}[3]{\hyperref[#1]{#2~\ref*{#1}}&#3&\pageref{#1}\\}
\noindent\begin{tabularx}{\linewidth}{@{}lYr@{}}
\toprule
Result & Statement & Page\\
\midrule
\resline{thm:weighted-PS-compactness}{Theorem}{Compactness, limiting critical points and localization}
\resline{thm:quantitative-deformation}{Theorem}{Quantitative deformation at a fixed level}
\resline{thm:finite-layer-deformation}{Theorem}{Energy decrease over finitely many levels}
\resline{thm:infinite-layer-deformation}{Theorem}{Convergence and energy decrease along an infinite sequence}
\resline{thm:cont-deformation}{Theorem}{Continuous deformation between levels}
\resline{thm:weighted-mountain-pass}{Theorem}{Mountain pass on a nested scale}
\resline{thm:abstract-existence}{Theorem}{From limiting critical points to analytic quasiperiodic solutions}
\resline{thm:weighted-linking}{Theorem}{Linking on a nested scale}
\resline{thm:ls-multiplicity}{Theorem}{Category of the limiting critical set}
\resline{thm:genus-critical}{Theorem}{Genus of the limiting critical set}
\resline{thm:equivariant-critical}{Theorem}{Multiplicity under a torus action}
\resline{thm:abstract-kam}{Theorem}{Convergence of iterates with summable corrections}
\resline{fr:endpoint}{Theorem}{Two thresholds for weighted compactness}
\resline{osc:thm}{Theorem}{Independent selection from finitely many action values}
\resline{ne:reg}{Theorem}{Selection on natural constraints at successive levels}
\resline{nfib:thm:lift}{Theorem}{Simultaneous derivative estimates near a fiber maximum}
\resline{nfib:thm:transfer}{Theorem}{Full derivative bounds for a degenerate Nehari reduction}
\bottomrule
\end{tabularx}
\endgroup
\clearpage

\setcounter{tocdepth}{1}
\pdfbookmark[0]{Contents}{contents}
\tableofcontents
\bookmarksetup{depth=3,startatroot}

\section{Introduction}\label{sec:introduction}

The existence and multiplicity of solutions to nonlinear differential
equations are central problems in nonlinear analysis. For equations
with a variational structure, classical critical point theory addresses
these problems on a fixed Banach space by combining minimax principles,
the Palais--Smale condition and topological indices
\cite{AmbrosettiRabinowitz1973,BenciRabinowitz1979,FadellRabinowitz1978,Palais1966,PalaisSmale1964}.

A fundamental difficulty arises when solving the linearized equation
entails a loss of regularity. In the study of quasiperiodic solutions
of Hamiltonian systems and partial differential equations, small
divisors can lead to a loss of derivatives or a reduction in the
radius of analyticity when one solves a linearized or cohomological
equation. The norm of the correction operator may grow without
bound as the reduction in radius tends to zero. Such losses occur
in KAM and Nash--Moser theory~\cite{Hamilton1982,KuksinPoschel1996,Zehnder1975}
and in local surjectivity theorems with loss of derivatives~\cite{Ekeland2011,EkelandSere2021}.

How can one retain the variational methods of classical critical
point theory in the presence of such losses? In particular, when can one prove
existence and multiplicity of critical points if the relevant
estimates hold only on a scale of spaces?

In this paper we establish a nested critical point theory for
$C^1$ functionals $J_n$ on a scale of Banach spaces
\[
 X_1\hookrightarrow X_2\hookrightarrow\cdots .
\]
Since $\|J_n'(u_n)\|_{X_n^*}\to0$ alone need not force the
corrections between levels to vanish, we choose a weight $Q_n$ to
account for the loss at level $n$. For minimax values $c_n\to c$,
we seek points $u_n$ independently at each level in regions where
$Q_n\|J_n'\|$ controls the correction norm and the auxiliary residual.
We require
\[
 J_n(u_n)-c_n\to0,\qquad Q_n(u_n)\|J_n'(u_n)\|_{X_n^*}\to0 .
\]

\Needspace{6\baselineskip}
Under weighted compactness and compatibility of first variations
and functional values, every such sequence has a subsequence
converging strongly in a common Banach space $Z$ to a limiting
critical point of energy $c$.
When minimax values coalesce only in the limit, we compare
the gaps at each level with the growth of $Q_n$.
To our knowledge, no previous critical point theory on nested Banach scales has used the same level-dependent weights to control corrections between levels and to derive multiplicity bounds for the limiting critical set.

\subsection{Relation to earlier work}

In the mountain-pass theorem of Ambrosetti and Rabinowitz
\cite{AmbrosettiRabinowitz1973} and the linking theorem of Benci and
Rabinowitz \cite{BenciRabinowitz1979}, the geometry determines a
minimax value on a fixed space. The Palais--Smale condition
\cite{PalaisSmale1964} ensures convergence of a subsequence of
almost critical points at that value.
For a class of constrained problems, Borthwick, Chang, Jeanjean and Soave~\cite{BorthwickEtAl2024} obtained bounded Palais--Smale sequences
for almost every parameter, with approximate Morse index bounded
by the dimension of the minimax family.

When the functional varies, one must also relate critical points
of the approximating functionals to the limiting problem.
Karpukhin and Stern \cite{KarpukhinStern2024} obtained harmonic
maps by a minimax construction for Ginzburg--Landau energies.
Karpukhin, Kusner, McGrath and Stern \cite{KarpukhinEtAl2026}
used equivariant eigenvalue optimization to construct embedded
minimal surfaces in $\mathbb S^3$ and free boundary minimal surfaces
in $\mathbb B^3$. By compact approximation, Song \cite{Song2023}
realized the widths of certain manifolds with cylindrical ends as
sums of areas of closed minimal hypersurfaces counted with multiplicity.
In our setting the loss in the linearized equation affects the choice
of almost critical points even before one passes to the limit.

In the Cerami condition the derivative norm is multiplied by
$1+\|u\|$. Corvellec \cite[Theorem~4.1 and Remark~4.4]{Corvellec1999}
showed how a change of metric incorporates this weight into the
weak slope. On a nested scale the norms of the correction operators can
grow even along sequences bounded in $Z$. We therefore allow the
weight to depend explicitly on the level.

Beauchemin and Frigon \cite{BeaucheminFrigon2010} recall the
limit relative category introduced by Fournier, Lupo, Ramos and
Willem. In their Galerkin deformation condition
\cite[Definition~6.5]{BeaucheminFrigon2010}, once a neighborhood
of the critical set is fixed, one can choose a common positive
bandwidth for all sufficiently large levels. For the scaled eigenvalue problem of Mercuri and
Perera \cite{MercuriPerera2026}, coincidence of $m$ consecutive
minimax eigenvalues implies that the corresponding set of normalized
eigenfunctions has $\Z_2$-cohomological index at least $m$.
When the values coalesce only in the limit, we can work with
shrinking energy bands. We choose them to contain the relevant
minimax values while keeping the displacement under the deformation
small in $Z$.

In KAM and Nash--Moser iteration the loss enters the estimates for
successive corrections \cite{Zehnder1975,Hamilton1982,KuksinPoschel1996}.
Salamon and Zehnder \cite{SalamonZehnder1989} studied invariant
tori through the Lagrange equations in configuration space.
For finite Fermi--Pasta--Ulam chains with fixed endpoints, Henrici
and Kappeler \cite[pp.~1029--1030, \S5]{HenriciKappeler2009}
verified the nondegeneracy needed for KAM theory near equilibrium
under conditions on the interaction potential. Bianchini, Franzoi,
Montalto and Terracina \cite{BianchiniEtAl2025} used Fourier
smoothing in a Nash--Moser iteration to overcome a loss of derivatives
in constructing large-amplitude quasiperiodic traveling waves
in forced rotating fluids. For completely resonant wave equations,
Berti and Bolle \cite{BertiBolle2008} reduced the search for periodic
solutions to a finite-dimensional variational problem on a Cantor set
of frequencies.

For local surjectivity problems with loss of derivatives, Ekeland
\cite{Ekeland2011} used a variational principle on graded Fr\'echet
spaces, while Ekeland and S\'er\'e \cite{EkelandSere2021} solved
successive Galerkin problems by a topological argument. In our
minimax problems the geometry prescribes the energy to be
approximated. The freedom to select points independently lets us
adjust the derivative bound at that energy to the loss at each level.

\subsection{Setting and the weighted Palais--Smale principle}

Let $Z$ and $X_n$, $n\ge1$, be real Banach spaces. Suppose that the
continuous linear injections $i_n:X_n\to X_{n+1}$ and $j_n:X_n\to Z$ satisfy
\[
 \|i_nu\|_{n+1}\le\|u\|_n,\qquad j_{n+1}i_n=j_n,\qquad
 \sup_n\|j_n\|<\infty .
\]
Let $J_n\in C^1(U_n,\R)$, where $U_n$ is open in $X_n$, and let
$C_n\subset B_n\subset A_n\subset U_n$ be as in
Assumption~\ref{ass:structure-abstract-weighted-regions}, with $C_n$
closed in $X_n$. For $u\in C_n$ and a bounded
linear correction operator $G_n(u):X_n^*\to X_{n+1}$, put
\[
 \mu_n(u)=\|J_n'(u)\|_{X_n^*},\qquad
 \nu_n(u)=\|G_n(u)J_n'(u)\|_{n+1}.
\]
Let $\sigma_n:C_n\to[0,\infty)$ be an auxiliary quantity, such as
the norm of a projected residual. Suppose that $\sigma_n\le\kappa_n\mu_n$ on
$\Omega_n\subset C_n$, with $\kappa_n\ge1$. Choose
$Q_n:C_n\to[1,\infty)$ so that
$Q_n(u)\ge1+\|G_n(u)\|+\kappa_n$ on $\Omega_n$ and set
$\Theta_n=Q_n\mu_n+\nu_n+\sigma_n$ on $C_n$. On $\Omega_n$,
Lemma~\ref{lem:weight-controls-all} yields
\[
 \mu_n+\nu_n+\sigma_n\le Q_n\mu_n,\qquad
 Q_n\mu_n\le\Theta_n\le(2Q_n-1)\mu_n .
\]

Since the points are selected independently, the correction
$-G_n(u_n)J_n'(u_n)$ need not equal $u_{n+1}-i_nu_n$.
Even summable correction norms need not make $(j_nu_n)$ a Cauchy
sequence. We therefore ask which sequences admit a strongly
convergent subsequence in $Z$.

A weighted Palais--Smale sequence at $c$ consists of $u_j\in C_{n_j}$
with $n_j\to\infty$, $J_{n_j}(u_j)\to c$ and $\Theta_{n_j}(u_j)\to0$.
Fix auxiliary functions $T_n:U_n\to[0,+\infty]$. We require
$\sup_j T_{n_j}(u_j)<\infty$ along every such sequence. This bound
specifies the class of sequences on which we compare first variations
and functional values. For compactness we require that for each
$\varepsilon>0$ there be an integer $m$ such that finitely many
open $\varepsilon$-balls in $Z$ cover
\[
 \bigcup_{n\ge m}j_n\{u\in C_n:|J_n(u)-c|+\Theta_n(u)\le 1/m\}.
\]
The integer $m$ may depend on $\varepsilon$. These two requirements
constitute $(\PS)^Q_c$. Restricting both to $\Omega_n\subset C_n$
defines $(\PS)^Q_c(\{\Omega_n\})$
(Definitions~\ref{def:PSQ} and~\ref{def:local-PSQ}).

One way to verify the covering condition is to combine the bound
along each sequence with relative compactness of
\[
 \bigcup_{n\ge1} j_n\{u\in U_n:T_n(u)\le A\}
 \quad\text{in }Z\quad(A>0)
\]
(Definition~\ref{def:tame} and Lemma~\ref{lem:tame-subseq}).
For instance, on the analytic spaces $B_{\rho_n}$ the bound
$\|u\|_{\rho_n}\le A$ controls the Fourier tails uniformly in
$Z=B_{\rho_*}$ when $\rho_n\downarrow\rho_\infty>\rho_*>0$
(Lemma~\ref{lem:analytic-scale-compactness}).

\smallskip
\noindent\emph{Weighted nested Palais--Smale principle
(Theorem~\ref{thm:weighted-PS-compactness}).}
Let $\Xalg=\bigcup_{m\ge1}j_m(X_m)$. Assume the local weighted
condition at $c$ and weak compatibility of the first variations
for the same auxiliary functions $T_n$
(Assumption~\ref{ass:limit-framework}).
Every weighted Palais--Smale sequence at $c$ in the regions
$\Omega_n$ then admits a subsequence, still denoted by $u_j$, and
a point $u\in U_\infty$ such that
\[
 j_{n_j}u_j\to u\quad\text{strongly in }Z,\qquad
 \dJinf(u)[\phi]=0\quad(\phi\in\Xalg).
\]
Since $\Xalg$ is dense in the test space $\mathcal D$, the zero
functional $\dJinf(u)$ on $\Xalg$ extends uniquely to the zero
functional on $\mathcal D$. Under Assumption~\ref{ass:el-identify},
$u$ is therefore a weak solution of the limiting equation.
If the functional values are compatible, then $J_\infty(u)=c$.
Under the global condition $(\PS)^Q_c$ the set $K_c^\infty$ of
all such limits from $C_n$ is compact. Given any open neighborhood
of $K_c^\infty$, the images of all points in $C_n$ with
$|J_n-c|+\Theta_n$ sufficiently small lie in this neighborhood
for all sufficiently large $n$.

\subsection{Main theorems}

\begin{enumerate}[label=\textup{(\roman*)},leftmargin=*]
\item \emph{Minimax values and analytic quasiperiodic solutions.}
Theorems~\ref{thm:weighted-mountain-pass} and~\ref{thm:weighted-linking}
concern the case in which the mountain-pass or linking values $c_n$
converge to $c$. In the mountain-pass
case we construct almost critical points near the images of nearly
optimal paths. For linking we require points in the prescribed
regions with $|J_n(u_n)-c_n|\le2\lambda_n$ and
$\mu_n(u_n)\le\lambda_n$. Lemma~\ref{lem:linking-selection}
shows how to select them near the image of a nearly optimal map.
In both cases we choose $\lambda_n>0$ so that
$C_{Q,n}\lambda_n\to0$, where $C_{Q,n}$ bounds $Q_n$ on the
region of selection.
Under the local weighted Palais--Smale condition and weak
compatibility, Theorem~\ref{thm:weighted-PS-compactness} yields a
subsequence converging in $Z$ to a limiting critical point $u$.
If the functional values are compatible, then $J_\infty(u)=c$.

Let $U$ be a $2\pi$-periodic representative of the limiting weak
solution, analytic in a strip of positive width. If the substitution
$v(x)=U(\Omega x+\theta_0)$ takes weak solutions of the phase
equation to solutions of the original equation on $\R^p$, then $v$
is analytic and quasiperiodic (Theorem~\ref{thm:abstract-existence}).
If the functional values are compatible and $c$ differs from
the energy of every trivial solution, then $v$ is nontrivial.
For $p=1$, $v$ has no nonzero period if and only if its frequency
module has rank at least two.

\item \emph{Multiplicity when minimax values coalesce.}
Suppose that $r+1$ consecutive minimax values tend to $c$.
Let $a_n$ be the midpoint of the extreme values and $g_n$ their
difference. For $\varepsilon_n>0$ let $M_n\ge1$ bound $Q_n$ on
$E_n=\{|J_n-a_n|\le2\varepsilon_n\}$. We require
\[
 0\le g_n\le\varepsilon_n,\qquad M_n\varepsilon_n\to0 .
\]
Assume $(\PS)^Q_c$ and suppose that $E_n\subset\Omega_n\subset C_n$,
with the control conditions of Definition~\ref{def:weight} on
$\Omega_n$. Under the
homotopy hypothesis of Theorem~\ref{thm:ls-multiplicity}, the
Lusternik--Schnirelmann category of $K_c^\infty$ relative to the open set $M\subset Z$ is at least $r+1$. For even functionals, Theorem~\ref{thm:genus-critical}
yields the same bound for the Krasnosel'skii genus when the symmetry
hypotheses hold and $0\notin K_c^\infty$.

Under the equivariance hypotheses of Theorem~\ref{thm:equivariant-critical},
the bound holds for the numerical $\T^d$-equivariant cohomological
index derived from the Fadell--Husseini ideal \cite{FH88}.
If $r\ge1$ and all stabilizers on $K_c^\infty$ are finite,
there are infinitely many distinct $d$-dimensional critical orbits.
For translations on $\T^d$, the stabilizer is finite precisely when
the Fourier support generates a subgroup of rank $d$ in $\Z^d$
(Proposition~\ref{prop:torus-finite-stabilizers}).

\item \emph{Two thresholds for weighted compactness.}
Let $s_n\ge1$ be such that bounded energies and
$s_{n_j}\mu_{n_j}(u_j)\to0$ imply subsequential compactness in $Z$
for $u_j\in\Omega_{n_j}$ with $n_j\to\infty$. At $c$ assume the
existence of sequences with no convergent subsequence as in
Theorem~\ref{fr:endpoint}\textup{(ii)}, with $a_n=s_n$.
For numerical weights satisfying Definition~\ref{def:weight} on
$\Omega_n$, the covering condition at $c$ holds if and only if
$\liminf_{n\to\infty}Q_n/s_n>0$. If, at each fixed level, the images
of the sublevel sets of $|J_n|+Q_n\mu_n$ in $\Omega_n$ are relatively
compact in $Z$, the threshold for a common compactness control at
$c$ is $Q_n/s_n\to\infty$
(Proposition~\ref{fr:level} and Theorem~\ref{fr:endpoint}).
Theorem~\ref{fr:slow} relates the two properties by enlarging the weights.

If numerical weights satisfy the covering condition and
$Q_ng_n\to0$ for a prescribed sequence of minimax gaps $g_n$,
Corollary~\ref{fr:weight-gap} shows that we can increase the weights
so that $Q_n/s_n\to\infty$ while keeping $Q_ng_n\to0$.

\item \emph{Selection from action values and on natural constraints.}
Under the homotopy and Hessian bounds of Theorem~\ref{osc:thm},
finitely many values of the action, each known to within
$\frac{h_n\delta_n}{16}$, suffice to select $v_n$ with
$3\delta_n\le\mu_n(v_n)\le7\delta_n$ at finite-dimensional levels.
On a regular natural constraint, Theorem~\ref{ne:reg} bounds the
full derivative in terms of the constrained derivative and the
norm of a projection onto the tangent space.

For a generalized Nehari reduction see Szulkin and Weth
\cite{SzulkinWeth2009}. At a degenerate fiber maximum the matrix
defining the projection may be singular. For fibers with degenerate or
multiple maximizers, Theorems~\ref{nfib:thm:lift}
and~\ref{nfib:thm:transfer} bound the full derivative at a single
near-maximizer. The argument uses an interior near-maximizer, a
bound on the concavity deficit and H\"older estimates on the partial
derivatives. No mixed derivative estimates are needed.
\end{enumerate}

In the Euler scheme, embedding a point in the next space may
increase its energy by as much as $r_n$. Adding the remaining sum
of these errors makes the shifted energy nonincreasing. In both
Theorems~\ref{thm:finite-layer-deformation} and~\ref{thm:infinite-layer-deformation},
it suffices that the decrease over finitely many steps cover the
width of the energy band and the total error. On a continuous scale,
Theorem~\ref{thm:cont-deformation} estimates how far the shifted energy can exceed
the target level and controls dependence
on the initial data by Gronwall's inequality. For admissible
iterates $u_{n+1}=i_nu_n-K_n(u_n)E_n(u_n)$, summable corrections
ensure convergence in $Z$. If the residuals tend to zero and
Assumption~\ref{ass:limit-equation} holds, the limit belongs to
$D(E_\infty)$ and satisfies $E_\infty(u_\infty)=0$ (Theorem~\ref{thm:abstract-kam} and
Corollary~\ref{rem:kam-convergence}).

\subsection{Method of proof}

\noindent\emph{Selection at a fixed level.}
The bound on $Q_n$ depends on the region of deformation. In the
mountain-pass argument we therefore choose a nearly optimal path,
its closed $3\delta_n$-neighborhood and the parameters
$\varepsilon_n,\delta_n$ together. Unless some point in this region
satisfies
\[
 |J_n(u_n)-c_n|\le2\varepsilon_n,\qquad
 \mu_n(u_n)\le\lambda_n=\frac{4\varepsilon_n}{\delta_n},
\]
the deformation in Theorem~\ref{thm:quantitative-deformation} lowers
the maximum along the path below $c_n$, contradicting the definition of $c_n$.
On a regular natural constraint we apply Ekeland's variational
principle \cite{Ekeland} on a complete sublevel, choosing the
derivative bound to compensate for the projection norm and the
weight. For selection from action values we use finite differences.

\smallskip
\noindent\emph{Deformation across a shrinking energy band.}
For existence we pass to the limit along a subsequence of the selected
points. To localize the deformation we need compactness for every
weighted Palais--Smale sequence at $c$.
Theorem~\ref{thm:weighted-PS-compactness}\textup{(iii)} localizes
the points with small $\Theta_n$ near $K_c^\infty$. If
$K_c^\infty\ne\varnothing$ and $\rho>0$, then on the part of $E_n$
at distance at least $\frac{\rho}{2}$ from $K_c^\infty$ in $Z$,
\[
 \Theta_n>\lambda,\qquad \mu_n>\frac{\lambda}{3M_n}
\]
for some $\lambda>0$ and all large $n$
(Lemma~\ref{lem:ps-neighborhood-localization}).
If $J_n(u)\le a_n+\varepsilon_n$ and
$\dist_Z(j_nu,K_c^\infty)\ge2\rho$, the flow brings $u$ into
$J_n^{a_n-\varepsilon_n}$ by time $12M_n\varepsilon_n/\lambda$.
Its displacement in $Z$ is $O(M_n\varepsilon_n)$
(Lemma~\ref{lem:localized-topological-deformation}).

Take a nearly optimal set $A$ for the $(k+r)$th minimax value as
in Lemma~\ref{lem:topological-multiplicity-contradiction}.
Put $q_n(u)=\dist_Z(j_nu,K_c^\infty)$. If both
$A\cap\{q_n\le2\rho\}$ and $A\cap\{q_n\ge2\rho\}$ are admissible,
the deformation carries the latter set below the $k$th minimax
value. Its index is therefore at most $k-1$. By subadditivity,
$A\cap\{q_n\le2\rho\}$ has index at least $r+1$.

\smallskip
\noindent\emph{Criticality of the limit.}
For each $\varepsilon>0$, finitely many $\varepsilon$-balls
cover the images of all but finitely many terms of the selected
sequence. Thus the images form a totally bounded set in $Z$.
Completeness yields a subsequence with $j_{n_j}u_j\to u$ in $Z$.
The bound on $T_{n_j}(u_j)$ places $u$ in $U_\infty$.
For fixed $v\in X_m$ and $n_j\ge m$,
\[
 |J_{n_j}'(u_j)[i_{m,n_j}v]|
 \le\mu_{n_j}(u_j)\|v\|_m\longrightarrow0 .
\]
Weak compatibility implies $\dJinf(u)[j_mv]=0$. This argument
requires no comparison of dual norms across levels and no inverse
Hessian (Remark~\ref{rem:existence-without-hessian}).
For admissible Euler iterates, summable step sizes and vector fields
of norm at most one imply convergence of the whole sequence in $Z$
(Theorem~\ref{thm:infinite-cauchy}).

\Needspace{11\baselineskip}
\subsection{Applications and organization of the paper}\label{subsec:motivation}

In three completed companion papers, this framework is applied to
construct analytic invariant tori in the $N$-body problem (including
a spatial nine-body Solar System model), spatially quasiperiodic
solutions of semilinear elliptic equations, and exponentially
localized invariant $r$-tori ($r \ge 2$) in the infinite homogeneous
Klein--Gordon chain.

\begin{itemize}[leftmargin=*,topsep=4pt,itemsep=2pt,parsep=1pt]
\item For the spatial Newtonian $N$-body problem with $N\ge3$
and arbitrary positive masses, we construct infinitely many pairwise
disjoint collision-free analytic invariant tori. In the spatial
nine-body model of the Solar System, every prescribed
$23$-dimensional Diophantine frequency vector is realized on
infinitely many such tori. The $36$ mutual distances have joint
frequency rank $22$.

\item For semilinear elliptic equations with a real analytic periodic
potential and a nonresonant frequency matrix, we obtain spatially
quasiperiodic solutions near a nondegenerate maximum of the averaged
potential. For all sufficiently small positive coupling parameters
the phase equation has a locally unique analytic solution near that
maximum.

\item For the infinite homogeneous Klein--Gordon chain we construct
exponentially localized invariant $r$-tori carrying quasiperiodic
breathers with $r$ independent frequencies for every finite $r\ge2$.
The smooth uniformly convex on-site potential and the coupling
interval $0<\alpha<\alpha_*$ are the same for all $r$. This result
addresses the Aubry--MacKay conjecture on quasiperiodic breathers
for this chain. MacKay and Aubry~\cite{MA} proved the existence of
periodic breathers. For the quasiperiodic problem raised by
Aubry~\cite{Aubry1995}, Yuan~\cite{Yuan2002} treated weakly coupled
oscillators whose linearization has no continuous spectrum.
\end{itemize}

\smallskip
\noindent The paper is organized as follows.
Sections~\ref{sec:1}--\ref{sec:4} introduce the scales, compactness
controls, limiting first variations and correction estimates.
Section~\ref{sec:5} proves the weighted Palais--Smale principle
and localizes almost critical points near the limiting critical set.
Sections~\ref{sec:6} and~\ref{sec:7} treat discrete and continuous
deformations. Sections~\ref{sec:8}--\ref{sec:10} contain the minimax
and multiplicity theorems. Section~\ref{sec:11} studies iterations
with summable corrections. Section~\ref{sect:ne} relates the
compactness thresholds to the gaps between minimax values and treats
selection from action values and on Nehari constraints.

\smallskip
\noindent\emph{Notation.} The symbols $a_n$, $M_n$ and $R_n$ are
local to each argument. For instance, $a_n$ bounds a correction
operator in Section~\ref{sec:4}, denotes the midpoint of an energy
band in Section~\ref{sec:10} and sets the scale for the two
thresholds in Theorem~\ref{fr:endpoint}.

\Needspace{10\baselineskip}

\section{Nested scales of spaces and the common ambient space}\label{sec:1}

In a fixed Banach or Hilbert space $X$, a variational argument for the existence of a critical point of $J\in C^1(X,\R)$ usually proceeds in two steps.
In the first step, one uses minimization or a minimax argument to construct a sequence satisfying
\[
 J(u_j)\to c,\qquad \norm{J'(u_j)}_{X^*}\to0.
\]
Compactness then allows one to extract a subsequence converging to some $u\in X$.
By continuity, $J'(u)=0$ and $J(u)=c$.

A loss of regularity, as in KAM or Nash--Moser iteration \cite{Hamilton1982,Zehnder1975,KuksinPoschel1996}, complicates this argument. The approximate solution, the residual and the correction may belong to different spaces. We order the spaces so that passing to the next level allows a loss of regularity or a decrease in the width of analyticity.

\subsection{Nested scales of Banach spaces}

\begin{defn}\label{def:scale}
A family
\[
X=\{(X_n,\norm{\cdot}_n),\, i_n:X_n\to X_{n+1}\}_{n\ge 1}
\]
is called a \textbf{nested scale of Banach spaces} if
\begin{enumerate}[label=(S\arabic*),leftmargin=2.8em]
\item each $X_n$ is a real Banach space;
\item each $i_n:X_n\to X_{n+1}$ is a continuous injective linear map;
\item for every $u\in X_n$, we have
\[
\norm{i_n u}_{n+1}\le \norm{u}_n.
\]
\end{enumerate}
If each $X_n$ is a Hilbert space, then $X$ is called a nested scale of Hilbert spaces.
\end{defn}

Thus we work with a discrete Banach scale whose embeddings do not increase norms. The estimates on operators between levels determine the size of the loss. When the index records the width of analyticity, we speak of \textbf{scales of analytic function spaces}.

For $m\le n$, write
\[
i_{m,n}:=i_{n-1}\circ\cdots\circ i_m\quad(m<n),\qquad i_{n,n}:=\Id_{X_n}.
\]

\begin{lem}\label{lem:norm-decay}
If $m\le n$ and $u\in X_m$, then
\[
\norm{i_{m,n}u}_n\le \norm{u}_m.
\]
\end{lem}

\begin{proof}
For $m=n$ the map is the identity. For $m<n$ we apply \textup{(S3)} successively to obtain
\[
\norm{i_{m,n}u}_n\le \norm{i_{m,n-1}u}_{n-1}\le\cdots\le \norm{u}_m. \qedhere
\]
\end{proof}

\begin{rem}\label{rem:analytic-scale}
Suppose that $X_\rho$ is a scale indexed by a regularity parameter $\rho$, with
\[
 X_\rho\hookrightarrow X_{\rho'},\qquad
 \norm{u}_{\rho'}\le\norm{u}_\rho\quad(\rho'<\rho).
\]
Given $\rho_1>\rho_2>\cdots>\rho_*>0$, put $X_n=X_{\rho_n}$.
As $n$ increases, the inclusions $X_n\hookrightarrow X_{n+1}$ run in the direction of decreasing regularity.
When $\rho$ denotes the width of a strip of analyticity, the loss of width at this step is $\rho_n-\rho_{n+1}$.
\end{rem}

\begin{rem}\label{rem:scale-norm-use}
The inequality in Definition~\ref{def:scale} compares $u$ in the norm of $X_n$ with its image $i_nu$ in the norm of $X_{n+1}$.
It imposes no relation between independently chosen points
$u_n\in X_n$ and $u_{n+1}\in X_{n+1}$.
In particular, for every $\ell\in X_n^*$ and every fixed $v\in X_m$, $m\le n$, we have
\begin{equation}\label{eq:fixed-direction-control}
 |\ell[i_{m,n}v]|
 \le\|\ell\|_{X_n^*}\|i_{m,n}v\|_n
 \le\|\ell\|_{X_n^*}\|v\|_m.
\end{equation}
The factor $\|v\|_m$ is independent of $n$. In
Theorem~\ref{thm:weighted-PS-compactness}\textup{(i)} we use this
estimate to prove that the limit is critical. The mountain-pass,
linking and multiplicity theorems combine that result with
deformations carried out in a single $X_n$.

The dual map $i_n^*:X_{n+1}^*\to X_n^*$ acts in the opposite direction and satisfies
$\|i_n^*\ell\|_{X_n^*}\le\|\ell\|_{X_{n+1}^*}$.
On any open set where $J_n=J_{n+1}\circ i_n$, the chain rule yields
\[
 J_n'(u)=i_n^*J_{n+1}'(i_nu),\qquad
 \mu_n(u)\le\mu_{n+1}(i_nu).
\]
This comparison concerns a point and its image. The reverse inequality need not hold.
The norm of the correction between levels,
\[
 \nu_n(u)=\|G_n(u)J_n'(u)\|_{n+1},
\]
also need not coincide with the derivative norm at the next level.
\end{rem}

\subsection{The common ambient space and the union of the level spaces}

Points at different levels are compared through their images in a common space.

\begin{defn}\label{def:carrier}
Suppose that there exist a Banach space $(Z,\norm{\cdot}_Z)$, a constant $C_Z>0$, and a family of continuous injective linear maps
\[
j_n:X_n\to Z,\qquad n\ge 1,
\]
that satisfy the following two conditions.
\begin{enumerate}[label=(\roman*),leftmargin=2.5em]
\item For every $n\ge 1$ and $u\in X_n$,
\begin{equation}\label{eq:carrier-norm}
\norm{j_n u}_Z\le C_Z\norm{u}_n;
\end{equation}
\item The maps $i_n$ and $j_n$ are compatible in the sense that
\begin{equation}\label{eq:carrier-compat}
j_{n+1}\bigl(i_n(u)\bigr)=j_n(u),\qquad \forall\, u\in X_n,\ n\ge 1.
\end{equation}
\end{enumerate}
Then $Z$ is called a \textbf{common ambient space}, and $j_n$ is called the \textbf{embedding} of level $n$ into $Z$.
\end{defn}

\begin{defn}\label{def:alg-union}
It follows immediately from \eqref{eq:carrier-compat} that
\[
j_n(X_n)\subset j_{n+1}(X_{n+1})\subset Z,\qquad n\ge 1.
\]
We therefore define
\[
\Xalg:=\bigcup_{n\ge 1} j_n(X_n)\subset Z,
\]
and call it the \textbf{union of the level spaces} (their algebraic inductive limit).
\end{defn}

\begin{rem}\label{rem:identify}
In view of the inclusions
\[
j_n(X_n)\subset j_{n+1}(X_{n+1})\subset Z,
\]
we identify $X_n$ with its image $j_n(X_n)$ in $Z$. We retain the level indices on derivatives since both the norms $\norm{\cdot}_n$ and the dual spaces $X_n^*$ depend on $n$.
\end{rem}

\begin{rem}\label{rem:representative}
If $\phi\in\Xalg$, there exist $m\ge 1$ and $v\in X_m$ such that
\[
\phi=j_m v.
\]
For $n\ge m$, the representative of $\phi$ at level $n$ is
\[
i_{m,n}v\in X_n.
\]
\end{rem}

\begin{defn}\label{def:test-space}
A Hausdorff locally convex space $\mathcal{D}$ is a \textbf{test space} for the limiting equation if
\[
\Xalg\subset\mathcal{D},
\]
and $\Xalg$ is a dense linear subspace of $\mathcal{D}$.
\end{defn}

\section{Functionals at each level, admissible sets, and compactness control}\label{sec:2}

\subsection{Functionals at each level and admissible sets}

\begin{assum}\label{ass:layer-functional}
For each $n\ge 1$, fix an open set
\[
U_n\subset X_n,
\]
a functional
\[
J_n\in C^1(U_n,\R),
\]
and an \textbf{admissible set}
\[
A_n\subset U_n.
\]
We estimate the operators between levels and select weighted almost critical points on $A_n$. The minimax classes and their deformations lie in $U_n$. In each construction we specify the regions on which we require the loss estimates.
\end{assum}

\begin{rem}\label{rem:global-compat}
To pass from any point of $U_n$ to the next level, one may assume
\[
i_n(U_n)\subset U_{n+1}.
\]
When only points near the images of the admissible sets are involved, we use a local compatibility condition. We require some $r_n>0$ such that
\[
i_n(A_n)+B_{X_{n+1}}(0,r_n)\subset U_{n+1}.
\]
\end{rem}

\begin{rem}\label{rem:admissible}
For cohomological equations, estimates for the solution operator may hold only on small balls, energy bands, truncated spaces, nonresonant parameter sets or sublevel sets of a compactness control functional. The regions used for the inverse estimates, deformations and compactness are specified separately in each theorem.
\end{rem}

\subsection{Compactness control functionals}

Fix auxiliary functions $T_n:U_n\to[0,+\infty]$. We use bounds on
$T_n$ to specify the sequences along which we take limits of the
first variations and functional values. The following additional
property allows us to deduce compactness from these bounds.

\begin{defn}\label{def:tame}%
\resultmark{Compactness control}%
We call $(T_n)$ a \textbf{compactness control functional} on $\{U_n\}$
if for every $C>0$ the set
\[
 K_C:=\bigcup_{n\ge1}j_n\{u\in U_n:T_n(u)\le C\}
\]
is relatively compact in $Z$.
\end{defn}

\begin{defn}\label{def:tame-bounded}
Let $n_j\to\infty$ and $u_j\in U_{n_j}$. We say that $(T_n)$ is
\textbf{bounded along the sequence} $(u_j)$ if
\[
 \sup_j T_{n_j}(u_j)<+\infty .
\]
Convergence of $(u_j)$ to $u$ in the common ambient space means
\[
j_{n_j}u_j\to u\quad\text{in } Z.
\]
\end{defn}

\begin{lem}\label{lem:tame-subseq}
Suppose that $(T_n)$ satisfies Definition~\ref{def:tame}.
If $n_j\to\infty$, $u_j\in U_{n_j}$ and $(T_n)$ is bounded along
$(u_j)$, then there exist a subsequence $u_{j_k}$ and $u\in Z$ such that
\[
j_{n_{j_k}}u_{j_k}\to u\quad\text{in } Z.
\]
\end{lem}

\begin{proof}
By Definition~\ref{def:tame-bounded} we can choose $C>0$ such that
$T_{n_j}(u_j)\le C$ for every $j$. Hence
\[
 j_{n_j}u_j\in j_{n_j}\{v\in U_{n_j}:T_{n_j}(v)\le C\}\subset K_C .
\]
The closure of $K_C$ in $Z$ is compact by Definition~\ref{def:tame}.
It therefore contains the limit of a subsequence of $(j_{n_j}u_j)$.
\end{proof}

\begin{lem}\label{lem:analytic-scale-compactness}
On $\T^d$, write
\[
 B_\rho=\left\{u=\sum_{k\in\Z^d}\widehat u(k)e^{ik\cdot\theta}:
 \|u\|_\rho=\sum_k|\widehat u(k)|e^{\rho|k|}<\infty\right\},
 \qquad |k|=\sum_{j=1}^d|k_j|,
\]
where $\widehat u(-k)=\overline{\widehat u(k)}$. Let $\rho_n\downarrow\rho_\infty>\rho_*>0$.
Suppose that $X_n=B_{\rho_n}$ for all $n$, or that $X_n=P_n B_{\rho_n}$, where $P_n$ are Fourier projections onto increasing finite symmetric sets of modes. Equip $X_n$ with the norm of $B_{\rho_n}$.
Then the natural embeddings satisfy Definition \ref{def:scale}, and
$T_n(u)=\|u\|_{\rho_n}$ is a compactness control functional in the common ambient space $Z=B_{\rho_*}$.
More precisely, if $u_n\in X_n$ and $\|u_n\|_{\rho_n}\le M$, then there exist a subsequence and
$u\in B_{\rho_\infty}$ such that
\[
 \|u\|_{\rho_\infty}\le M,
 \qquad u_{n_j}\to u\quad\text{in every }B_\rho,\quad 0\le\rho<\rho_\infty.
\]
For $0\le a<b<c$ and $v\in B_c$, one also has
\begin{equation}\label{eq:analytic-interpolation}
 \|v\|_b\le\|v\|_a^\vartheta\|v\|_c^{1-\vartheta},
 \qquad \vartheta=\frac{c-b}{c-a}.
\end{equation}
\end{lem}
\begin{proof}
The Fourier transform identifies $B_\rho$ with the closed real subspace of the weighted $\ell^1$ space defined by conjugate symmetry. Hence $B_\rho$ is complete.
Summing the inequalities $e^{\rho_{n+1}|k|}\le e^{\rho_n|k|}$ with coefficients $|\widehat u(k)|$ shows that the embeddings do not increase norms.
Let $P_{\le K}$ denote the projection onto the modes $|k|\le K$. For $0\le\rho<\rho_\infty$, comparison of the exponential weights on the remaining modes yields
\begin{equation}\label{eq:analytic-uniform-tail}
 \|(I-P_{\le K})u_n\|_\rho
 \le e^{-(\rho_n-\rho)K}\|u_n\|_{\rho_n}
 \le M e^{-(\rho_\infty-\rho)K}.
\end{equation}
The bound $|\widehat u_n(k)|\le M e^{-\rho_\infty|k|}$ allows us to choose a diagonal subsequence for which $\widehat u_{n_j}(k)\to\widehat u(k)$ for every $k\in\Z^d$. The limiting coefficients retain conjugate symmetry.
For each fixed $K$,
\[
 \sum_{|k|\le K}|\widehat u(k)|e^{\rho_\infty|k|}
 =\lim_{j\to\infty}\sum_{|k|\le K}|\widehat u_{n_j}(k)|e^{\rho_\infty|k|}
 \le M.
\]
By monotone convergence as $K\to\infty$,
$\|u\|_{\rho_\infty}\le M$, so $u\in B_{\rho_\infty}$.
The finite Fourier sums converge for fixed $K$. For the two tails we apply \eqref{eq:analytic-uniform-tail} to $u_{n_j}$ and the corresponding estimate at width $\rho_\infty$ to $u$. Hence
\[
 \limsup_{j\to\infty}\|u_{n_j}-u\|_\rho
 \le\lim_{j\to\infty}\|P_{\le K}(u_{n_j}-u)\|_\rho
       +2Me^{-(\rho_\infty-\rho)K}
 =2Me^{-(\rho_\infty-\rho)K}.
\]
Letting $K\to\infty$ proves convergence for every $0\le\rho<\rho_\infty$ along the same subsequence.
The argument applies to any sequence in $K_M$ of Definition~\ref{def:tame}, since its terms have norm at most $M$ in $B_{\rho_\infty}$. Taking $\rho=\rho_*$ proves relative compactness in $Z$.
For the interpolation estimate, use $b=\vartheta a+(1-\vartheta)c$ to write
\[
 |\widehat v(k)|e^{b|k|}
 =\bigl(|\widehat v(k)|e^{a|k|}\bigr)^\vartheta
  \bigl(|\widehat v(k)|e^{c|k|}\bigr)^{1-\vartheta},
\]
and apply H\"older's inequality to the sum over $k$. This proves \eqref{eq:analytic-interpolation}.
\end{proof}

\begin{rem}\label{rem:analytic-endpoint}
Lemma~\ref{lem:analytic-scale-compactness} bounds the norm of the limit at width $\rho_\infty$.
The same subsequence converges in $B_{\rho_\infty}$ if and only if
\[
 \lim_{K\to\infty}\sup_j\|(I-P_{\le K})u_{n_j}\|_{\rho_\infty}=0.
\]
Indeed, under this condition the triangle inequality reduces norm convergence to convergence of the finite Fourier sums. Conversely, if $u_{n_j}\to u$ in $B_{\rho_\infty}$, then
\[
 \|(I-P_{\le K})u_{n_j}\|_{\rho_\infty}
 \le\|u_{n_j}-u\|_{\rho_\infty}+\|(I-P_{\le K})u\|_{\rho_\infty}.
\]
The right-hand side is small for all sufficiently large $j$ and $K$. Increasing $K$ further controls the finitely many remaining tails.
\end{rem}

\subsection{The limiting domain}

\begin{defn}\label{def:tame-limit-domain}
Let $A_n$ be the admissible sets in Assumption~\ref{ass:layer-functional}.
For the fixed auxiliary functions $T_n:U_n\to[0,+\infty]$, define
\[
U_\infty:=\Bigl\{u\in Z:\ \exists\, n_j\to\infty,\ \exists\, u_j\in A_{n_j},\ \sup_{j\ge 1} T_{n_j}(u_j)<+\infty,\ j_{n_j}u_j\xrightarrow[Z]{} u\Bigr\}.
\]
We call $U_\infty$ the \textbf{limiting domain}. If $T_n\equiv0$,
it consists of all limits in $Z$ of sequences $j_{n_j}u_j$ with
$n_j\to\infty$ and $u_j\in A_{n_j}$.
\end{defn}

\begin{defn}\label{def:eff-limit-domain}
If, in addition to the conditions in Definition \ref{def:tame-limit-domain}, a uniform upper bound on the energies is required, we define
\[
\begin{aligned}
\Ueff:=\Bigl\{u\in Z:\ &\exists\, n_j\to\infty,\ \exists\, u_j\in A_{n_j},\ \sup_{j\ge 1} T_{n_j}(u_j)<+\infty,\\
&\ \sup_{j\ge 1} J_{n_j}(u_j)<+\infty,\ j_{n_j}u_j\xrightarrow[Z]{} u\Bigr\}.
\end{aligned}
\]
By definition, $\Ueff\subset U_\infty$. If a sequence in the definition of $U_\infty$ satisfies $J_{n_j}(u_j)\to c\in\R$, its energies are bounded above, so its limit belongs to $\Ueff$. This conclusion requires no compatibility of functional values.
\end{defn}

\section{Limiting derivatives and limiting critical points}\label{sec:3}

\subsection{Limiting directional derivatives}

On a fixed Banach space $X$, the derivative $J'(u)$ of a functional belongs to $X^*$. If $X$ is a Hilbert space, the Riesz map also represents it as a gradient $\nabla J(u)\in X$.

On a nested scale the derivatives $J_n'(u_n)\in X_n^*$ and $J_{n+1}'(u_{n+1})\in X_{n+1}^*$ may belong to different dual spaces. To compare them in a single norm one needs an additional map. Even in the Hilbert case, the Riesz map and hence the gradient depend on the inner product at each level.

We can, however, test both derivatives in the same direction. Fix $m\ge1$ and $v\in X_m$. For every $n\ge m$, consider the pairing
\[
J_n'(u_n)\bigl[i_{m,n}v\bigr].
\]
This scalar quantity is defined without choosing a gradient representation.

We use the same auxiliary functions $T_n$ as in
Definition~\ref{def:tame-limit-domain} throughout this section.
For each sequence in that definition we want the limit of the pairing
to depend only on the limiting point and the test direction $j_m v$.
The next definition specifies when these limits determine a linear
functional on $\Xalg$.

\begin{defn}\label{def:limit-derivative}%
\resultmark{Weak compatibility of the derivatives}%
Let $u\in U_\infty\subset Z$. Suppose that, for every approximating sequence satisfying
\[
 u_j\in A_{n_j},\qquad n_j\to\infty,\qquad
 j_{n_j}u_j\to u\quad\text{in }Z,\qquad
 \sup_jT_{n_j}(u_j)<+\infty
\]
and every fixed $m\ge1$ and $v\in X_m$, the finite limit
\[
 \lim_{j\to\infty}J_{n_j}'(u_j)[i_{m,n_j}v]
\]
exists, where $n_j\ge m$ holds for all sufficiently large $j$. Define
\[
 \dJinf(u)[j_m v]
 :=\lim_{j\to\infty}J_{n_j}'(u_j)[i_{m,n_j}v].
\]
As proved below, this definition is independent of the approximating sequence and of the level representation of the test direction, and yields a linear functional
\[
 \dJinf(u):\Xalg\to\R.
\]
The linear functional determined in this way by limits of the level derivatives in fixed test directions is called the \textbf{limiting directional derivative} at $u$.
If the preceding conditions hold for every $u\in U_\infty$, then the family of functionals
$\{J_n\}_{n\ge1}$ is said to have \textbf{weak compatibility}.
\end{defn}

\begin{proof}[Well-definedness and linearity in Definition \ref{def:limit-derivative}]
Fix $u\in U_\infty$. We first show that the limit is independent of the choice of approximating sequence.
Let $\{u_j\}$ and $\{\widetilde u_j\}$ be two sequences satisfying the conditions in the definition,
with level indices $n_j$ and $\ell_j$, respectively. Interleave them by setting
\[
 r_{2j-1}=n_j,\quad z_{2j-1}=u_j,\qquad
 r_{2j}=\ell_j,\quad z_{2j}=\widetilde u_j.
\]
Then $r_k\to\infty$, $z_k\in A_{r_k}$, and $j_{r_k}z_k\to u$ in $Z$.
Moreover,
\[
 \sup_kT_{r_k}(z_k)
 \le\max\left\{\sup_jT_{n_j}(u_j),
              \sup_jT_{\ell_j}(\widetilde u_j)\right\}<\infty.
\]
The interleaved sequence therefore satisfies all the conditions in the definition.
For every fixed $m$ and $v\in X_m$, the sequence
$J_{r_k}'(z_k)[i_{m,r_k}v]$ converges to a finite real number.
Its odd and even subsequences must therefore have the same limit, and hence
\[
 \lim_{j\to\infty}J_{n_j}'(u_j)[i_{m,n_j}v]
 =\lim_{j\to\infty}J_{\ell_j}'(\widetilde u_j)[i_{m,\ell_j}v].
\]

We next show that the limit is independent of the level representation of the test direction.
Let $v\in X_m$ and $w\in X_{m'}$ satisfy $j_m v=j_{m'}w$.
By compatibility of the embeddings into the common ambient space, for every $N\ge\max\{m,m'\}$ we have
\[
 j_N(i_{m,N}v-i_{m',N}w)=j_m v-j_{m'}w=0.
\]
Since $j_N$ is injective, $i_{m,N}v=i_{m',N}w$.
Thus, along any admissible approximating sequence, for all sufficiently large $j$,
\[
 J_{n_j}'(u_j)[i_{m,n_j}v]
 =J_{n_j}'(u_j)[i_{m',n_j}w].
\]
The limits therefore agree.
An approximating sequence exists because $u\in U_\infty$, and every $\phi\in\Xalg$ has a level representation. Thus $\dJinf(u)$ is well defined on $\Xalg$.

Finally, take $\phi,\psi\in\Xalg$ and $a,b\in\R$.
Since the images of the level spaces are nested, we may choose a common level $X_m$ and $v,w\in X_m$
such that $\phi=j_m v$ and $\psi=j_m w$.
Along any such approximating sequence, we use the linearity of $i_{m,n_j}$ and $J_{n_j}'(u_j)$ to obtain
\[
\begin{aligned}
 \dJinf(u)[a\phi+b\psi]
 &=\lim_{j\to\infty}J_{n_j}'(u_j)[i_{m,n_j}(av+bw)]\\
 &=a\,\dJinf(u)[\phi]+b\,\dJinf(u)[\psi].
\end{aligned}
\]
This proves linearity.
\end{proof}

\begin{rem}\label{rem:algebraic-dual}
The map $\dJinf(u)$ is a linear functional on the union $\Xalg$, that is, $\dJinf(u)\in\Xalg^\#$, where $\Xalg^\#$ denotes the algebraic dual of $\Xalg$ (all linear functionals, without any continuity requirement).
\end{rem}

\begin{defn}\label{def:value-compat}
Define
\[
\begin{aligned}
D_{\mathrm{val}}:=\Bigl\{u\in U_\infty:\ &\exists\,n_j\to\infty,\ u_j\in A_{n_j},\ \sup_jT_{n_j}(u_j)<+\infty,\\
&j_{n_j}u_j\to u\ \text{in }Z,\quad J_{n_j}(u_j)\to c\in\R\Bigr\}.
\end{aligned}
\]
Let $u\in D_{\mathrm{val}}$. If, for every sequence satisfying the preceding conditions, the finite limiting value $c$ depends only on $u$ (and not on the chosen sequence), then the functionals $\{J_n\}$ are said to have \textbf{compatible values} at $u$, and we define
\[
J_\infty(u):=c.
\]
If the functionals $\{J_n\}$ have compatible values at every $u\in D_{\mathrm{val}}$, then \textbf{compatibility of functional values} is said to hold. In this case, $J_\infty:D_{\mathrm{val}}\to\R$ is well defined. Every sequence whose functional values converge to a finite limit has bounded energies. Thus
\[
 D_{\mathrm{val}}\subset\Ueff\subset U_\infty.
\]
Compatibility of functional values alone does not imply $D_{\mathrm{val}}=U_\infty$.
\end{defn}

When all the $J_n$ are compositions of a single $C^1$ functional with the embeddings $j_n$, the limiting directional derivative $\dJinf(u)$ is simply the restriction of its Fr\'echet derivative to $\Xalg$.

\begin{prop}\label{rem:limit-derivative-identification}%
\resultmark{Restrictions of a functional on the ambient space}%
Let $\mathcal O\subset Z$ be an open set containing $U_\infty$ and all the images $j_n(U_n)$ of the level domains.
If there exists $\mathcal J\in C^1(\mathcal O)$ such that $J_n=\mathcal J\circ j_n$,
then the family of level functionals has weak compatibility and compatibility of functional values, with
\[
 D_{\mathrm{val}}=U_\infty,\qquad J_\infty=\mathcal J|_{D_{\mathrm{val}}},\qquad
 \dJinf(u)[\phi]=\mathcal J'(u)[\phi]
 \quad(u\in U_\infty,\ \phi\in\Xalg).
\]
If, in addition, $\Xalg$ is dense in $Z$, then every limiting critical point $u$ satisfies $\mathcal J'(u)=0$.
\end{prop}
\begin{proof}
Fix $u\in U_\infty$ and take any sequence with $n_j\to\infty$, $u_j\in A_{n_j}$,
$\sup_jT_{n_j}(u_j)<\infty$ and $j_{n_j}u_j\to u$ in $Z$.
Such a sequence exists by Definition \ref{def:tame-limit-domain}.
By continuity of $\mathcal J$,
\[
 J_{n_j}(u_j)=\mathcal J(j_{n_j}u_j)\longrightarrow\mathcal J(u).
\]
Hence $u\in D_{\mathrm{val}}$ and the energy limit depends only on $u$.
Since $u\in U_\infty$ was arbitrary, $D_{\mathrm{val}}=U_\infty$ and the functional values are compatible, with $J_\infty(u)=\mathcal J(u)$.
Fix $m\ge1$ and $v\in X_m$. For $n_j\ge m$,
we apply the chain rule and use $j_{n_j}i_{m,n_j}=j_m$ to obtain
\[
 J_{n_j}'(u_j)[i_{m,n_j}v]
 =\mathcal J'(j_{n_j}u_j)[j_mv]
 \longrightarrow\mathcal J'(u)[j_mv].
\]
This limit is independent of the approximating sequence. Hence weak compatibility holds, and $\dJinf(u)$ is the restriction of
$\mathcal J'(u)$ to $\Xalg$.
If $u$ is a limiting critical point and $\Xalg$ is dense in $Z$, the continuous linear functional
$\mathcal J'(u)$ vanishes on a dense subspace and therefore on all of $Z$.
\end{proof}

\begin{rem}\label{rem:strict-compat}
Strict compatibility takes the form $J_{n+1}(i_nu)=J_n(u)$ on $U_n$, with $i_n(U_n)\subset U_{n+1}$.
Neither Definition \ref{def:limit-derivative} nor Definition \ref{def:value-compat} requires this identity.
Both definitions concern sequences $u_j\in A_{n_j}$ with
$n_j\to\infty$ for which $(j_{n_j}u_j)$ converges in $Z$ and
$\sup_jT_{n_j}(u_j)<\infty$.
\end{rem}

\subsection{Limiting critical points}

\begin{defn}\label{def:limit-critical}
We call $u\in U_\infty$ a \textbf{limiting critical point} if
the derivative in Definition~\ref{def:limit-derivative} exists at $u$ and
\[
\dJinf(u)[\phi]=0,\qquad \phi\in\Xalg.
\]

If the functional values are compatible,
we call such a point a \textbf{limiting critical point at level $c$} when $u\in D_{\mathrm{val}}$ and $J_\infty(u)=c$.
\end{defn}

The functional $\dJinf(u)$ is defined by taking limits of the first
variations. Even when the values are compatible and $J_\infty$ is differentiable,
identifying $\dJinf(u)$ with $J_\infty'(u)$ requires a separate argument. For restrictions of a
common $C^1$ functional $\mathcal J$, Proposition~\ref{rem:limit-derivative-identification}
identifies $\dJinf(u)$ with $\mathcal J'(u)$ on $\Xalg$.

\begin{defn}\label{def:weak-critical}
Let $\mathcal D$ be a test space as in Definition~\ref{def:test-space}.
Whenever $\dJinf(u)$ admits a continuous linear extension to
$\mathcal D$, we denote the extension by the same symbol. The
\textbf{critical point condition on $\mathcal D$} is
\[
 \dJinf(u)[\psi]=0\qquad(\psi\in\mathcal D).
\]
\end{defn}

\begin{cor}\label{cor:dense-extension}
At every limiting critical point $u$, the functional $\dJinf(u)$
has a unique continuous linear extension to $\mathcal D$, and this
extension vanishes on $\mathcal D$. Conversely, the critical point
condition on $\mathcal D$ implies that $u$ is a limiting critical point.
\end{cor}
\begin{proof}
By Definition~\ref{def:limit-critical}, $\dJinf(u)$ vanishes on
$\Xalg$. The zero functional on $\mathcal D$ therefore extends
$\dJinf(u)$. If $L$ is any continuous linear extension, its kernel
is closed and contains $\Xalg$. Since $\Xalg$ is dense in
$\mathcal D$, we have $\ker L=\mathcal D$. The converse follows
by restriction to $\Xalg$.
\end{proof}

To conclude that $u$ solves a given equation, we must relate the
variational identity on $\mathcal D$ to the weak formulation of that equation.

\begin{assum}\label{ass:el-identify}
For $u\in U_\infty$ at which the continuous extension in
Definition~\ref{def:weak-critical} exists, assume that the limiting
equation $E_\infty(u)=0$ has the following weak formulation.
\[
\dJinf(u)[\psi]=0,\ \forall\,\psi\in\mathcal{D}\quad\Longleftrightarrow\quad E_\infty(u)=0\ \text{in the weak sense}.
\]
\end{assum}

\begin{defn}\label{def:layer-gradient}
Let $X_n$ be a Hilbert space, with inner product denoted by $(\cdot,\cdot)_n$. Let
\[
\mathcal{R}_n:X_n\to X_n^*,\qquad (\mathcal{R}_n w)(v):=(w,v)_n
\]
be the Riesz map. Define the gradient at level $n$ by
\[
\nabla_n J_n(u):=\mathcal{R}_n^{-1}J_n'(u)\in X_n.
\]
Then
\[
J_n'(u)v=(\nabla_n J_n(u),v)_n,\qquad v\in X_n,
\]
and
\[
\norm{\nabla_n J_n(u)}_n=\norm{J_n'(u)}_{X_n^*}.
\]
\end{defn}

\section{Linear operators between levels and derivative bounds}\label{sec:4}

\subsection{Linear operators between levels}

\begin{defn}\label{def:correction}
For each $n\ge1$, let $B_n\subset A_n$ and fix a map
\[
 G_n:B_n\longrightarrow L(X_n^*,X_{n+1}),\qquad u\longmapsto G_n(u).
\]
For $u\in B_n$, define the \textbf{correction between levels}
\[
H_n(u):=-G_n(u)J_n'(u)\in X_{n+1}.
\]
\end{defn}

\begin{rem}\label{rem:cross-layer-only}
A pseudogradient flow at level $n$ requires a direction in $X_n$. The correction $H_n(u)\in X_{n+1}$ need not lie in $i_n(X_n)$. We estimate its norm in $X_{n+1}$ when studying convergence between levels.
\end{rem}

\subsection{Derivative and correction norms}

\begin{defn}\label{def:mu-nu}
For $u\in U_n$, define
\[
\mu_n(u):=\norm{J_n'(u)}_{X_n^*};
\]
for $u\in B_n$, also define
\[
\nu_n(u):=\norm{G_n(u)J_n'(u)}_{n+1}.
\]
We call $\mu_n(u)$ the \textbf{derivative norm within the level}, and $\nu_n(u)$ the \textbf{norm of the correction between levels}.
\end{defn}

\begin{defn}\label{def:Sigma}
For $u\in B_n$, define
\[
\Sigma_n(u):=\mu_n(u)+\nu_n(u)=\norm{J_n'(u)}_{X_n^*}+\norm{G_n(u)J_n'(u)}_{n+1}.
\]
The quantity $\Sigma_n(u)$ combines the derivative norm and the norm of the correction between levels.
\end{defn}

\begin{defn}\label{def:local-loss-constant}
If $C_n\subset B_n$, define
\[
a_n(C_n):=\sup_{u\in C_n}\norm{G_n(u)}_{L(X_n^*,X_{n+1})}.
\]
We set $a_n(\emptyset)=0$ and allow $a_n(C_n)=+\infty$.
We call $a_n(C_n)$ the \textbf{local loss constant} and abbreviate it to $a_n$ when the region is clear.
\end{defn}

\begin{lem}\label{lem:loss-bound}
If $u\in C_n\subset B_n$ and the local loss constant satisfies $a_n(C_n)<+\infty$, then
\[
\nu_n(u)\le a_n(C_n)\,\mu_n(u),\qquad \Sigma_n(u)\le\bigl(1+a_n(C_n)\bigr)\mu_n(u).
\]
\end{lem}

\begin{proof}
Fix $u\in C_n$. By the definition of the operator norm,
\[
\norm{G_n(u)}_{L(X_n^*,X_{n+1})}=\sup_{\norm{\xi}_{X_n^*}\le1}\norm{G_n(u)\xi}_{n+1}<+\infty.
\]
Thus, for every $\xi\in X_n^*$,
\[
\norm{G_n(u)\xi}_{n+1}\le \norm{G_n(u)}_{L(X_n^*,X_{n+1})}\norm{\xi}_{X_n^*}.
\]
In particular, for $\xi=J_n'(u)\in X_n^*$ we obtain
\[
\norm{G_n(u)J_n'(u)}_{n+1}\le \norm{G_n(u)}_{L(X_n^*,X_{n+1})}\norm{J_n'(u)}_{X_n^*}.
\]
In the notation of Definition~\ref{def:mu-nu}, this reads
\[
\nu_n(u)\le \norm{G_n(u)}_{L(X_n^*,X_{n+1})}\mu_n(u).
\]
Since $u\in C_n$ and $a_n(C_n)$ bounds the operator norms on $C_n$,
\[
\norm{G_n(u)}_{L(X_n^*,X_{n+1})}\le a_n(C_n),
\]
and therefore
\[
\nu_n(u)\le a_n(C_n)\,\mu_n(u).
\]
Adding $\mu_n(u)$ to both sides, we conclude that
\[
\Sigma_n(u)=\mu_n(u)+\nu_n(u)\le \mu_n(u)+a_n(C_n)\mu_n(u)=\bigl(1+a_n(C_n)\bigr)\mu_n(u). \qedhere
\]
\end{proof}

\begin{rem}\label{rem:exact-combination}
To estimate the correction, Lemma~\ref{lem:loss-bound} uses the bound
\[
\nu_n(u)\le \norm{G_n(u)}\,\mu_n(u).
\]
The operator norm here involves all unit covectors in $X_n^*$.

For the particular covector $J_n'(u)$, the quantity
\[
\nu_n(u)=\norm{G_n(u)J_n'(u)}_{n+1}
\]
may be much smaller than $\norm{G_n(u)}\mu_n(u)$.

For this reason Definition~\ref{def:Sigma} retains the actual correction norm $\norm{G_n(u)J_n'(u)}_{n+1}$ in $\Sigma_n$. Even if $a_n\mu_n\not\to0$, one can still have $\nu_n\to0$. The estimate in Lemma~\ref{lem:loss-bound} is sufficient for the convergence criterion below.

Tame estimates in Nash--Moser theory are expressed relative to a grading \cite{Hamilton1982}. In a related graded setting, Ekeland's derivative and right-inverse estimates have fixed shifts in regularity and constants depending on the grading index \cite{Ekeland2011}. Here $a_n$ bounds the correction operator on the control region. It may grow as analytic widths shrink or Fourier cutoffs increase. The weights $Q_n$ prescribe the derivative bounds needed to compensate for this growth. The embeddings alone impose no such estimates on the operators.
\end{rem}

\subsection{Decay of derivative norms in the presence of loss}

\begin{defn}\label{def:compensate}
Let $u_n\in C_n\subset B_n$, and suppose that $a_n:=a_n(C_n)<+\infty$. If there exists $\alpha_n\downarrow 0$ such that
\[
\mu_n(u_n)\le \alpha_n,
\]
and
\[
a_n\alpha_n\to 0,
\]
then the sequence $\{\alpha_n\}$ of upper bounds for the derivative norms is said to \textbf{compensate for the losses between levels}. If, in addition,
\[
\sum_{n=1}^{\infty} a_n\alpha_n<+\infty,
\]
then $\{\alpha_n\}$ is said to \textbf{compensate summably for the losses between levels}.
\end{defn}

\begin{prop}\label{prop:error-decay}
If $u_n\in C_n\subset B_n$, $a_n(C_n)<+\infty$ and
\[
\mu_n(u_n)\le \alpha_n,\qquad \alpha_n\to 0,\qquad a_n(C_n)\alpha_n\to 0,
\]
then
\[
\Sigma_n(u_n)\to 0.
\]
If, in addition,
\[
\sum_{n=1}^{\infty} a_n(C_n)\alpha_n<+\infty,
\]
then
\[
\sum_{n=1}^{\infty}\norm{G_n(u_n)J_n'(u_n)}_{n+1}<+\infty.
\]
\end{prop}

\begin{proof}
By Lemma \ref{lem:loss-bound} and the inequality $\mu_n(u_n)\le\alpha_n$,
\[
\Sigma_n(u_n)\le\bigl(1+a_n(C_n)\bigr)\alpha_n\longrightarrow0.
\]
If $\sum_{n=1}^{\infty}a_n(C_n)\alpha_n<+\infty$, we sum the bounds for $\nu_n(u_n)$ in the same lemma to obtain
\[
\sum_{n=1}^{\infty}\norm{G_n(u_n)J_n'(u_n)}_{n+1}
=\sum_{n=1}^{\infty}\nu_n(u_n)
\le\sum_{n=1}^{\infty}a_n(C_n)\alpha_n<+\infty. \qedhere
\]
\end{proof}

\begin{rem}\label{rem:small-divisor-rate}
Suppose that $u_n\in C_n\subset B_n$, $\mu_n(u_n)\le\alpha_n\to0$ and that, for some $C,\gamma,\tau>0$ and $\rho_n>\rho_{n+1}$,
\[
a_n(C_n)\le C\gamma^{-1}(\rho_n-\rho_{n+1})^{-\tau}.
\]
The condition $\alpha_n\to0$ alone need not offset this growth. To obtain $\nu_n(u_n)\to0$ from the operator-norm estimate, it suffices to require
\[
\gamma^{-1}(\rho_n-\rho_{n+1})^{-\tau}\alpha_n\to 0.
\]
For summability of the correction norms, it suffices to require
\[
\sum_{n=1}^{\infty}\gamma^{-1}(\rho_n-\rho_{n+1})^{-\tau}\alpha_n<+\infty.
\]
\end{rem}

\section{The weighted nested Palais--Smale condition}\label{sec:5}

In the usual variational argument a positive lower bound for the derivative norm on an energy band ensures descent along a pseudogradient flow. If the minimax class precludes such a deformation across the band, we can select almost critical points with derivative norms tending to zero.

On a nested scale, small divisors may cause the norms of the correction operators to grow with $n$. The constants needed to bound an additional error $\sigma_n$ by the derivative norm may grow as well. Thus $\mu_n(u_n)\to0$ alone need not imply that $\nu_n(u_n)$ and $\sigma_n(u_n)$ tend to zero. We incorporate these bounds into the Palais--Smale condition \cite{PalaisSmale1964} by choosing a weight $Q_n$ at each level. On unbounded regions one can also include the Cerami factor. Under the control conditions below, if the selected points satisfy
\[
Q_n(u_n)\mu_n(u_n)\longrightarrow0,
\]
then $\mu_n(u_n)$, $\nu_n(u_n)$ and $\sigma_n(u_n)$ all tend to zero.

\begin{assum}\label{ass:structure-abstract-weighted-regions}
Let $X$ be a nested Banach scale as in Definition~\ref{def:scale}.
For $J_n$ as in Assumption~\ref{ass:layer-functional} and $G_n$ as
in Definition~\ref{def:correction}, let $C_n\subset B_n$ be closed
in $X_n$ and let $\sigma_n:C_n\to[0,+\infty)$. Thus
\[
 C_n\subset B_n\subset A_n\subset U_n,\qquad J_n\in C^1(U_n,\R).
\]
\end{assum}
By Lemma~\ref{lem:norm-decay}, $\norm{i_{m,n}v}_n\le\norm{v}_m$
for $v\in X_m$ and $m\le n$. We use $\mu_n$ and $\nu_n$ as in
Definition~\ref{def:mu-nu}.
For a projected equation, the residual is the difference between its two sides evaluated at an approximate solution. One may take $\sigma_n$ to be its norm or a weighted sum of the norms of its components.
On the region in question we require $\sigma_n(u)\le\kappa_n\mu_n(u)$ and choose $Q_n$ to dominate $\kappa_n$. The weighted derivative bound then controls $\sigma_n$ as well.

\subsection{Weights and the quantity \texorpdfstring{$\Theta_n$}{Theta n}}

\begin{defn}\label{def:weight}
For each $n\ge1$, let $Q_n:C_n\to[1,+\infty)$. We call $Q_n$ the \textbf{weight} at level $n$ and denote the family by $Q=\{Q_n\}_{n\ge1}$. The factor $Q_n(u)$ multiplying the derivative norm $\mu_n(u)$ accounts for the loss at that level. If, for a family of regions $\Omega_n\subset C_n$, there exist constants $\kappa_n\ge 1$ such that
\begin{align}
Q_n(u)&\ge 1+\norm{G_n(u)}_{L(X_n^*,X_{n+1})}+\kappa_n,
\qquad u\in\Omega_n,\label{eq:weight-control}\\
\sigma_n(u)&\le \kappa_n\mu_n(u),
\qquad u\in\Omega_n,\label{eq:sigma-compat}
\end{align}
then the weight family $Q$ is said to satisfy the above \textbf{control conditions} on $\{\Omega_n\}$. If both inequalities hold throughout $C_n$ for each $n$, then $Q$ is said to satisfy the global control conditions on $\{C_n\}$.
\end{defn}

\begin{defn}\label{def:Theta}
For $u\in C_n$, define the \textbf{weighted quantity}
	\begin{equation}\label{eq:Theta}
\Theta_n(u):=Q_n(u)\mu_n(u)+\nu_n(u)+\sigma_n(u).
\end{equation}
Definition~\ref{def:weighted-PS} below uses $\Theta_n$ to specify the decay required of a weighted Palais--Smale sequence. We retain the notation $\Sigma_n$ for $\mu_n+\nu_n$ as in Definition~\ref{def:Sigma}.
\end{defn}

\begin{lem}\label{lem:weight-controls-all}
Let $\Omega_n\subset C_n$, and suppose that the weight family $Q$ satisfies the control conditions of Definition \ref{def:weight} on $\{\Omega_n\}$. Then, for every $u\in\Omega_n$,
\begin{equation}\label{eq:nu-sigma-bound}
\nu_n(u)\le Q_n(u)\mu_n(u),\qquad \sigma_n(u)\le Q_n(u)\mu_n(u),
\end{equation}
and, more precisely,
\begin{equation}\label{eq:Sigma-Theta-bound}
\begin{aligned}
 \mu_n(u)+\nu_n(u)+\sigma_n(u)&\le Q_n(u)\mu_n(u),\\
 Q_n(u)\mu_n(u)\le\Theta_n(u)&\le\bigl(2Q_n(u)-1\bigr)\mu_n(u)\le 3Q_n(u)\mu_n(u).
\end{aligned}
\end{equation}
Thus, if $u_n\in\Omega_n$ and $Q_n(u_n)\mu_n(u_n)\to 0$, then
\[
\mu_n(u_n)\to 0,\quad \nu_n(u_n)\to 0,\quad \sigma_n(u_n)\to 0,\quad \Sigma_n(u_n)\to 0,\quad \Theta_n(u_n)\to 0.
\]
If $\varnothing\ne R_n\subset\Omega_n$ and
$C_{Q,n}:=\sup_{R_n}Q_n<\infty$, then
\begin{equation}\label{eq:weight-local-loss}
 a_n(R_n)\le C_{Q,n}-1-\kappa_n,\qquad C_{Q,n}\ge1 .
\end{equation}
In particular, $C_{Q,n}\lambda_n\to0$ implies $\lambda_n\to0$
for every sequence $\lambda_n\ge0$.
\end{lem}

\begin{proof}
Fix $u\in\Omega_n$. By the definition of the operator norm,
\[
\nu_n(u)=\norm{G_n(u)J_n'(u)}_{n+1}\le \norm{G_n(u)}_{L(X_n^*,X_{n+1})}\norm{J_n'(u)}_{X_n^*}.
\]
Since $Q_n(u)\ge 1+\norm{G_n(u)}_{L(X_n^*,X_{n+1})}+\kappa_n$, we have
\[
\nu_n(u)\le \bigl(Q_n(u)-1\bigr)\mu_n(u)\le Q_n(u)\mu_n(u).
\]
Similarly, as $Q_n(u)\ge\kappa_n$,
\[
\sigma_n(u)\le \kappa_n\mu_n(u)\le Q_n(u)\mu_n(u).
\]
To estimate the sum, we combine the operator norm bound with \eqref{eq:sigma-compat} before applying \eqref{eq:weight-control}. This yields
\[
 \nu_n(u)+\sigma_n(u)
 \le \bigl(\norm{G_n(u)}_{L(X_n^*,X_{n+1})}+\kappa_n\bigr)\mu_n(u)
 \le \bigl(Q_n(u)-1\bigr)\mu_n(u).
\]
The first inequality in \eqref{eq:Sigma-Theta-bound} follows on adding $\mu_n(u)$. Adding $Q_n(u)\mu_n(u)$ instead, we obtain
\[
 Q_n(u)\mu_n(u)\le \Theta_n(u)\le \bigl(2Q_n(u)-1\bigr)\mu_n(u)
 \le 3Q_n(u)\mu_n(u).
\]
The asserted limits follow by nonnegativity.
Taking the supremum of $\norm{G_n(u)}\le Q_n(u)-1-\kappa_n$
over $R_n$ proves the first bound in \eqref{eq:weight-local-loss}.
Since $Q_n\ge1$ and $R_n$ is nonempty, $C_{Q,n}\ge1$.
The last assertion follows from $0\le\lambda_n\le C_{Q,n}\lambda_n$.
\end{proof}

\subsection{Weighted Palais--Smale sequences with loss}

\begin{defn}\label{def:weighted-PS}
Let $c\in\R$. A sequence $u_j\in C_{n_j}$ ($n_j\to\infty$) is called a \textbf{weighted Palais--Smale sequence with loss at level $c$} (abbreviated below to a weighted PS sequence) if
\begin{equation}\label{eq:weighted-PS}
J_{n_j}(u_j)\to c,\qquad \Theta_{n_j}(u_j)\to 0.
\end{equation}
Equivalently, these conditions can be written as
\[
J_{n_j}(u_j)\to c,\qquad Q_{n_j}(u_j)\mu_{n_j}(u_j)\to 0,\qquad \nu_{n_j}(u_j)\to 0,\qquad \sigma_{n_j}(u_j)\to 0.
\]
Since all terms are nonnegative and $Q_n\ge 1$, \eqref{eq:weighted-PS} automatically implies $\mu_{n_j}(u_j)\to 0$ and $\Sigma_{n_j}(u_j)\to 0$.
\end{defn}

\begin{defn}\label{def:summable-PS}
If a weighted Palais--Smale sequence with loss at level $c$ additionally satisfies
\begin{equation}\label{eq:summable-PS}
\sum_{j=1}^{\infty}\nu_{n_j}(u_j)=\sum_{j=1}^{\infty}\norm{G_{n_j}(u_j)J_{n_j}'(u_j)}_{n_j+1}<+\infty,
\end{equation}
then it is called a \textbf{summable weighted Palais--Smale sequence with loss}, referring to summability of the correction norms $\nu_{n_j}(u_j)$.
\end{defn}

\begin{rem}\label{rem:summable-sigma}
In an action formulation one may also need the summability condition
\[
\sum_{j=1}^{\infty}\sigma_{n_j}(u_j)<+\infty.
\]
The condition $\sum_j\nu_{n_j}(u_j)<+\infty$ is the additional requirement in Definition \ref{def:summable-PS}. In concrete applications, $\sum_j\Theta_{n_j}(u_j)<+\infty$ implies both summability conditions.
\end{rem}

\subsection{The weighted Palais--Smale compactness condition}

Let $Z$ and $j_n:X_n\to Z$ be as in Definition~\ref{def:carrier}.
Use the auxiliary functions $T_n$ of Definition~\ref{def:tame-limit-domain}.
If $T_n$ is initially defined only on $C_n$, extend it by $+\infty$
on $U_n\setminus C_n$. For a family $\Omega=(\Omega_n)$ with
$\Omega_n\subset C_n$ and an integer $m\ge1$, put
\[
 F_m(c;\Omega):=\bigcup_{n\ge m}
 j_n\{u\in\Omega_n:|J_n(u)-c|+\Theta_n(u)\le 1/m\}.
\]
For $\Omega_n=C_n$ we write $F_m(c;C)$.
The sets $F_m(c;\Omega)$ decrease as $m$ increases.

\begin{defn}\label{def:PSQ}%
\resultmark{Weighted nested Palais--Smale condition}%
The \textbf{weighted Palais--Smale condition} $(\PS)^Q_c$ holds
at $c\in\R$ if the following two conditions are satisfied.

\noindent\textup{(i)} For each $\varepsilon>0$ there exists an integer $m\ge1$
such that $F_m(c;C)$ can be covered by finitely many open balls
of radius $\varepsilon$ in $Z$.

\noindent\textup{(ii)} For every weighted PS sequence $u_j\in C_{n_j}$ at $c$,
\[
 \sup_j T_{n_j}(u_j)<\infty .
\]
\end{defn}

\begin{defn}\label{def:local-PSQ}
Let $\Omega_n\subset C_n$. The \textbf{local weighted Palais--Smale
condition} $(\PS)^Q_c(\{\Omega_n\})$ holds if
Definition~\ref{def:PSQ}\textup{(i)} holds with $F_m(c;\Omega)$
in place of $F_m(c;C)$ and the bound in \textup{(ii)} holds for
every weighted PS sequence at $c$ with $u_j\in\Omega_{n_j}$ for all $j$.
\end{defn}

The integer $m$ may depend on the radius $\varepsilon$. Thus the
covering condition does not require relative compactness of any
one $F_m(c;\Omega)$. The bound in Definition~\ref{def:PSQ}\textup{(ii)}
may depend on the sequence.

\smallskip
\noindent\emph{A sufficient condition for finite coverings.}
Suppose that $(T_n)$ satisfies Definition~\ref{def:tame} and is
bounded along every weighted PS sequence at $c$ in the regions
$\Omega_n$. We claim that there exist $m\ge1$ and $A>0$ such that
\[
 n\ge m,\quad u\in\Omega_n,\quad |J_n(u)-c|+\Theta_n(u)\le 1/m
 \quad\Longrightarrow\quad T_n(u)\le A .
\]
Otherwise, for each $m$ we could take $A=m$ and find $n_m\ge m$
and $u_m\in\Omega_{n_m}$ with
\[
 |J_{n_m}(u_m)-c|+\Theta_{n_m}(u_m)\le 1/m,\qquad T_{n_m}(u_m)>m .
\]
This would be a weighted PS sequence at $c$ along which $(T_n)$ is
unbounded. For the $m$ and $A$ just obtained,
$F_m(c;\Omega)\subset K_A$. Since $K_A$ is relatively compact by
Definition~\ref{def:tame}, $F_m(c;\Omega)$ admits a finite cover
at every radius. This proves $(\PS)^Q_c(\{\Omega_n\})$.
Taking $\Omega_n=C_n$ proves the corresponding global assertion.

To see how the usual Palais--Smale condition fits these definitions,
take $X_n=Z=X$ with identity embeddings, $U_n=A_n=B_n=C_n=X$
and $J_n=J\in C^1(X,\R)$. Set $G_n=0$, $\sigma_n=T_n=0$,
$\kappa_n=1$ and $Q_n=2$. Then $\Theta_n(u)=2\|J'(u)\|_{X^*}$.
Any ordinary Palais--Smale sequence at $c$ can be indexed by $n_j=j$,
and every weighted PS sequence at $c$ is an ordinary one.
By the covering criterion in
Theorem~\ref{thm:weighted-PS-compactness}\textup{(i)} below,
Definition~\ref{def:PSQ} therefore reduces to $(\PS)_c$ on $X$,
even when $X$ is infinite dimensional and the identity is not compact.

Suppose now that $(T_n)$ satisfies Definition~\ref{def:tame} and
that $(\PS)^Q_c(\{\Omega_n\})$ holds. If there exists a weighted PS
sequence at $c$ in these regions, then $j_n$ is compact whenever
$\Omega_n$ contains an open ball in $X_n$.
Indeed, fix such a sequence and take any $v\in\Omega_n$. Inserting $v$ before a tail of the
sequence preserves both limits in \eqref{eq:weighted-PS}.
Since the supremum in Definition~\ref{def:PSQ}\textup{(ii)} includes every term,
$T_n(v)<\infty$. If $\Omega_n$ contains an open ball $B$ in $X_n$,
it follows that
\[
 B\subset\bigcup_{m=1}^{\infty}j_n^{-1}(\overline{K_m}^{\,Z}).
\]
Each set on the right is closed in $X_n$. By the Baire category
theorem one of them contains an open ball in $B$. Its image is
relatively compact in $Z$ by Definition~\ref{def:tame}. Translation
and rescaling show that $j_n$ is compact. The same argument applies
to the global condition with $C_n$ in place of $\Omega_n$.

\begin{rem}\label{rem:cerami-weight}
If $Q$ satisfies the control conditions on $\{\Omega_n\}$, then so does any larger weight family $\widetilde Q$. Keeping $G_n$ and $\sigma_n$ fixed, we have on these regions
\[
 0\le\Theta_n(u)\le\widetilde\Theta_n(u).
\]
The corresponding sets satisfy
$\widetilde F_m(c;\Omega)\subset F_m(c;\Omega)$.
Every weighted PS sequence
for $\widetilde Q$ in these regions is also one for $Q$. Both
requirements of Definition~\ref{def:local-PSQ} pass to the larger
weights, so $(\PS)^Q_c(\{\Omega_n\})$ implies
$(\PS)^{\widetilde Q}_c(\{\Omega_n\})$ for the same family $(T_n)$.

One may multiply the lower bound in \eqref{eq:weight-control} by the Cerami factor and take
\begin{equation}\label{eq:cerami-weight}
Q_n(u)=\bigl(1+\norm{u}_{X_n}\bigr)\Bigl(1+\norm{G_n(u)}_{L(X_n^*,X_{n+1})}+\kappa_n\Bigr).
\end{equation}
The condition $Q_n(u_n)\mu_n(u_n)\to 0$ incorporates the loss into the derivative bound in the classical Cerami condition
$(1+\norm{u})\norm{J'(u)}\to 0$.
For the relation between the Cerami weight and a change of metric on a fixed space, see \cite[Remark~4.4]{Corvellec1999}.
\end{rem}

\subsection{Limiting critical points from the weighted PS condition}

\begin{assum}\label{ass:limit-framework}
Let $Z$ and $j_n$ be as in Definition~\ref{def:carrier}. Use the
same auxiliary functions $T_n$ in Definition~\ref{def:tame-limit-domain}
and in the global or local weighted Palais--Smale condition.
Assume weak compatibility of the first variations on $U_\infty$
in the sense of Definition~\ref{def:limit-derivative}.
\end{assum}
If $T_n\equiv0$, the bound in Definition~\ref{def:limit-derivative}
is automatic. Weak compatibility must then hold for every sequence
$u_j\in A_{n_j}$ with $n_j\to\infty$ whose images converge in $Z$.
When $J_n=\mathcal J\circ j_n$ for a common $C^1$ functional
$\mathcal J$ as in Proposition~\ref{rem:limit-derivative-identification},
that proposition ensures weak compatibility of the first variations
and compatibility of the functional values.

\Needspace{9\baselineskip}
\begin{thm}\label{thm:weighted-PS-compactness}%
\resultmark{Compactness, limiting critical points and localization}%
Let Assumption~\ref{ass:structure-abstract-weighted-regions} hold
and let $Z$ and $j_n$ be as in Definition~\ref{def:carrier}.
Fix $c\in\R$ and weights $Q_n:C_n\to[1,\infty)$.

\smallskip
\noindent\textup{\textbf{(i) Limits of weighted PS sequences.}}\ Let $\Omega_n\subset C_n$. The finite covering condition for
$F_m(c;\Omega)$ holds if and only if every weighted PS sequence
$u_j\in\Omega_{n_j}$ at $c$ has a subsequence whose images converge
strongly in $Z$. This equivalence is independent of $(T_n)$.
For $\Omega_n=C_n$ the covering condition is precisely
Definition~\ref{def:PSQ}\textup{(i)}.

Suppose now that $(\PS)^Q_c(\{\Omega_n\})$ and
Assumption~\ref{ass:limit-framework} hold. For every such sequence
there exist a subsequence, still denoted by $(u_j)$, and a point
$u_\infty\in U_\infty$ such that
\begin{equation}\label{eq:ps-conv}
j_{n_j}u_j\to u_\infty\quad\text{in } Z,
\end{equation}
and
\begin{equation}\label{eq:ps-critical}
\dJinf(u_\infty)[\phi]=0,\qquad \forall\,\phi\in\Xalg.
\end{equation}
Every subsequential limit in $Z$ satisfies \eqref{eq:ps-critical}.
If the functional values are compatible, then
\begin{equation}\label{eq:ps-value}
J_\infty(u_\infty)=c.
\end{equation}
The continuous extension of $\dJinf(u_\infty)$ to the test space
$\mathcal D$ satisfies
\begin{equation}\label{eq:ps-weak}
\dJinf(u_\infty)[\psi]=0,\qquad \forall\,\psi\in\mathcal{D}.
\end{equation}
Under Assumption \ref{ass:el-identify}, \eqref{eq:ps-weak} implies that $u_\infty$ is a weak solution of the target limiting equation.

\smallskip
\noindent\textup{\textbf{(ii) The limiting critical set.}}\ Let $K_c^\infty$ be the set of all limits in $Z$ of the images
of weighted PS sequences at $c$ with $u_j\in C_{n_j}$. Then
\[
 K_c^\infty=\bigcap_{m\ge1}\overline{F_m(c;C)}^{\,Z}.
\]
If the covering condition in Definition~\ref{def:PSQ}\textup{(i)}
holds, then $K_c^\infty$ is compact and
\[
 K_c^\infty\ne\varnothing
 \quad\Longleftrightarrow\quad
 \text{there exists a weighted PS sequence at }c .
\]
Under $(\PS)^Q_c$ and Assumption~\ref{ass:limit-framework},
every point of $K_c^\infty$ is a limiting critical point.
If, in addition, the functional values are compatible, then
$J_\infty(u)=c$ for every $u\in K_c^\infty$. We call
$K_c^\infty$ the \textup{\textbf{weighted limiting critical set}} at $c$.

\smallskip
\noindent\textup{\textbf{(iii) Localization.}}\ Suppose that Definition~\ref{def:PSQ}\textup{(i)} holds.
For every open set $\mathcal O\subset Z$ containing $K_c^\infty$,
there exist $\delta,\lambda>0$ and $N\in\N$ such that
\[
 n\ge N,\quad u\in C_n,\quad |J_n(u)-c|\le\delta,\quad
 \Theta_n(u)\le\lambda\quad\Longrightarrow\quad j_nu\in\mathcal O .
\]
In particular, if $K_c^\infty=\varnothing$, we may take
$\mathcal O=\varnothing$. Then $\Theta_n(u)>\lambda$ whenever
$n\ge N$, $u\in C_n$ and $|J_n(u)-c|\le\delta$.
Conversely, compactness of $K_c^\infty$ and the stated localization
for every such $\mathcal O$ imply Definition~\ref{def:PSQ}\textup{(i)}.
\end{thm}

\begin{proof}
\textup{(i)} Assume first that the covering condition holds on
$\{\Omega_n\}$. Let $u_j\in\Omega_{n_j}$ be a weighted PS sequence
at $c$. For each fixed $m$, we have
\[
 n_j\ge m,\qquad |J_{n_j}(u_j)-c|+\Theta_{n_j}(u_j)\le 1/m
\]
for all sufficiently large $j$. Given $\varepsilon>0$, choose $m$
so that finitely many open $\varepsilon$-balls cover $F_m(c;\Omega)$.
They cover the images of all but finitely many terms of the sequence.
Adding one ball for each remaining image proves that
$\{j_{n_j}u_j:j\ge1\}$ is totally bounded. Its closure in the
Banach space $Z$ is compact, so the images admit a strongly
convergent subsequence.

Conversely, if the covering condition fails, there is an
$\varepsilon>0$ such that no $F_m(c;\Omega)$ admits a finite cover
by open $\varepsilon$-balls. Choose $z_1\in F_1(c;\Omega)$.
Having chosen $z_1,\ldots,z_{m-1}$, choose $z_m\in F_m(c;\Omega)$
outside the open $\varepsilon$-balls centered at these points.
Write $z_m=j_{n_m}u_m$, where
\[
 n_m\ge m,\qquad u_m\in\Omega_{n_m},\qquad
 |J_{n_m}(u_m)-c|+\Theta_{n_m}(u_m)\le 1/m .
\]
Then $(u_m)$ is a weighted PS sequence at $c$. Since
$\|z_m-z_k\|_Z\ge\varepsilon$ for $k<m$, its images have no Cauchy
subsequence. This proves the equivalence.

Assume now $(\PS)^Q_c(\{\Omega_n\})$ and
Assumption~\ref{ass:limit-framework}. By Definition~\ref{def:local-PSQ},
$\sup_j T_{n_j}(u_j)<\infty$. Along any convergent subsequence
of the images, write $j_{n_j}u_j\to u_\infty$ in $Z$.
Since $u_j\in C_{n_j}\subset A_{n_j}$, the bound on $T_{n_j}(u_j)$
places $u_\infty$ in $U_\infty$ by Definition~\ref{def:tame-limit-domain}.
As $Q_n\ge1$ and $\Theta_{n_j}(u_j)\to0$, we have
\[
\mu_{n_j}(u_j)=\norm{J_{n_j}'(u_j)}_{X_{n_j}^*}\to 0.
\]
Fix $\phi\in\Xalg$ and choose $m\ge1$ and $v\in X_m$ with $\phi=j_m v$. For all sufficiently large $j$ we have $n_j\ge m$, so $\norm{i_{m,n_j}v}_{X_{n_j}}\le\norm{v}_{X_m}$ by Lemma~\ref{lem:norm-decay}. Consequently,
\[
\abs{J_{n_j}'(u_j)\bigl(i_{m,n_j}v\bigr)}\le \norm{J_{n_j}'(u_j)}_{X_{n_j}^*}\norm{i_{m,n_j}v}_{X_{n_j}}\le \mu_{n_j}(u_j)\norm{v}_{X_m}\to 0.
\]
By the definition of the limiting directional derivative and weak compatibility,
\[
\dJinf(u_\infty)[j_m v]=\lim_{j\to\infty} J_{n_j}'(u_j)\bigl(i_{m,n_j}v\bigr)=0.
\]
This proves \eqref{eq:ps-critical}.

Since $J_{n_j}(u_j)\to c$, we have $u_\infty\in D_{\mathrm{val}}$ by Definition~\ref{def:value-compat}. If the functional values are compatible, their limit $c$ is $J_\infty(u_\infty)$, as asserted in \eqref{eq:ps-value}.

By Corollary~\ref{cor:dense-extension}, \eqref{eq:ps-critical}
implies \eqref{eq:ps-weak}. Under Assumption~\ref{ass:el-identify}
this identity is the weak formulation of the limiting equation.

\textup{(ii)} Take $\Omega_n=C_n$. The images of a weighted PS
sequence at $c$ eventually lie in each $F_m(c;C)$, so any limit
belongs to the intersection of the closures. Conversely, if $z$
belongs to this intersection, choose $z_m\in F_m(c;C)$ with
$\|z_m-z\|_Z<1/m$. For each $m$ there exist $n_m\ge m$ and
$u_m\in C_{n_m}$ such that $z_m=j_{n_m}u_m$ and
\[
 |J_{n_m}(u_m)-c|+\Theta_{n_m}(u_m)\le 1/m .
\]
Thus $(u_m)$ is a weighted PS sequence at $c$ whose images
converge to $z$, proving the identity.

In particular, $K_c^\infty$ is closed. Assume now the covering
condition in Definition~\ref{def:PSQ}\textup{(i)}.
Given $\varepsilon>0$, cover some $F_m(c;C)$ by finitely many
open balls of radius $\varepsilon/2$.
The corresponding closed balls cover $\overline{F_m(c;C)}^{\,Z}$
and hence $K_c^\infty$. Thus $K_c^\infty$ is totally bounded
and complete, so it is compact. By \textup{(i)}, if a weighted PS
sequence at $c$ exists, its images have a subsequence converging to
a point of $K_c^\infty$. The converse follows from the definition
of the set. Under the full weighted condition and
Assumption~\ref{ass:limit-framework}, applying \textup{(i)} to a
sequence realizing each point proves criticality and, when the
values are compatible, the energy identity.

\textup{(iii)} Suppose that localization fails for an open set
$\mathcal O$ containing $K_c^\infty$. Taking $N=j$ and
$\delta=\lambda=1/j$, we can choose $n_j\ge j$ and $u_j\in C_{n_j}$
such that
\[
 |J_{n_j}(u_j)-c|\le 1/j,\qquad \Theta_{n_j}(u_j)\le 1/j,\qquad
 j_{n_j}u_j\notin\mathcal O .
\]
Part \textup{(i)} yields a subsequence whose images converge in $Z$.
Its limit lies in $K_c^\infty$ by definition and in the closed
set $Z\setminus\mathcal O$, a contradiction. When $K_c^\infty$
is empty, take $\mathcal O=\varnothing$.

For the converse, fix $\varepsilon>0$ and cover the compact set
$K_c^\infty$ by finitely many open $\varepsilon$-balls. Let
$\mathcal O$ be their union, taking the empty union if
$K_c^\infty=\varnothing$. Choose $\delta,\lambda,N$ by localization
and take $m\ge N$ with $1/m\le\min\{\delta,\lambda\}$. Then
$F_m(c;C)\subset\mathcal O$, as required.
\end{proof}

\begin{rem}\label{rem:existence-without-hessian}
In Theorem~\ref{thm:weighted-PS-compactness} the finite coverings
on $C_n$ alone yield compactness of $K_c^\infty$ and localization.
The bound on $(T_n)$
allows us to apply weak compatibility at each limit. By
\eqref{eq:fixed-direction-control}, the derivatives tend to zero
in each fixed test direction, which proves criticality.
In applications, $G_n$, $Q_n$ and $\sigma_n$ allow one to deduce the required a priori bounds or residual estimates from the weighted derivative bounds.
Once compactness and weak compatibility are available, the criticality argument requires no inverse Hessian.

For independently selected points the summability condition $\sum_n\nu_n(u_n)<\infty$ alone does not control the differences between successive points.
For an iteration satisfying $u_{n+1}=i_nu_n+H_n(u_n)$, however, it follows from \eqref{eq:carrier-compat} and \eqref{eq:carrier-norm} that
\[
 \norm{j_{n+1}u_{n+1}-j_nu_n}_Z=\norm{j_{n+1}H_n(u_n)}_Z
 \le C_Z\nu_n(u_n).
\]
Summing over consecutive levels, we obtain
\[
 \norm{j_m u_m-j_n u_n}_Z\le C_Z\sum_{k=n}^{m-1}\nu_k(u_k)
 \qquad(m>n).
\]
Hence the sequence is Cauchy if the correction norms are summable. For independently selected points, convergence of the whole sequence also follows if every subsequence has a convergent subsequence in $Z$ and all subsequential limits coincide.
\end{rem}

\subsection{Producing weighted PS sequences by a deformation lemma}\label{subsec:deformation-produces-PS}

\begin{assum}\label{ass:structure-abstract-minimax-tube}
Let $c_n\in\R$, $\varepsilon_n>0$, and $\delta_n>0$, and let $S_n\subset X_n$ be nonempty and compact. Denote the intersection of the energy band with the closed neighborhood by
\begin{equation}\label{eq:energy-band}
R_n:=J_n^{-1}\bigl([c_n-2\varepsilon_n,\, c_n+2\varepsilon_n]\bigr)\cap (S_n)_{2\delta_n}^{(n)}.
\end{equation}
Increasing the neighborhood radius to $3\delta_n$, write
\begin{equation}\label{eq:energy-tube}
\widehat{R}_n:=J_n^{-1}\bigl([c_n-2\varepsilon_n,\, c_n+2\varepsilon_n]\bigr)\cap (S_n)_{3\delta_n}^{(n)},
\end{equation}
where $(S_n)_r^{(n)}$ is the closed $r$-neighborhood of $S_n$ in the $X_n$ norm. Assume that $(S_n)_{3\delta_n}^{(n)}\subset U_n$, $\widehat{R}_n\subset\Omega_n\subset C_n$, and that the weight $Q_n:C_n\to[1,+\infty)$ satisfies
\begin{equation}\label{eq:weight-bound}
C_{Q,n}:=\sup\bigl(\{1\}\cup Q_n(\widehat R_n)\bigr)<+\infty.
\end{equation}
\end{assum}

\begin{prop}\label{prop:weighted-minimax-selection}%
\resultmark{Selection by deformation}%
Let Assumptions~\ref{ass:structure-abstract-weighted-regions}
and~\ref{ass:structure-abstract-minimax-tube} hold. Fix $n$.

\smallskip
\noindent\textup{(i)} If
\begin{equation}\label{eq:weighted-lower-bound}
Q_n(u)\mu_n(u)>\frac{4C_{Q,n}\varepsilon_n}{\delta_n}\qquad (u\in R_n),
\end{equation}
then there exists a deformation $\eta_n$ generated by a descending pseudogradient flow and satisfying \textup{(D1)--(D3)} and \textup{(D5)} of Theorem \ref{thm:quantitative-deformation} with $S=S_n$, $c=c_n$, $\varepsilon=\varepsilon_n$, and $\delta=\delta_n$. Writing $J_n^a=\{u\in U_n:J_n(u)\le a\}$, we have
\[
 \eta_n\bigl(1,J_n^{c_n+\varepsilon_n}\cap S_n\bigr)
 \subset J_n^{c_n-\varepsilon_n}\cap (S_n)_{\delta_n}^{(n)}.
\]

\smallskip
\noindent\textup{(ii)} Suppose that the class defining the minimax
level $c_n$ precludes the inclusion in \textup{(i)} for every
deformation satisfying \textup{(D1)--(D3)} and \textup{(D5)}.
Then there exists $u_n\in R_n$ such that
\begin{equation}\label{eq:weighted-selection-energy}
\abs{J_n(u_n)-c_n}\le 2\varepsilon_n,\qquad \dist_{X_n}(u_n,S_n)\le 2\delta_n,
\end{equation}
and
\begin{equation}\label{eq:weighted-selection-weighted}
Q_n(u_n)\mu_n(u_n)\le \frac{4C_{Q,n}\varepsilon_n}{\delta_n}.
\end{equation}
If, in addition, the weight family $Q$ satisfies the control conditions of Definition \ref{def:weight} on $\{R_n\}$, then
\begin{equation}\label{eq:weighted-selection-Theta}
\Theta_n(u_n)\le \frac{12C_{Q,n}\varepsilon_n}{\delta_n}.
\end{equation}
Suppose that the minimax class precludes this lowering and the control conditions hold on $R_n$ for all sufficiently large $n$. If
\begin{equation}\label{eq:weighted-rate}
c_n\to c,\qquad \varepsilon_n\to 0,\qquad \frac{C_{Q,n}\varepsilon_n}{\delta_n}\to 0,
\end{equation}
then the points so selected form a weighted Palais--Smale sequence with loss at level $c$ in the sense of Definition \ref{def:weighted-PS}.
\end{prop}

\begin{proof}
(i) We check the hypotheses of Theorem~\ref{thm:quantitative-deformation} with $S=S_n$, $c=c_n$, $\varepsilon=\varepsilon_n$
and $\delta=\delta_n$. Since $R_n\subset\widehat R_n$, \eqref{eq:weight-bound} implies that
$Q_n\le C_{Q,n}$ on $R_n$. Dividing \eqref{eq:weighted-lower-bound} by $Q_n(u)$, we obtain
\[
\mu_n(u)>\frac{C_{Q,n}}{Q_n(u)}\frac{4\varepsilon_n}{\delta_n}
 \ge\frac{4\varepsilon_n}{\delta_n},\qquad u\in R_n.
\]
Here $R_n$ is the intersection of the energy band with the closed $2\delta_n$-neighborhood of $S_n$. The closed $3\delta_n$-neighborhood lies in $U_n$ by hypothesis.
The theorem therefore applies, and by \textup{(D4)} we have
\[
 \eta_n(1,J_n^{c_n+\varepsilon_n}\cap S_n)
 \subset J_n^{c_n-\varepsilon_n}\cap(S_n)_{\delta_n}^{(n)}.
\]
The flow uses a pseudogradient vector field of norm at most $1$ and a locally Lipschitz cutoff. Since $Q_n$ enters only through the lower bound for the derivative norm, continuity of $Q_n$ is not required.

(ii) If \eqref{eq:weighted-lower-bound} held throughout $R_n$,
part \textup{(i)} would yield the inclusion excluded by the minimax
class. Thus \eqref{eq:weighted-lower-bound} fails at some $u_n\in R_n$. This point satisfies \eqref{eq:weighted-selection-energy} and \eqref{eq:weighted-selection-weighted}. If $Q$ satisfies the control conditions of Definition~\ref{def:weight} on $\{R_n\}$, then by Lemma~\ref{lem:weight-controls-all},
\[
\Theta_n(u_n)\le 3Q_n(u_n)\mu_n(u_n)\le \frac{12C_{Q,n}\varepsilon_n}{\delta_n},
\]
which proves \eqref{eq:weighted-selection-Theta}. Under \eqref{eq:weighted-rate}, the bounds in \eqref{eq:weighted-selection-energy} and \eqref{eq:weighted-selection-Theta} imply $J_n(u_n)\to c$ and $\Theta_n(u_n)\to0$, respectively. These are the two limits in Definition~\ref{def:weighted-PS}.
\end{proof}

\begin{rem}\label{rem:non-circular}
When applying Proposition~\ref{prop:weighted-minimax-selection}, one must choose the nearly optimal set $S_n$, the energy parameter $\varepsilon_n$ and the radius $\delta_n$ together. The closed neighborhood must lie in $U_n$, and the bound for the weight must satisfy \eqref{eq:weighted-rate} for the same choices. Any a priori estimates depending on these parameters or sets must also hold for those choices. Decreasing $\varepsilon_n$ after fixing $S_n$ may destroy near optimality.
\end{rem}

\section{Deformation within a level and discrete deformation between levels}\label{sec:6}

On the nested Banach scale of Section~\ref{sec:1},
\[
X=\{(X_n,\norm{\cdot}_n),\, i_n:X_n\to X_{n+1}\}_{n\ge 1},
\]
we use two kinds of deformation. For the minimax arguments in Sections~\ref{sec:8}--\ref{sec:10} we work in a fixed space $X_n$, where the pseudogradient flow acts by homeomorphisms. To deform a set across successive levels, we take a descent step in $X_n$ and then apply the embedding $i_n$. The resulting Euler scheme is
\[
u_{n+1}=i_n\bigl(u_n+h_nY_n(u_n)\bigr).
\]
Here $Y_n(u_n)\in X_n$ is a truncated descent direction and $h_n>0$ is the Euler step size. The embedding may entail a loss of regularity or analytic width. In the common ambient space $Z$, compatibility of the vector fields with the embeddings $j_n:X_n\to Z$ allows us to write the same recurrence as
\[
z_{n+1}=z_n+h_nV_n(z_n),\qquad z_n=j_nu_n.
\]

In both constructions we use the functionals $J_n\in C^1(U_n,\R)$ of Assumption~\ref{ass:layer-functional} and write
\[
J_n^a:=\{u\in U_n:\, J_n(u)\le a\}.
\]

\subsection{A deformation lemma within a level}\label{subsec:intra-layer-deformation}

We first construct a flow that lowers the energy near a prescribed set while fixing all points outside a slightly larger neighborhood.

\begin{lem}\label{lem:pseudo-gradient}
Fix $n\ge1$. Let $U_n$ be open in $X_n$, let $J_n\in C^1(U_n,\R)$ and set
\[
 \mathcal Y_n:=\{u\in U_n:J_n'(u)\ne0\}.
\]
There exists a locally Lipschitz pseudogradient vector field
$W_n:\mathcal Y_n\to X_n$ such that
\[
 \norm{W_n(u)}_n\le1,\qquad
 J_n'(u)[W_n(u)]\ge\tfrac12\norm{J_n'(u)}_{X_n^*}
 \qquad(u\in\mathcal Y_n).
\]
If $X_n$ is a Hilbert space and $\nabla_n J_n$ is locally Lipschitz
on $\mathcal Y_n$, one may take
\[
 W_n(u)=\frac{\nabla_n J_n(u)}{\norm{\nabla_n J_n(u)}_n}.
\]
\end{lem}

\begin{proof}
We use the pseudogradient construction of Palais~\cite{Palais1966}.
For $v\in\mathcal Y_n$ we have $\mu_n(v)=\norm{J_n'(v)}_{X_n^*}>0$.
By the definition of the dual norm, there exists $e_v\in X_n$ such that
\[
 \norm{e_v}_n\le1,\qquad J_n'(v)[e_v]>\tfrac12\mu_n(v).
\]
By continuity of $J_n'$, the same direction $e_v$ satisfies
$J_n'(u)[e_v]>\tfrac12\mu_n(u)$ for all $u$ in some open
neighborhood $O_v$ of $v$ in $\mathcal Y_n$.

As a metric space, $\mathcal Y_n$ is paracompact. Choose a locally
finite open refinement $\{O_\alpha\}$ of the cover $\{O_v\}$ and,
for each $\alpha$, choose $v_\alpha$ such that $O_\alpha\subset O_{v_\alpha}$.
For $u\in\mathcal Y_n$ set
\[
 d_\alpha(u)=\dist_n(u,\mathcal Y_n\setminus O_\alpha),\qquad
 D(u)=\sum_\alpha d_\alpha(u),
\]
with $d_\alpha\equiv1$ if $O_\alpha=\mathcal Y_n$.
Each $d_\alpha$ is $1$-Lipschitz and is positive precisely on $O_\alpha$.
Thus $D$ is a locally finite sum of Lipschitz functions and is
strictly positive. Its reciprocal is locally Lipschitz, so the functions
$\psi_\alpha=d_\alpha/D$ form a locally Lipschitz partition of unity
on $\mathcal Y_n$.

Define
\[
 W_n(u)=\sum_\alpha\psi_\alpha(u)e_{v_\alpha}.
\]
This sum is locally finite, so $W_n$ is locally Lipschitz.
As a convex combination of vectors in the closed unit ball,
$W_n(u)$ has norm at most $1$. Whenever $\psi_\alpha(u)>0$, we have
$u\in O_\alpha\subset O_{v_\alpha}$ and hence
$J_n'(u)[e_{v_\alpha}]>\tfrac12\mu_n(u)$. It follows that
\[
 J_n'(u)[W_n(u)]
 =\sum_\alpha\psi_\alpha(u)J_n'(u)[e_{v_\alpha}]
 \ge\tfrac12\mu_n(u)\sum_\alpha\psi_\alpha(u)
 =\tfrac12\mu_n(u).
\]
Finally, if $X_n$ is a Hilbert space and $\nabla_n J_n$ is locally
Lipschitz on $\mathcal Y_n$, so is the normalized gradient, since
the denominator is locally bounded away from zero. This field has
unit norm and satisfies $J_n'(u)[W_n(u)]=\norm{\nabla_n J_n(u)}_n=\mu_n(u)$.
\end{proof}

For $S\subset X_n$ and $r\ge0$, write
\[
S_r^{(n)}:=\{u\in X_n:\, \dist_n(u,S)\le r\},
\]
where $\dist_n$ is induced by the norm $\norm{\cdot}_n$. We set $\dist_n(u,\emptyset)=+\infty$.

\begin{lem}\label{lem:bounded-layer-flow}
Fix $n$. Let $V:X_n\to X_n$ be locally Lipschitz, with $\norm{V(u)}_n\le M$,
and suppose that $V=0$ on $X_n\setminus U_n$. Then $V$ generates a global flow of homeomorphisms $F_s:X_n\to X_n$, $s\in\R$, satisfying
\[
 F_s^{-1}=F_{-s},\qquad F_s(U_n)=U_n,\qquad
 \norm{F_s(u)-u}_n\le M|s|.
\]
If $J_n'(u)V(u)\le0$ on $U_n$, then $J_n(F_s(u))\le J_n(u)$ for $u\in U_n$ and $s\ge0$.
If a linear isometric group action preserves $U_n$ and $V(gu)=gV(u)$, then $F_s(gu)=gF_s(u)$.
\end{lem}
\begin{proof}
Since $V$ is locally Lipschitz, the initial value problem has a unique local solution through each $u\in X_n$. Integrating the equation between two times $s,t$ in its maximal interval of existence, we find
\[
 \norm{F_s(u)-F_t(u)}_n\le M|s-t|.
\]
At any finite endpoint of the maximal interval the trajectory would therefore be Cauchy. By completeness of $X_n$ it would have a limit there. The local solution through this limit would extend the trajectory beyond the endpoint, contrary to maximality. Thus the flow exists for all real times. The estimate with $t=0$ bounds its displacement.

Uniqueness implies $F_s\circ F_t=F_{s+t}$. By continuous dependence on initial data, $F_s$ is a homeomorphism with inverse $F_{-s}$. Since every point outside $U_n$ is fixed, $F_s(U_n)=U_n$. The energy inequality follows by integrating the chain rule along the trajectory. Finally, under the equivariance assumption, $gF_s(u)$ and $F_s(gu)$ solve the same initial value problem and hence coincide.
\end{proof}

\Needspace{7\baselineskip}
\begin{thm}\label{thm:quantitative-deformation}%
\resultmark{Deformation at a fixed level}%
Fix $n\ge 1$. Let $J_n\in C^1(U_n,\R)$, $S\subset X_n$, $c\in\R$, $\varepsilon>0$, and $\delta>0$. Suppose that
\[
S_{3\delta}^{(n)}\subset U_n,
\]
and that the derivative norm within the level has the lower bound
\[
\norm{J_n'(u)}_{X_n^*}\ge \frac{4\varepsilon}{\delta},\qquad u\in J_n^{-1}\bigl([c-2\varepsilon,c+2\varepsilon]\bigr)\cap S_{2\delta}^{(n)}.
\]
Then there exists a continuous map $\eta_n:[0,1]\times X_n\to X_n$ satisfying:
\begin{enumerate}[label=(D\arabic*),leftmargin=2.8em]
\item $\eta_n(0,u)=u$;
\item If $u\notin J_n^{-1}([c-2\varepsilon,c+2\varepsilon])\cap S_{2\delta}^{(n)}$, then $\eta_n(t,u)=u$ for $0\le t\le 1$;
\item for all $u\in U_n$, we have $\eta_n(t,u)\in U_n$ and $J_n(\eta_n(t,u))\le J_n(u)$ for $0\le t\le 1$;
\item the following inclusion holds:
\[
\eta_n\bigl(1,\, J_n^{c+\varepsilon}\cap S\bigr)\subset J_n^{c-\varepsilon}\cap S_{\delta}^{(n)}.
\]
\item for every fixed $t\in[0,1]$, the map $\eta_n(t,\cdot)$ is a homeomorphism of $X_n$,
and $\eta_n(t,U_n)=U_n$. Thus $\eta_n|_{[0,1]\times U_n}$ is a homotopy in $U_n$ between the identity and
$\eta_n(1,\cdot)|_{U_n}$.
\end{enumerate}
\end{thm}

\begin{proof}
If $S=\emptyset$, take $\eta_n(t,u)=u$. For $S\ne\emptyset$, choose $W_n$ by Lemma~\ref{lem:pseudo-gradient}.
Choose a Lipschitz function $\chi_1:\R\to[0,1]$ such that
\[
\chi_1(s)=1,\quad s\in[c-\varepsilon,c+\varepsilon],\qquad \chi_1(s)=0,\quad s\notin[c-2\varepsilon,c+2\varepsilon].
\]
Also choose a Lipschitz function $\chi_2:[0,+\infty)\to[0,1]$ such that
\[
\chi_2(r)=1,\quad r\in[0,\delta],\qquad \chi_2(r)=0,\quad r\ge 2\delta.
\]
Define the cutoff
\[
\chi(u):=\chi_1\bigl(J_n(u)\bigr)\chi_2\bigl(\dist_n(u,S)\bigr),\qquad u\in U_n.
\]
Since $J_n\in C^1(U_n,\R)$ and the distance function $\dist_n(\cdot,S)$ is $1$-Lipschitz, $\chi$ is locally Lipschitz on $U_n$, with $0\le \chi\le 1$.

Define the truncated pseudogradient field
\[
V_n(u):=
\begin{cases}
-\chi(u)W_n(u), & J_n'(u)\ne 0,\\[2pt]
0, & J_n'(u)=0.
\end{cases}
\]
If $\chi(u)\ne 0$, then
\[
J_n(u)\in[c-2\varepsilon,c+2\varepsilon],\qquad \dist_n(u,S)<2\delta.
\]
Hence
\[
u\in J_n^{-1}\bigl([c-2\varepsilon,c+2\varepsilon]\bigr)\cap S_{2\delta}^{(n)}\subset J_n^{-1}\bigl([c-2\varepsilon,c+2\varepsilon]\bigr)\cap S_{3\delta}^{(n)}.
\]
Thus $\mu_n(u)\ge\frac{4\varepsilon}{\delta}>0$ wherever $\chi(u)\ne0$.
Near each critical point, $\mu_n<\frac{4\varepsilon}{\delta}$ by continuity, so both $\chi$ and $V_n$ vanish in a neighborhood of that point.
On $\mathcal Y_n$, both $W_n$ and $\chi$ are locally Lipschitz.
Hence $V_n$ is locally Lipschitz on $U_n$ and $\norm{V_n(u)}_n\le1$.

Extend $V_n$ by zero on $X_n\setminus U_n$. Since $S_{3\delta}^{(n)}\subset U_n$,
\[
\dist_n\bigl(S_{2\delta}^{(n)},X_n\setminus U_n\bigr)\ge\delta.
\]
The zero extension therefore vanishes near the boundary of the domain and is a locally Lipschitz vector field on all of $X_n$ with norm at most $1$.
By Lemma~\ref{lem:pseudo-gradient} on $\mathcal Y_n$ and the definition of $V_n$ at critical points,
\[
 J_n'(u)V_n(u)\le-\tfrac12\chi(u)\mu_n(u)\le0,
 \qquad u\in U_n.
\]
Thus all the hypotheses of Lemma \ref{lem:bounded-layer-flow} hold.
Denote its global flow in both time directions by $F_{n,s}$, and set
\[
 \xi(s,u):=F_{n,s}(u),\qquad
 \eta_n(t,u):=F_{n,\delta t}(u).
\]
That lemma directly yields (D1), (D3), and (D5), as well as
$\norm{\xi(s,u)-u}_n\le s$ for $0\le s\le\delta$.
At the points in (D2), $V_n(u)=0$. By uniqueness, the trajectory through each such point is constant.

To prove (D4), take $u\in J_n^{c+\varepsilon}\cap S$ and write $\xi(s)=\xi(s,u)$. If $J_n(\xi(s_0))\le c-\varepsilon$ for some $s_0\in[0,\delta]$, then $J_n(\xi(\delta))\le c-\varepsilon$ by monotonicity. Since $u\in S$ and $\norm{\xi(\delta)-u}_n\le \delta$, we also have $\xi(\delta)\in S_{\delta}^{(n)}$.

Suppose now that $J_n(\xi(s))>c-\varepsilon$ for all $s\in[0,\delta]$. Since $J_n(\xi(s))\le J_n(u)\le c+\varepsilon$, we have
\[
J_n\bigl(\xi(s)\bigr)\in[c-\varepsilon,c+\varepsilon],\qquad 0\le s\le \delta,
\]
and
\[
\dist_n\bigl(\xi(s),S\bigr)\le \norm{\xi(s)-u}_n\le \delta.
\]
Consequently,
\[
\chi_1\bigl(J_n(\xi(s))\bigr)=1,\qquad \chi_2\bigl(\dist_n(\xi(s),S)\bigr)=1,
\]
that is, $\chi(\xi(s))=1$. Along this part of the flow, the pseudogradient inequality and the lower bound for $\mu_n$ imply
\[
\frac{d}{ds}J_n\bigl(\xi(s)\bigr)\le -\frac12\norm{J_n'\bigl(\xi(s)\bigr)}_{X_n^*}\le -\frac12\cdot\frac{4\varepsilon}{\delta}=-\frac{2\varepsilon}{\delta}.
\]
Integration yields
\[
J_n\bigl(\xi(\delta)\bigr)\le J_n(u)-2\varepsilon\le c+\varepsilon-2\varepsilon=c-\varepsilon.
\]
This contradicts the assumption that the energy stays above $c-\varepsilon$ throughout $[0,\delta]$. Thus the trajectory reaches $J_n^{c-\varepsilon}$ by time $\delta$.

Hence
\[
\eta_n(1,u)=\xi(\delta,u)\in J_n^{c-\varepsilon}\cap S_{\delta}^{(n)}.
\]
This proves (D4).
\end{proof}

\subsection{The Euler scheme between levels and vector fields in the common ambient space}\label{subsec:euler-orbit}

Successive Euler maps act on different level spaces. To estimate the displacement and the dependence on the initial point in a single norm, we represent each step by a map on $Z$.

\begin{assum}\label{ass:carrier-field}
For each $n\ge1$, let $Y_n:U_n\to X_n$ be the direction of the Euler step at level $n$.
Suppose that there exist a map $V_n:Z\to Z$ and constants $L^Z_n,M_n>0$ such that
\[
\norm{V_n(z)-V_n(w)}_Z\le L^Z_n\norm{z-w}_Z,\qquad z,w\in Z,
\]
and
\[
\norm{V_n(z)}_Z\le M_n,\qquad z\in Z.
\]
Moreover, $V_n$ is compatible with the truncated pseudogradient direction $Y_n$ within level $n$ on $j_n(U_n)$, in the sense that
\[
V_n(j_n u)=j_n Y_n(u),\qquad u\in U_n.
\]
\end{assum}

\begin{rem}\label{rem:local-lipschitz}
For a given family of trajectories, the following local conditions suffice for the Euler maps on an invariant neighborhood.
\begin{enumerate}[label=(\roman*),leftmargin=2.5em]
\item On a neighborhood $\mathcal U\subset Z$, the field $V_n$ is Lipschitz with constant $L_n^Z$, satisfies $\norm{V_n(z)}_Z\le M_n$, and agrees with $j_nY_n(u)$ at every $z=j_nu\in\mathcal U$ with $u\in U_n$.
\item $\mathcal{U}$ contains the images of all relevant trajectories and paths;
\item $\mathcal{U}$ is invariant under the subsequent Euler maps $\Phi_n$, that is, $\Phi_n(\mathcal{U})\subset\mathcal{U}$.
\end{enumerate}
Under these local conditions the bound by $\sum_{n=1}^{N-1}h_nM_n$ in Theorem~\ref{thm:finite-layer-deformation}\textup{(D5)} applies to trajectories in $\mathcal U$.
If $Z$ is a Hilbert space, the Kirszbraun--Valentine theorem~\cite{Valentine1945} extends each $V_n$ to $Z$ without increasing its Lipschitz constant. Composing the extension with the metric projection onto the closed ball of radius $M_n$ centered at zero preserves its values on $\mathcal U$ and hence the original trajectories. The extension need not agree with $j_nY_n$ outside $\mathcal U$.
\end{rem}

\begin{defn}\label{def:structure-abstract-euler-maps}
Given step sizes $h_n>0$, define the Euler map at step $n$ in the common ambient space by
\[
 \Phi_n:Z\to Z,\qquad \Phi_n(z):=z+h_nV_n(z).
\]
For $n\ge2$, define the finite composition
\[
 \Psi_{1,n}:=\Phi_{n-1}\circ\cdots\circ\Phi_1,
 \qquad \Psi_{1,1}:=\Id_Z.
\]
\end{defn}

\begin{rem}\label{rem:Psi-notation}
We write $\Psi_{1,n}$ for the composition of Euler maps and $\Psi_{\sigma_0,\sigma}$ for the continuous deformation of Section~\ref{sec:7}. We reserve $\Theta_n$ for the weighted quantity in Definition~\ref{def:Theta}.
\end{rem}

\begin{defn}\label{def:euler-orbit}
Starting from $u_1\in U_1$, suppose the recurrence
\[
u_{n+1}:=i_n\bigl(u_n+h_nY_n(u_n)\bigr),\qquad n\ge 1,
\]
is well defined at all levels under consideration. The resulting points
\[
u_1\in X_1,\quad u_2\in X_2,\quad \dots
\]
are the iterates of the \textbf{Euler scheme between levels}. Their images in the common ambient space are
\[
z_n:=j_nu_n\in Z.
\]
\end{defn}

\Needspace{5\baselineskip}
\begin{lem}\label{lem:euler-lift}
Under Assumption \ref{ass:carrier-field}, the Euler maps have the following properties.
\begin{enumerate}[label=\textup{(\roman*)},leftmargin=2.8em]
\item For every $n\ge1$,
\[
 \Lip(\Phi_n)\le1+h_nL_n^Z,\qquad
 \Lip(\Psi_{1,n})\le\prod_{k=1}^{n-1}(1+h_kL_k^Z).
\]
Here the empty product is taken to be $1$.
\item For every $u\in U_n$,
\[
 \Phi_n(j_nu)=j_{n+1}\Bigl(i_n\bigl(u+h_nY_n(u)\bigr)\Bigr).
\]
In particular, this image belongs to $j_{n+1}(X_{n+1})$.
\item If $\{u_n\}$ is generated by the Euler scheme between levels and $z_n:=j_nu_n$, then
\[
 z_{n+1}=\Phi_n(z_n),\qquad
 z_{n+1}-z_n=h_nj_nY_n(u_n).
\]
If also $\|Y_n(u_n)\|_n\le1$, then
\[
 \|z_{n+1}-z_n\|_Z\le C_Zh_n.
\]
\end{enumerate}
\end{lem}
\begin{proof}
\textup{(i)} For $z,w\in Z$, the Lipschitz bound on $V_n$ implies
\[
 \begin{aligned}
 \|\Phi_n(z)-\Phi_n(w)\|_Z
 &\le\|z-w\|_Z+h_n\|V_n(z)-V_n(w)\|_Z\\
 &\le(1+h_nL_n^Z)\|z-w\|_Z.
 \end{aligned}
\]
Multiplying the bounds for the successive Euler maps proves the estimate for $\Psi_{1,n}$.

\textup{(ii)} For $u\in U_n$ the vector $u+h_nY_n(u)$ lies in $X_n$, the domain of $i_n$. By compatibility of the vector fields and embeddings,
\[
 \begin{aligned}
 \Phi_n(j_nu)
 &=j_nu+h_nV_n(j_nu)\\
 &=j_n\bigl(u+h_nY_n(u)\bigr)\\
 &=j_{n+1}\Bigl(i_n\bigl(u+h_nY_n(u)\bigr)\Bigr).
 \end{aligned}
\]

\textup{(iii)} By the recurrence and the identity $j_{n+1}i_n=j_n$, we have
\[
 \begin{aligned}
 z_{n+1}-z_n
 &=j_{n+1}i_n\bigl(u_n+h_nY_n(u_n)\bigr)-j_nu_n\\
 &=h_nj_nY_n(u_n)=h_nV_n(z_n).
 \end{aligned}
\]
Thus $z_{n+1}=\Phi_n(z_n)$. If $\|Y_n(u_n)\|_n\le1$, the uniform bound on $\|j_n\|$ implies
\[
 \|z_{n+1}-z_n\|_Z
 \le h_nC_Z\|Y_n(u_n)\|_n\le C_Zh_n.
\]
\end{proof}

\subsection{Constraint sets, descent sets, and one-step descent between levels}\label{subsec:one-step}

\begin{defn}\label{def:structure-abstract-discrete-constraints}
In this subsection, fix $c\in\R$, $\varepsilon>0$, and an integer $N\ge2$. Take a closed set $S_1\subset U_1$, and define
\[
S_n:=i_{1,n}(S_1),\qquad \Delta_1:=0,\qquad \Delta_n:=\sum_{k=1}^{n-1}h_k,\quad h_k>0.
\]
Then $i_n(S_n)=S_{n+1}$. Fix $r_n\ge0$ for $1\le n<N$ and set
\[
R_n^{(N)}:=\sum_{k=n}^{N-1}r_k\quad(n<N),\qquad R_N^{(N)}:=0,\qquad
\widehat J_n^{(N)}(u):=J_n(u)+R_n^{(N)}.
\]
For $n<N$ we have $R_n^{(N)}=r_n+R_{n+1}^{(N)}$. Define the constraint set and the descent set by
\[
W_n^{(N)}:=\{u\in U_n:\widehat J_n^{(N)}(u)\le c+\varepsilon+R_1^{(N)},\ \dist_n(u,S_n)\le\Delta_n\},
\]
\[
A_n^{(N)}:=\{u\in W_n^{(N)}:\widehat J_n^{(N)}(u)>c-\varepsilon\}.
\]
Also take $\eta_n>0$, and write
\[
B_n^{(N)}:=\{u\in W_n^{(N)}:\widehat J_n^{(N)}(u)>c-\varepsilon-\eta_n\}.
\]
Define the locally Lipschitz cutoff on $U_n$ by
\[
\theta_n(u):=\begin{cases}
0,&\widehat J_n^{(N)}(u)\le c-\varepsilon-\eta_n,\\
\frac{\widehat J_n^{(N)}(u)-c+\varepsilon+\eta_n}{\eta_n},
&c-\varepsilon-\eta_n<\widehat J_n^{(N)}(u)<c-\varepsilon,\\
1,&\widehat J_n^{(N)}(u)\ge c-\varepsilon.
\end{cases}
\]
\end{defn}

\begin{lem}\label{lem:level-descent-direction}
Fix $1\le n<N$ and $\alpha_n>0$. Write $B=B_n^{(N)}$ and set
\[
 \widetilde B_n^{(N)}:=\{x\in X_n:\dist_n(x,B)\le h_n\}.
\]
Suppose that $\widetilde B_n^{(N)}\subset U_n$ and that
\[
 \mu_n(u)\ge\frac{4\alpha_n}{h_n}\quad(u\in B),\qquad
 h_n\omega_n(h_n)\le\alpha_n,
\]
where
\[
 \omega_n(t):=\sup_{\substack{x,y\in\widetilde B_n^{(N)}\\\norm{x-y}_n\le t}}
 \norm{J_n'(x)-J_n'(y)}_{X_n^*}
\]
and $\omega_n=0$ if $B=\emptyset$. Then there exists a locally Lipschitz field
$P_n:U_n\to X_n$ such that
\begin{equation}\label{eq:level-descent-direction}
 \norm{P_n(u)}_n\le1\quad(u\in U_n),\qquad
 J_n'(u)[P_n(u)]\le-\tfrac12\mu_n(u)\quad(u\in B_n^{(N)}).
\end{equation}
For any such field, $Y_n:=\theta_nP_n$ satisfies
\[
 u+sY_n(u)\in U_n\qquad(u\in W_n^{(N)},\ 0\le s\le h_n).
\]
\end{lem}

\begin{proof}
If $B=\emptyset$, take $P_n=0$. Otherwise write $d(u)=\dist_n(u,B)$.
For $d(u)<h_n$ choose $b\in B$ with $\norm{u-b}_n<h_n$.
Both points lie in $\widetilde B_n^{(N)}\subset U_n$, so
\[
 \mu_n(u)\ge\mu_n(b)-\omega_n(h_n)
 \ge\frac{4\alpha_n}{h_n}-\frac{\alpha_n}{h_n}
 =\frac{3\alpha_n}{h_n}>0.
\]
Thus the pseudogradient $W_n$ of Lemma~\ref{lem:pseudo-gradient} is defined
throughout $\{d<h_n\}$. For $u\in U_n$ set
\[
 P_n(u)=
 \begin{cases}
 -\bigl(1-2d(u)/h_n\bigr)_+W_n(u),&d(u)<h_n,\\
 0,&d(u)\ge h_n.
 \end{cases}
\]
Since $d$ is Lipschitz and the cutoff vanishes for $d\ge h_n/2$, the field is
locally Lipschitz on $U_n$. The cutoff takes values in $[0,1]$ and equals
$1$ on $B$. Thus \eqref{eq:level-descent-direction} follows from
Lemma~\ref{lem:pseudo-gradient}.

Now take any such $P_n$ and $u\in W_n^{(N)}$. If $\theta_n(u)=0$, the
segment reduces to $u$. Otherwise $u\in B$ and
$\norm{sY_n(u)}_n\le s\le h_n$, so the segment lies in
$\widetilde B_n^{(N)}\subset U_n$.
\end{proof}

\begin{assum}\label{ass:one-step-descent}
For each $1\le n<N$, suppose that the hypotheses of
Lemma~\ref{lem:level-descent-direction} hold for some $\alpha_n>0$.
Assume that the locally Lipschitz fields $P_n$ satisfying
\eqref{eq:level-descent-direction} can be chosen so that, with
$Y_n=\theta_nP_n$ and $\widehat u=u+h_nY_n(u)$,
\[
 u^+:=i_n\widehat u\in U_{n+1},\qquad
 J_{n+1}(u^+)\le J_n(\widehat u)+r_n
 \qquad(u\in W_n^{(N)}).
\]
When global Euler maps on $Z$ are used, Assumption~\ref{ass:carrier-field}
must hold for these same $Y_n$. The fields may depend on $N,c,\varepsilon$. The numbers $r_n$ in the energy estimates must be the same as those used to define the cutoffs $\theta_n$ and the sets $B_n^{(N)}$.
\end{assum}

\begin{rem}\label{rem:layer-error}
The lower bound for the derivative norm and the neighborhood inclusion above must cover the whole of $B_n^{(N)}$, including the transition region of the cutoff. The cutoff vanishes only when $\widehat J_n^{(N)}\le c-\varepsilon-\eta_n$ and leaves the vector field untruncated at the target energy $\widehat J_n^{(N)}=c-\varepsilon$. Monotonicity of the shifted energy preserves the target sublevel set. If $r_n=0$, Assumption~\ref{ass:one-step-descent} requires that the energy not increase upon embedding into the next level.
\end{rem}

\begin{lem}\label{lem:one-step-descent}
Under Assumption~\ref{ass:one-step-descent}, fix $1\le n<N$. For $u\in W_n^{(N)}$ set $\widehat u:=u+h_nY_n(u)$ and $u^+:=i_n\widehat u$. Then
\[
J_n(\widehat u)\le J_n(u)-\theta_n(u)\alpha_n,
\qquad J_{n+1}(u^+)\le J_n(u)-\theta_n(u)\alpha_n+r_n,
\]
\[
\widehat J_{n+1}^{(N)}(u^+)\le\widehat J_n^{(N)}(u)-\theta_n(u)\alpha_n.
\]
In particular, the shifted energy is nonincreasing on the entire constraint set and decreases by at least $\alpha_n$ on the descent set.
\end{lem}

\begin{proof}
Write $\theta:=\theta_n(u)$. If $\theta=0$, then $Y_n(u)=0$ and the first inequality is an equality. If $\theta>0$, then $u\in B_n^{(N)}$, and the entire segment $u+sY_n(u)$ ($0\le s\le h_n$) lies in $\widetilde B_n^{(N)}$. By Taylor's formula with integral remainder,
\[
J_n(\widehat u)-J_n(u)
=h_n\theta J_n'(u)P_n(u)
+\int_0^{h_n}\bigl[J_n'(u+sY_n(u))-J_n'(u)\bigr]Y_n(u)\,ds.
\]
The first term is at most $-2\theta\alpha_n$, while the absolute value of the remainder is at most
\[
h_n\theta\omega_n(h_n)\le\theta\alpha_n.
\]
This proves the first inequality. To obtain the second, apply Assumption~\ref{ass:one-step-descent} to the step from $u$ to $u^+$. For the third, add $R_{n+1}^{(N)}$ to both sides and use $R_n^{(N)}=r_n+R_{n+1}^{(N)}$. On $A_n^{(N)}$ the cutoff equals $1$, so the shifted energy decreases by at least $\alpha_n$.
\end{proof}

\subsection{A finite discrete deformation lemma between levels}\label{subsec:finite-layer}
By Lemma~\ref{lem:one-step-descent}, an Euler step in the descent set lowers $J_n$ by at least $\alpha_n$, but the subsequent embedding may increase the energy by as much as $r_n$. To carry $J_1^{c+\varepsilon}\cap S_1$ into $J_N^{c-\varepsilon}$, it suffices that $\sum_{n=1}^{N-1}\alpha_n$ cover both $2\varepsilon$ and $\sum_{n=1}^{N-1}r_n$. We also estimate the distance of each iterate from the corresponding set $S_n$.

\Needspace{7\baselineskip}
\begin{thm}\label{thm:finite-layer-deformation}%
\resultmark{Finite discrete deformation}%
Fix $N\ge 2$. Suppose that Assumptions \ref{ass:carrier-field} and \ref{ass:one-step-descent} hold and that the total decrease satisfies
\[
\sum_{n=1}^{N-1}\alpha_n\ge 2\varepsilon+R_1^{(N)}=2\varepsilon+\sum_{n=1}^{N-1}r_n.
\]
Then, for every $u_1\in J_1^{c+\varepsilon}\cap S_1$, the recurrence
\[
u_{n+1}:=i_n\bigl(u_n+h_nY_n(u_n)\bigr),\qquad 1\le n\le N-1,
\]
is well defined. Set $z_n:=j_nu_n$. The following conclusions hold:
\begin{enumerate}[label=(D\arabic*),leftmargin=2.8em]
\item $\Psi_{1,n}(j_1u_1)=j_nu_n$, $1\le n\le N$;
\item $\dist_n(u_n,S_n)\le \Delta_n$, $1\le n\le N$;
\item $\widehat{J}_{n+1}^{(N)}(u_{n+1})\le \widehat{J}_n^{(N)}(u_n)$ for $1\le n\le N-1$, and at the final level,
\[
J_N(u_N)=\widehat{J}_N^{(N)}(u_N)\le c-\varepsilon;
\]
\item
\[
\Psi_{1,N}\Bigl(j_1\bigl(J_1^{c+\varepsilon}\cap S_1\bigr)\Bigr)\subset j_N\Bigl(J_N^{c-\varepsilon}\cap (S_N)_{\Delta_N}^{(N)}\Bigr),
\]
where $(S_N)_{\Delta_N}^{(N)}:=\{u\in X_N:\, \dist_N(u,S_N)\le \Delta_N\}$;
\item
\[
\norm{j_Nu_N-j_1u_1}_Z\le C_Z\sum_{n=1}^{N-1}h_n.
\]
More generally, for every $z\in Z$,
\[
\norm{\Psi_{1,N}(z)-z}_Z\le \sum_{n=1}^{N-1}h_nM_n.
\]
\end{enumerate}
\end{thm}

\begin{proof}
Take $u_1\in J_1^{c+\varepsilon}\cap S_1$. We first verify that $u_1\in W_1^{(N)}$. Since $R_1^{(N)}\ge 0$,
\[
\widehat{J}_1^{(N)}(u_1)=J_1(u_1)+R_1^{(N)}\le c+\varepsilon+R_1^{(N)}.
\]
Also, $u_1\in S_1$ implies $\dist_1(u_1,S_1)=0=\Delta_1$, so $u_1\in W_1^{(N)}$.

We prove by induction that the recurrence is well defined, that the distance bound holds, and that the shifted energy is nonincreasing. Suppose $u_n\in W_n^{(N)}$ for some $1\le n\le N-1$. By Lemma~\ref{lem:level-descent-direction} and Assumption~\ref{ass:one-step-descent},
\[
u_n+h_nY_n(u_n)\in U_n,\qquad u_{n+1}:=i_n\bigl(u_n+h_nY_n(u_n)\bigr)\in U_{n+1},
\]
so the next step of the recurrence is well defined.

For the distance estimate, write
\[
u_{n+1}=i_nu_n+h_ni_nY_n(u_n).
\]
Hence
\[
\norm{u_{n+1}-i_nu_n}_{n+1}=h_n\norm{i_nY_n(u_n)}_{n+1}\le h_n\norm{Y_n(u_n)}_n\le h_n.
\]
Since $i_n(S_n)=S_{n+1}$ and $i_n:X_n\to X_{n+1}$ is a norm-nonincreasing embedding,
\[
\dist_{n+1}(i_nu_n,S_{n+1})\le \dist_n(u_n,S_n).
\]
It follows that
\begin{align*}
\dist_{n+1}(u_{n+1},S_{n+1})
&\le \norm{u_{n+1}-i_nu_n}_{n+1}+\dist_{n+1}(i_nu_n,S_{n+1})\\
&\le h_n+\dist_n(u_n,S_n)\le h_n+\Delta_n=\Delta_{n+1}.
\end{align*}

By Lemma~\ref{lem:one-step-descent} and the constraint on $u_n$,
\[
 \widehat J_{n+1}^{(N)}(u_{n+1})
 \le \widehat J_n^{(N)}(u_n)-\theta_n(u_n)\alpha_n
 \le \widehat J_n^{(N)}(u_n)
 \le c+\varepsilon+R_1^{(N)}.
\]
The two bounds place $u_{n+1}$ in $W_{n+1}^{(N)}$, completing the induction and proving (D2).

For (D1), $\Psi_{1,1}(j_1u_1)=j_1u_1$ by definition. If $\Psi_{1,n}(j_1u_1)=j_nu_n$, then by Lemma~\ref{lem:euler-lift},
\[
\begin{aligned}
\Psi_{1,n+1}(j_1u_1)&=\Phi_n\bigl(\Psi_{1,n}(j_1u_1)\bigr)=\Phi_n(j_nu_n)\\
&=j_{n+1}\Bigl(i_n\bigl(u_n+h_nY_n(u_n)\bigr)\Bigr)=j_{n+1}u_{n+1}.
\end{aligned}
\]
Thus $\Psi_{1,n}(j_1u_1)=j_nu_n$ for all $1\le n\le N$, proving (D1).

It remains to check the terminal energy in (D3). If $\widehat J_m^{(N)}(u_m)\le c-\varepsilon$ for some $m<N$, then by monotonicity,
\[
\widehat{J}_N^{(N)}(u_N)\le \widehat{J}_m^{(N)}(u_m)\le c-\varepsilon.
\]
Since $R_N^{(N)}=0$,
\[
J_N(u_N)=\widehat{J}_N^{(N)}(u_N)\le c-\varepsilon.
\]
Otherwise $\widehat J_n^{(N)}(u_n)>c-\varepsilon$ and $u_n\in A_n^{(N)}$ at every step $1\le n<N$. Summing the decreases in Lemma~\ref{lem:one-step-descent}, we obtain
\[
\widehat{J}_N^{(N)}(u_N)\le \widehat{J}_1^{(N)}(u_1)-\sum_{n=1}^{N-1}\alpha_n.
\]
Moreover,
\[
\widehat{J}_1^{(N)}(u_1)=J_1(u_1)+R_1^{(N)}\le c+\varepsilon+R_1^{(N)}.
\]
The assumption on the total decrease,
\[
\sum_{n=1}^{N-1}\alpha_n\ge 2\varepsilon+R_1^{(N)},
\]
therefore yields
\[
\widehat{J}_N^{(N)}(u_N)\le c+\varepsilon+R_1^{(N)}-\bigl(2\varepsilon+R_1^{(N)}\bigr)=c-\varepsilon.
\]
Again using $R_N^{(N)}=0$, we obtain $J_N(u_N)\le c-\varepsilon$. This proves (D3).

By (D1), (D2), and (D3), for every $u_1\in J_1^{c+\varepsilon}\cap S_1$ we have
\[
\Psi_{1,N}(j_1u_1)=j_Nu_N,
\]
where $u_N\in J_N^{c-\varepsilon}$ and $\dist_N(u_N,S_N)\le \Delta_N$. Hence
\[
\Psi_{1,N}\Bigl(j_1\bigl(J_1^{c+\varepsilon}\cap S_1\bigr)\Bigr)\subset j_N\Bigl(J_N^{c-\varepsilon}\cap (S_N)_{\Delta_N}^{(N)}\Bigr).
\]
This proves (D4).

For (D5), recall the identity in Lemma~\ref{lem:euler-lift}\textup{(iii)},
\[
z_{n+1}-z_n=h_nj_nY_n(u_n).
\]
Hence
\[
\norm{z_{n+1}-z_n}_Z\le h_n\norm{j_nY_n(u_n)}_Z\le C_Zh_n.
\]
Summing yields
\[
\norm{j_Nu_N-j_1u_1}_Z=\norm{z_N-z_1}_Z\le \sum_{n=1}^{N-1}\norm{z_{n+1}-z_n}_Z\le C_Z\sum_{n=1}^{N-1}h_n.
\]
For general $z\in Z$, set $z_1=z$ and $z_{n+1}:=\Phi_n(z_n)$. Then
\[
z_{n+1}-z_n=h_nV_n(z_n),
\]
and consequently
\[
\norm{z_{n+1}-z_n}_Z\le h_nM_n.
\]
The triangle inequality now yields
\[
\norm{\Psi_{1,N}(z)-z}_Z\le \sum_{n=1}^{N-1}h_nM_n.
\]
This proves (D5).
\end{proof}

\subsection{An infinite discrete deformation lemma between levels}\label{subsec:infinite-layer}

We first show that the Euler iterates remain in the constraint sets at every level. Summability of the step sizes then ensures convergence in $Z$. A lower semicontinuity assumption allows us to bound the energy at the limit.

\begin{assum}\label{ass:structure-abstract-infinite-descent}
Fix $c\in\R$, $\varepsilon>0$, and $S_1\subset U_1$ as in Definition \ref{def:structure-abstract-discrete-constraints}. Let $h_n>0$, $r_n\ge0$, and $\eta_n>0$ be given for every $n\ge1$. Suppose that
\[
\sum_{n=1}^{\infty}r_n<\infty.
\]
Define the infinite tail sum
\[
R_n^{(\infty)}:=\sum_{k=n}^{\infty}r_k,\qquad n\ge 1.
\]
Then
\[
R_n^{(\infty)}=r_n+R_{n+1}^{(\infty)}.
\]
Replacing $R_n^{(N)}$ in the finite-level setting by $R_n^{(\infty)}$, define
\[
\widehat{J}_n^{(\infty)}(u):=J_n(u)+R_n^{(\infty)}.
\]
Define the infinite-level constraint set by
\[
W_n^{(\infty)}:=\Bigl\{u\in U_n:\, \widehat{J}_n^{(\infty)}(u)\le c+\varepsilon+R_1^{(\infty)},\ \dist_n(u,S_n)\le \Delta_n\Bigr\},
\]
and the descent set
\[
A_n^{(\infty)}:=\Bigl\{u\in W_n^{(\infty)}:\, \widehat J_n^{(\infty)}(u)>c-\varepsilon\Bigr\}.
\]
Define $B_n^{(\infty)}$ and the cutoff $\theta_n$ on $U_n$ by replacing $\widehat J_n^{(N)}$ and $W_n^{(N)}$ in Definition \ref{def:structure-abstract-discrete-constraints} by $\widehat J_n^{(\infty)}$ and $W_n^{(\infty)}$, respectively.
Suppose that Assumption~\ref{ass:one-step-descent} holds with these replacements at every $n\ge1$ for a single family of fields $P_n$ and a sequence $\alpha_n>0$.
\end{assum}

\begin{lem}\label{lem:infinite-constraints}
Under Assumption~\ref{ass:structure-abstract-infinite-descent}, the Euler scheme
starting from any $u_1\in J_1^{c+\varepsilon}\cap S_1$ is well defined at every level.
For each $n\ge1$,
\[
 u_n\in W_n^{(\infty)},\qquad \norm{Y_n(u_n)}_n\le1,\qquad
 \widehat J_{n+1}^{(\infty)}(u_{n+1})
 \le\widehat J_n^{(\infty)}(u_n)-\theta_n(u_n)\alpha_n.
\]
\end{lem}

\begin{proof}
Since $u_1\in S_1$ and $J_1(u_1)\le c+\varepsilon$, we have $u_1\in W_1^{(\infty)}$.
Suppose $u_n\in W_n^{(\infty)}$. By \eqref{eq:level-descent-direction},
$\norm{Y_n(u_n)}_n\le\theta_n(u_n)\le1$. By the infinite-level version of
Assumption~\ref{ass:one-step-descent},
\[
 u_{n+1}=i_n\bigl(u_n+h_nY_n(u_n)\bigr)\in U_{n+1}.
\]
Since $i_n$ does not increase norms and $i_n(S_n)=S_{n+1}$,
\[
 \dist_{n+1}(u_{n+1},S_{n+1})
 \le h_n+\dist_n(u_n,S_n)\le h_n+\Delta_n=\Delta_{n+1}.
\]
The identity $R_n^{(\infty)}=r_n+R_{n+1}^{(\infty)}$ allows us to apply
Lemma~\ref{lem:one-step-descent} with the infinite tail sums. Thus
\[
 \widehat J_{n+1}^{(\infty)}(u_{n+1})
 \le\widehat J_n^{(\infty)}(u_n)-\theta_n(u_n)\alpha_n
 \le c+\varepsilon+R_1^{(\infty)}.
\]
Hence $u_{n+1}\in W_{n+1}^{(\infty)}$, completing the induction.
\end{proof}

\Needspace{7\baselineskip}
\begin{thm}\label{thm:infinite-cauchy}%
\resultmark{Convergence of discrete deformations}%
Let $h_n>0$. Suppose that the Euler scheme
\[
 u_{n+1}=i_n\bigl(u_n+h_nY_n(u_n)\bigr)
\]
is well defined for every $n\ge1$, that $\norm{Y_n(u_n)}_n\le1$ along this
trajectory, and that $\sum_{n=1}^{\infty}h_n<\infty$.
Then $z_n:=j_nu_n$ converges in the common ambient space $Z$ to a point
$u_\infty$ satisfying
\[
 \norm{u_\infty-j_nu_n}_Z\le C_Z\sum_{k=n}^{\infty}h_k.
\]
\end{thm}

\begin{proof}
Since $j_{n+1}i_n=j_n$ and $\norm{Y_n(u_n)}_n\le1$, the stepwise difference satisfies
\[
\norm{z_{n+1}-z_n}_Z=h_n\norm{j_nY_n(u_n)}_Z\le C_Zh_n.
\]
Thus, for every $m>n$,
\[
\norm{z_m-z_n}_Z\le \sum_{k=n}^{m-1}\norm{z_{k+1}-z_k}_Z\le C_Z\sum_{k=n}^{m-1}h_k.
\]
Since $\sum_{n=1}^{\infty}h_n<\infty$, the right-hand side tends to $0$ as $n\to\infty$. Hence $\{z_n\}$ is Cauchy in $Z$. Since $Z$ is a Banach space, there exists $u_\infty\in Z$ such that
\[
z_n=j_nu_n\to u_\infty\quad\text{in } Z.
\]
Passing to the limit as $m\to\infty$ in the estimate for $\norm{z_m-z_n}_Z$, we obtain
\[
\norm{u_\infty-z_n}_Z\le C_Z\sum_{k=n}^{\infty}h_k.
\]
This proves the assertion.
\end{proof}

\begin{assum}\label{ass:limit-functional-lsc}
Suppose that a limiting functional is defined on a subset of $Z$:
\[
J_\infty:D(J_\infty)\subset Z\to\R\cup\{+\infty\}.
\]
If compatibility of functional values holds, additionally require $D_{\mathrm{val}}\subset D(J_\infty)$ and agreement of this functional on $D_{\mathrm{val}}$ with Definition \ref{def:value-compat}.
If a trajectory between levels satisfies $j_nu_n\to u_\infty$ in $Z$, then $u_\infty\in D(J_\infty)$ and
\[
J_\infty(u_\infty)\le \liminf_{n\to\infty}J_n(u_n).
\]
\end{assum}

\Needspace{7\baselineskip}
\begin{thm}\label{thm:infinite-layer-deformation}%
\resultmark{Energy of the limit of a discrete deformation}%
Suppose that Assumption~\ref{ass:structure-abstract-infinite-descent}
holds, that $\sum_{n=1}^\infty h_n<\infty$, and that for some integer
$N_*\ge2$,
\[
 \sum_{n=1}^{N_*-1}\alpha_n\ge 2\varepsilon+R_1^{(\infty)}.
\]
For every $u_1\in J_1^{c+\varepsilon}\cap S_1$, the Euler scheme is
well defined at every level and $j_nu_n$ converges in $Z$ to a point
$u_\infty$. For all $N\ge N_*$,
\[
 J_N(u_N)\le J_N(u_N)+R_N^{(\infty)}\le c-\varepsilon .
\]
If Assumption~\ref{ass:limit-functional-lsc} also holds, then
\[
J_\infty(u_\infty)\le c-\varepsilon.
\]
\end{thm}

\begin{proof}
By Lemma~\ref{lem:infinite-constraints}, the iterates are defined at every
level and $\norm{Y_n(u_n)}_n\le1$. Since the step sizes are summable,
$j_nu_n\to u_\infty$ in $Z$ by Theorem~\ref{thm:infinite-cauchy}.

Write $e_n=\widehat J_n^{(\infty)}(u_n)=J_n(u_n)+R_n^{(\infty)}$.
By Lemma~\ref{lem:infinite-constraints},
\[
 e_{n+1}\le e_n-\theta_n(u_n)\alpha_n\le e_n .
\]
If $e_m\le c-\varepsilon$ for some $m<N_*$, then
$e_{N_*}\le c-\varepsilon$. Otherwise $u_n\in A_n^{(\infty)}$
and $\theta_n(u_n)=1$ for every $1\le n<N_*$. Summing the
inequalities over these indices, we obtain
\[
 e_{N_*}\le J_1(u_1)+R_1^{(\infty)}
             -\sum_{n=1}^{N_*-1}\alpha_n
 \le c+\varepsilon+R_1^{(\infty)}
             -(2\varepsilon+R_1^{(\infty)})=c-\varepsilon .
\]
In either case $J_N(u_N)\le e_N\le e_{N_*}\le c-\varepsilon$ for
all $N\ge N_*$, since $R_N^{(\infty)}\ge0$.
If Assumption~\ref{ass:limit-functional-lsc} also holds, then
\[
J_\infty(u_\infty)\le \liminf_{n\to\infty}J_n(u_n)\le c-\varepsilon. \qedhere
\]
\end{proof}

\section{A continuous deformation lemma between levels}\label{sec:7}

The discrete argument in Section~\ref{sec:6} compares energies at consecutive levels. When the level parameter $\sigma$ varies continuously, we must estimate the change of $J_\sigma$ along a trajectory $u(\sigma)\in X_\sigma$. The evolution equation
\[
\frac{d}{d\sigma}u(\sigma)=Y_\sigma\bigl(u(\sigma)\bigr)
\]
is only formal until we specify how to compare points in different spaces. We assume that the equation in $Z$ has a solution on the full parameter interval for each initial datum under consideration. For those initial data that lie in $j_{\sigma_0}(U_{\sigma_0})$ we also require that the solution lift to the sets $U_\sigma$ and that the lifted field be strongly measurable in each fixed target space. We prove uniqueness and continuous dependence in $Z$ and derive an integral equation for the lift. This equation yields displacement and stability estimates in the level norms. To control the terminal energy, we estimate how far the shifted energy exceeds the target level.

\subsection{A continuously parametrized Banach scale and its common ambient space}

Let $[\sigma_0,\sigma_1]\subset\R$ be a finite interval with $\sigma_0<\sigma_1$.

\begin{assum}\label{ass:continuous-scale}
For each $\sigma\in[\sigma_0,\sigma_1]$, let $(X_\sigma,\norm{\cdot}_\sigma)$ be a Banach space, $U_\sigma\subset X_\sigma$ an open set, and $J_\sigma\in C^1(U_\sigma,\R)$. Let $(Z,\norm{\cdot}_Z)$ be a Banach space. Assume that there are continuous injective linear maps
\[
j_\sigma:X_\sigma\longrightarrow Z,\qquad
i_{\sigma,\tau}:X_\sigma\longrightarrow X_\tau,\qquad \sigma\le\tau,
\]
such that $j_\tau\circ i_{\sigma,\tau}=j_\sigma$ and
\begin{equation}\label{eq:cont-norm-decay}
\norm{i_{\sigma,\tau}u}_\tau\le \norm{u}_\sigma,\qquad u\in X_\sigma,\ \sigma\le\tau.
\end{equation}
\end{assum}

Take a closed set $S_{\sigma_0}\subset X_{\sigma_0}$, and define its embedded image at level $\sigma$ by
\[
S_\sigma:=i_{\sigma_0,\sigma}(S_{\sigma_0})\subset X_\sigma,\qquad \sigma\in[\sigma_0,\sigma_1].
\]
Write
\[
J_\sigma^a:=\{u\in U_\sigma:\, J_\sigma(u)\le a\},\qquad \dist_\sigma(u,A):=\inf_{v\in A}\norm{u-v}_\sigma.
\]

\begin{lem}\label{rem:cont-norm-decay}
Under Assumption~\ref{ass:continuous-scale}, for $\sigma\le\tau\le\theta$ we have
\[
i_{\sigma,\sigma}=\Id_{X_\sigma},\qquad
i_{\tau,\theta}\circ i_{\sigma,\tau}=i_{\sigma,\theta}.
\]
With $C_Z:=\max\{1,\norm{j_{\sigma_1}}\}$, we have
\begin{equation}\label{eq:cont-carrier-norm}
\norm{j_\sigma u}_Z\le C_Z\norm{u}_\sigma,\qquad u\in X_\sigma,\ \sigma\in[\sigma_0,\sigma_1].
\end{equation}
Moreover, $S_\tau=i_{\sigma,\tau}(S_\sigma)$ and
\[
\dist_\tau(i_{\sigma,\tau}u,S_\tau)\le\dist_\sigma(u,S_\sigma),\qquad u\in X_\sigma.
\]
\end{lem}

\begin{proof}
By compatibility,
\[
j_\sigma\circ i_{\sigma,\sigma}=j_\sigma,\qquad
j_\theta\circ i_{\tau,\theta}\circ i_{\sigma,\tau}
=j_\sigma=j_\theta\circ i_{\sigma,\theta}.
\]
The identity and composition laws follow from the injectivity of $j_\sigma$ and $j_\theta$, respectively. Applying \eqref{eq:cont-norm-decay} at the terminal level, we obtain
\[
\norm{j_\sigma u}_Z=\norm{j_{\sigma_1}i_{\sigma,\sigma_1}u}_Z
\le\norm{j_{\sigma_1}}\norm{u}_\sigma.
\]
By the composition law, $S_\tau=i_{\sigma,\tau}(S_\sigma)$, so
\[
\dist_\tau(i_{\sigma,\tau}u,S_\tau)
=\inf_{v\in S_\sigma}\norm{i_{\sigma,\tau}(u-v)}_\tau
\le\dist_\sigma(u,S_\sigma). \qedhere
\]
\end{proof}

The uniform bound above uses the terminal space $X_{\sigma_1}$. On an infinite discrete scale, the uniform bound in Definition~\ref{def:carrier} is a separate condition.

\subsection{Continuous vector fields between levels and lifted trajectories}

Let $D_{\sigma_0}\subset Z$ be the set of initial data under consideration. We use fields $V_\sigma$ in $Z$ to determine the trajectories and fields $Y_\sigma$ on the level spaces to estimate their lifts.

\begin{assum}\label{ass:cont-field}
For each $\sigma\in[\sigma_0,\sigma_1]$, let
\[
Y_\sigma:U_\sigma\longrightarrow X_\sigma,\qquad
V_\sigma:Z\longrightarrow Z
\]
satisfy the following conditions.
\begin{enumerate}[label=(\roman*),leftmargin=2.5em]
\item There exist nonnegative functions $L,m\in L^1([\sigma_0,\sigma_1])$ such that for each $\sigma$ and all $u,v\in U_\sigma$,
\begin{equation}\label{eq:cont-tame-lip}
\norm{Y_\sigma(u)-Y_\sigma(v)}_\sigma\le L(\sigma)\norm{u-v}_\sigma,
\end{equation}
and
\begin{equation}\label{eq:cont-speed}
\norm{Y_\sigma(u)}_\sigma\le m(\sigma).
\end{equation}
\item The map $(\sigma,z)\mapsto V_\sigma(z)$ is measurable in $\sigma$ and continuous in $z$. For every bounded closed set $K\subset Z$ containing the images of two solutions of \eqref{eq:cont-ode} with initial data in $D_{\sigma_0}$, there exists a nonnegative $\ell_K\in L^1([\sigma_0,\sigma_1])$ such that
\begin{equation}\label{eq:cont-carath}
\norm{V_\sigma(z)-V_\sigma(w)}_Z\le \ell_K(\sigma)\norm{z-w}_Z,\qquad z,w\in K,
\end{equation}
for almost every $\sigma$. Moreover, there exists $M\in L^1([\sigma_0,\sigma_1])$, with $M\ge 0$, such that
\begin{equation}\label{eq:cont-M-bound}
\norm{V_\sigma(z)}_Z\le M(\sigma)
\end{equation}
for each point $z$ in the image of any such solution and almost every $\sigma$.
\item For every $u\in U_\sigma$,
\begin{equation}\label{eq:cont-compat}
V_\sigma(j_\sigma u)=j_\sigma Y_\sigma(u).
\end{equation}
\item For every $z_0\in D_{\sigma_0}$ there is an absolutely continuous function $z:[\sigma_0,\sigma_1]\to Z$ satisfying
\begin{equation}\label{eq:cont-ode}
\frac{d}{d\sigma}z(\sigma)=V_\sigma\bigl(z(\sigma)\bigr)\quad\text{a.e.},\qquad z(\sigma_0)=z_0.
\end{equation}
If $z_0\in D_{\sigma_0}\cap j_{\sigma_0}(U_{\sigma_0})$, write $z_0=j_{\sigma_0}u_0$ and require that $z(\sigma)\in j_\sigma(U_\sigma)$ for every $\sigma$. Define the lift $u(\sigma)\in U_\sigma$ by
\begin{equation}\label{eq:cont-lift}
z(\sigma)=j_\sigma u(\sigma),\qquad \sigma\in[\sigma_0,\sigma_1].
\end{equation}
For each fixed $t\in[\sigma_0,\sigma_1]$, assume that
\[
s\longmapsto i_{s,t}Y_s\bigl(u(s)\bigr),\qquad s\in[\sigma_0,t],
\]
is strongly measurable as an $X_t$-valued function.
\end{enumerate}
\end{assum}

\begin{lem}\label{lem:cont-lifted-trajectories}
Under Assumptions~\ref{ass:continuous-scale} and~\ref{ass:cont-field}, the solution of \eqref{eq:cont-ode} is unique for each $z_0\in D_{\sigma_0}$. The solution map from $D_{\sigma_0}$ to $C([\sigma_0,\sigma_1],Z)$ is Lipschitz on bounded subsets, and
\[
\norm{z(t)-z_0}_Z\le\int_{\sigma_0}^t M(s)\,ds.
\]
Each lift in \eqref{eq:cont-lift} satisfies the integral equation
\begin{equation}\label{eq:cont-mild}
u(t)=i_{\sigma_0,t}u_0+\int_{\sigma_0}^{t}i_{s,t}Y_s\bigl(u(s)\bigr)\,ds\quad\text{in }X_t,\qquad \sigma_0\le t\le\sigma_1.
\end{equation}
The integrals in \eqref{eq:cont-mild} are Bochner integrals. For any two lifts $u,v$ satisfying \eqref{eq:cont-mild}, the function $t\mapsto\norm{u(t)-v(t)}_t$ is bounded and measurable on their common interval.
\end{lem}

\begin{proof}
Let $z,w$ be solutions with initial values $z_0,w_0$ in a bounded subset $B$ of $D_{\sigma_0}$. Their images have compact union. Choose a countable dense subset of this union. By \eqref{eq:cont-M-bound}, outside a single null set the speed bound holds at every point of this subset. Continuity of $V_s$ in the space variable extends it to both images. For any $\ell\in Z^*$ with $\norm{\ell}_{Z^*}\le1$, the scalar function $\ell\circ z$ is absolutely continuous, so
\[
\abs{\ell(z(t)-z_0)}
=\left|\int_{\sigma_0}^t\ell\bigl(V_s(z(s))\bigr)\,ds\right|
\le\int_{\sigma_0}^t M(s)\,ds.
\]
Taking the supremum over $\ell$ proves the displacement estimate. Thus a single closed ball $K$ of radius $\sup_{x\in B}\norm{x}_Z+\int_{\sigma_0}^{\sigma_1}M(s)\,ds$ centered at the origin contains all trajectories starting in $B$.

The same density argument, applied to pairs of points, allows us to use the Lipschitz bound in Assumption~\ref{ass:cont-field}\textup{(ii)} at $z(s),w(s)$ for almost every $s$. Integrating the scalar equation for $\ell\circ(z-w)$ and taking the supremum over the dual unit ball yields
\[
\norm{z(t)-w(t)}_Z
\le\norm{z_0-w_0}_Z+\int_{\sigma_0}^t\ell_K(s)\norm{z(s)-w(s)}_Z\,ds.
\]
It follows from Gronwall's inequality that
\[
\norm{z(t)-w(t)}_Z\le
\exp\Bigl(\int_{\sigma_0}^t\ell_K(s)\,ds\Bigr)\norm{z_0-w_0}_Z.
\]
This proves uniqueness and the stated dependence on initial data.

By \eqref{eq:cont-norm-decay}, the bounds \eqref{eq:cont-tame-lip} and \eqref{eq:cont-speed} still hold when the vectors on the left are embedded into any later space and measured in its norm. In particular, for a lift $u$ and fixed $t$, the strongly measurable function $f_t(s):=i_{s,t}Y_s(u(s))$ satisfies $\norm{f_t(s)}_t\le m(s)$ and is Bochner integrable in $X_t$. By compatibility of the embeddings and \eqref{eq:cont-compat},
\[
\begin{aligned}
j_t\left(i_{\sigma_0,t}u_0+\int_{\sigma_0}^t f_t(s)\,ds\right)
&=z_0+\int_{\sigma_0}^t j_sY_s(u(s))\,ds\\
&=z_0+\int_{\sigma_0}^t V_s(z(s))\,ds
=z(t)=j_tu(t).
\end{aligned}
\]
Here the $Z$-valued integrand is $j_tf_t(s)$. To justify the equality
with $z(t)$, apply any $\ell\in Z^*$ to the integral and use the
fundamental theorem of calculus for $\ell\circ z$. The equality follows
since $Z^*$ separates points. Injectivity of $j_t$ now proves \eqref{eq:cont-mild}.

For $\sigma_0\le s\le t$, apply $i_{s,t}$ to \eqref{eq:cont-mild} at time $s$. Subtracting the resulting identity from \eqref{eq:cont-mild} at time $t$
and using the composition law in Lemma~\ref{rem:cont-norm-decay}, we obtain
\[
u(t)=i_{s,t}u(s)+\int_s^t i_{\tau,t}Y_\tau(u(\tau))\,d\tau.
\]
Subtract the analogous identity for $v$ and set $\phi(t):=\norm{u(t)-v(t)}_t$. By \eqref{eq:cont-norm-decay} and \eqref{eq:cont-speed},
\[
\phi(t)\le\phi(s)+2\int_s^t m(\tau)\,d\tau.
\]
Taking $s=\sigma_0$ proves boundedness. Moreover, $t\mapsto\phi(t)-2\int_{\sigma_0}^t m(\tau)\,d\tau$ is nonincreasing, so $\phi$ is measurable.
\end{proof}

We can now define the continuous deformation between levels by
\[
\Psi_{\sigma_0,\sigma}:D_{\sigma_0}\longrightarrow Z,\qquad \Psi_{\sigma_0,\sigma}(z_0):=z(\sigma),
\]
where $z$ is the solution of \eqref{eq:cont-ode}.

\subsection{Control of energy growth, shifted energy, and descent sets}

\begin{defn}\label{def:cont-shifted-energy}
Fix $c\in\R$, $\varepsilon>0$ and a nonnegative function $r\in L^1([\sigma_0,\sigma_1])$. Denote its tail integral by
\[
R(\sigma):=\int_\sigma^{\sigma_1}r(\tau)\, d\tau.
\]
Then $R(\sigma_1)=0$, and for almost every $\sigma$,
\begin{equation}\label{eq:cont-R-derivative}
R'(\sigma)=-r(\sigma).
\end{equation}
Using the speed bound in \eqref{eq:cont-speed}, define the cumulative displacement radius by
\begin{equation}\label{eq:cont-Delta}
\Delta(\sigma):=\int_{\sigma_0}^{\sigma}m(\tau)\, d\tau.
\end{equation}

Define the \textbf{shifted energy} at level $\sigma$ by
\begin{equation}\label{eq:cont-shifted-energy}
\widehat{J}_\sigma(u):=J_\sigma(u)+R(\sigma),\qquad u\in U_\sigma.
\end{equation}
Define the \textbf{constraint set} at level $\sigma$ by
\begin{equation}\label{eq:cont-constraint}
W_\sigma:=\Bigl\{u\in U_\sigma:\, \widehat{J}_\sigma(u)\le c+\varepsilon+R(\sigma_0),\ \dist_\sigma(u,S_\sigma)\le \Delta(\sigma)\Bigr\},
\end{equation}
and the \textbf{descent set} by
\begin{equation}\label{eq:cont-effective}
A_\sigma:=\Bigl\{u\in W_\sigma:\, \widehat{J}_\sigma(u)>c-\varepsilon\Bigr\}.
\end{equation}
\end{defn}

\begin{assum}\label{ass:cont-descent}
For each lift $u$ on $[\sigma_0,\sigma_1]$ starting from $u_0\in J_{\sigma_0}^{c+\varepsilon}\cap S_{\sigma_0}$, assume the following.
\begin{enumerate}[label=(\roman*),leftmargin=2.5em]
\item The function $E(\sigma):=J_\sigma(u(\sigma))+R(\sigma)$ is absolutely continuous on $[\sigma_0,\sigma_1]$.
\item There exists a nonnegative $\alpha\in L^1([\sigma_0,\sigma_1])$, possibly depending on the trajectory, such that for almost every $\sigma$ with $E(\sigma)>c-\varepsilon$,
\begin{equation}\label{eq:cont-effective-descent}
E'(\sigma)\le-\alpha(\sigma).
\end{equation}
\end{enumerate}
\end{assum}

\begin{rem}\label{rem:cont-descent-origin}
Since $R'=-r$ almost everywhere, Assumption~\ref{ass:cont-descent} requires that $\sigma\mapsto J_\sigma(u(\sigma))$ be absolutely continuous on the full interval and that
\[
\frac{d}{d\sigma}J_\sigma(u(\sigma))\le r(\sigma)-\alpha(\sigma)
\quad\text{for a.e. }\sigma\text{ with }E(\sigma)>c-\varepsilon.
\]
The $C^1$ regularity of $J_\sigma$ concerns the space variable alone.
We require this estimate whenever the shifted energy exceeds the
threshold, since we use it to prove that $u(\sigma)\in W_\sigma$.

Below the threshold, $E$ may increase. If, in addition,
\[
\frac{d}{d\sigma}J_\sigma(u(\sigma))\le r(\sigma)
\quad\text{for a.e. }\sigma\text{ with }E(\sigma)\le c-\varepsilon,
\]
then combining this bound with \eqref{eq:cont-effective-descent} yields
\begin{equation}\label{eq:cont-low-drift}
E'(\sigma)\le0\qquad\text{for a.e. }\sigma\in[\sigma_0,\sigma_1],
\end{equation}
so $E$ is nonincreasing on the whole interval. The terminal estimate in Theorem~\ref{thm:cont-deformation} does not require this additional bound.
\end{rem}

\Needspace{11\baselineskip}
\subsection{The continuous deformation lemma between levels}

\begin{thm}\label{thm:cont-deformation}%
\resultmark{Continuous deformation between levels}%
Suppose that Assumptions~\ref{ass:continuous-scale}, \ref{ass:cont-field}, and~\ref{ass:cont-descent} hold and that
\[
j_{\sigma_0}\bigl(J_{\sigma_0}^{c+\varepsilon}\cap S_{\sigma_0}\bigr)\subset D_{\sigma_0}.
\]
If for each trajectory in Assumption~\ref{ass:cont-descent} the function $\alpha$ in \textup{(ii)} can be chosen so that
\begin{equation}\label{eq:cont-total-descent}
\int_{\sigma_0}^{\sigma_1}\alpha(\sigma)\, d\sigma\ge 2\varepsilon+R(\sigma_0)=2\varepsilon+\int_{\sigma_0}^{\sigma_1}r(\sigma)\, d\sigma,
\end{equation}
then for every $u_0\in J_{\sigma_0}^{c+\varepsilon}\cap S_{\sigma_0}$ the lift $u$ satisfies
\begin{equation}\label{eq:cont-final-energy}
J_{\sigma_1}\bigl(u(\sigma_1)\bigr)\le c-\varepsilon,
\end{equation}
and
\begin{equation}\label{eq:cont-final-dist}
\dist_{\sigma_1}\bigl(u(\sigma_1),S_{\sigma_1}\bigr)\le \Delta(\sigma_1).
\end{equation}
Consequently,
\begin{equation}\label{eq:cont-deformation-inclusion}
\Psi_{\sigma_0,\sigma_1}\Bigl(j_{\sigma_0}\bigl(J_{\sigma_0}^{c+\varepsilon}\cap S_{\sigma_0}\bigr)\Bigr)\subset j_{\sigma_1}\Bigl(J_{\sigma_1}^{c-\varepsilon}\cap (S_{\sigma_1})_{\Delta(\sigma_1)}\Bigr),
\end{equation}
where
\[
(S_{\sigma_1})_{\Delta(\sigma_1)}:=\bigl\{u\in X_{\sigma_1}:\, \dist_{\sigma_1}(u,S_{\sigma_1})\le \Delta(\sigma_1)\bigr\}.
\]

Moreover, the displacement in the common ambient space satisfies
\begin{equation}\label{eq:cont-carrier-displacement}
\norm{\Psi_{\sigma_0,\sigma_1}(j_{\sigma_0}u_0)-j_{\sigma_0}u_0}_Z\le \int_{\sigma_0}^{\sigma_1}M(\sigma)\, d\sigma,
\end{equation}
and the displacement in the norm of each level $X_\sigma$ satisfies
\begin{equation}\label{eq:cont-scale-displacement}
\norm{u(\sigma)-i_{\sigma_0,\sigma}u_0}_\sigma\le \Delta(\sigma)=\int_{\sigma_0}^{\sigma}m(\tau)\, d\tau,\qquad \sigma\in[\sigma_0,\sigma_1].
\end{equation}

For any two lifted trajectories $u(\sigma),v(\sigma)$ starting from $u_0,v_0\in U_{\sigma_0}$ and satisfying \eqref{eq:cont-mild}, we have on their common interval of existence
\begin{equation}\label{eq:cont-gronwall}
\norm{u(\sigma)-v(\sigma)}_\sigma\le \norm{u_0-v_0}_{\sigma_0}\exp\Bigl(\int_{\sigma_0}^{\sigma}L(\tau)\, d\tau\Bigr).
\end{equation}
For initial data in a bounded subset of $D_{\sigma_0}$, Lemma~\ref{lem:cont-lifted-trajectories} yields the corresponding estimate in $Z$ with $\ell_K$ in place of $L$.
\end{thm}

\begin{proof}
Take $u_0\in J_{\sigma_0}^{c+\varepsilon}\cap S_{\sigma_0}$ and put $z_0:=j_{\sigma_0}u_0\in D_{\sigma_0}$. By Assumption~\ref{ass:cont-field}\textup{(iv)} and Lemma~\ref{lem:cont-lifted-trajectories}, the unique solution $z(\sigma)=\Psi_{\sigma_0,\sigma}(z_0)$ has a lift $u(\sigma)\in U_\sigma$ satisfying \eqref{eq:cont-mild}.

\textbf{Step 1. Displacement estimates.} The displacement estimate in Lemma~\ref{lem:cont-lifted-trajectories} at $\sigma_1$ proves \eqref{eq:cont-carrier-displacement}. In $X_\sigma$, we use \eqref{eq:cont-mild}, \eqref{eq:cont-norm-decay}, and \eqref{eq:cont-speed} to obtain
\[
\norm{u(\sigma)-i_{\sigma_0,\sigma}u_0}_\sigma
\le\int_{\sigma_0}^\sigma\norm{i_{\tau,\sigma}Y_\tau(u(\tau))}_\sigma\,d\tau
\le\int_{\sigma_0}^\sigma m(\tau)\,d\tau=\Delta(\sigma).
\]
This proves \eqref{eq:cont-scale-displacement}. Since $i_{\sigma_0,\sigma}u_0\in S_\sigma$, we also have
\begin{equation}\label{eq:cont-dist-all}
\dist_\sigma\bigl(u(\sigma),S_\sigma\bigr)\le \Delta(\sigma),\qquad \sigma\in[\sigma_0,\sigma_1].
\end{equation}

\textbf{Step 2. Stability with respect to initial data.} For any two lifts $u,v$ satisfying \eqref{eq:cont-mild}, set $\phi(\sigma):=\norm{u(\sigma)-v(\sigma)}_\sigma$. Subtracting their integral equations and applying \eqref{eq:cont-norm-decay} and \eqref{eq:cont-tame-lip}, we obtain
\[
\begin{aligned}
\phi(\sigma)
&\le \norm{u_0-v_0}_{\sigma_0}+\int_{\sigma_0}^\sigma
\norm{i_{\tau,\sigma}\bigl(Y_\tau(u(\tau))-Y_\tau(v(\tau))\bigr)}_\sigma\,d\tau\\
&\le\norm{u_0-v_0}_{\sigma_0}+\int_{\sigma_0}^\sigma L(\tau)\phi(\tau)\,d\tau.
\end{aligned}
\]
By Lemma~\ref{lem:cont-lifted-trajectories}, $\phi$ is bounded and measurable. Hence $L\phi\in L^1$, and Gronwall's inequality proves \eqref{eq:cont-gronwall}.

\textbf{Step 3. Invariance of the constraint sets.} Write $E(\sigma):=J_\sigma(u(\sigma))+R(\sigma)$ and set
\[
p(\sigma):=\bigl(E(\sigma)-c+\varepsilon\bigr)_+.
\]
By Assumption~\ref{ass:cont-descent}\textup{(i)}, $E$ is absolutely continuous, and so is $p$ since the positive part is Lipschitz. At each nonisolated point of $\{E=c-\varepsilon\}$ where $E$ is differentiable, its derivative vanishes. At such a point $p$ also has derivative zero, since
$0\le p(t)\le |E(t)-E(\sigma)|$ when $E(\sigma)=c-\varepsilon$.
The isolated points of this level set form a countable set. Thus
\eqref{eq:cont-effective-descent} implies
\[
p'(\sigma)=\mathbf{1}_{\{E>c-\varepsilon\}}(\sigma)E'(\sigma)
\le0\qquad\text{for a.e. }\sigma.
\]
Thus $p$ is nonincreasing. For $\sigma_0\le s\le t\le\sigma_1$ we obtain
\[
E(t)\le c-\varepsilon+p(s)=\max\{E(s),c-\varepsilon\}.
\]
In particular, $E(t)\le c+\varepsilon+R(\sigma_0)$ by the initial energy bound. Together with \eqref{eq:cont-dist-all}, this shows that $u(t)\in W_t$ throughout the interval.

\textbf{Step 4. The terminal energy estimate.} Once $E$ reaches or falls below $c-\varepsilon$, it remains at or below this level by Step~3. If instead $E(\sigma)>c-\varepsilon$ throughout the interval, then $u(\sigma)\in A_\sigma$ for every $\sigma$. Integrating the differential inequality in Assumption~\ref{ass:cont-descent}\textup{(ii)} and using \eqref{eq:cont-total-descent}, we find
\[
\begin{aligned}
E(\sigma_1)&\le E(\sigma_0)-\int_{\sigma_0}^{\sigma_1}\alpha(\sigma)\,d\sigma\\
&\le c+\varepsilon+R(\sigma_0)-\bigl(2\varepsilon+R(\sigma_0)\bigr)
=c-\varepsilon,
\end{aligned}
\]
contrary to $E(\sigma_1)>c-\varepsilon$. Hence $E(\sigma_1)\le c-\varepsilon$.
Since $R(\sigma_1)=0$, this proves \eqref{eq:cont-final-energy}.
Taking $\sigma=\sigma_1$ in \eqref{eq:cont-dist-all} proves
\eqref{eq:cont-final-dist}. The inclusion \eqref{eq:cont-deformation-inclusion}
now follows from $\Psi_{\sigma_0,\sigma_1}(z_0)=j_{\sigma_1}u(\sigma_1)$.
\end{proof}

\section{Minimax principles and the nested mountain-pass theorem}\label{sec:8}

We return to the fixed-level deformation of Theorem~\ref{thm:quantitative-deformation}. Applying the classical minimax argument \cite{AmbrosettiRabinowitz1973,Corvellec1999} separately in each $X_n$, we choose an almost critical point at that level. When the minimax values converge, the growth of the weights determines how small the derivative bounds must be to ensure weighted almost criticality.

\subsection{General minimax classes at each level}

\begin{defn}\label{def:minimax-class}
Let $M$ be a compact metric space and $M_0\subset M$ closed. Given a boundary class
\[
\Gamma_{0,n}\subset C(M_0,U_n),
\]
define
\[
\Gamma_n:=\{\gamma\in C(M,U_n):\, \gamma|_{M_0}\in\Gamma_{0,n}\}.
\]
The minimax value at level $n$ is
\[
c_n:=\inf_{\gamma\in\Gamma_n}\sup_{s\in M}J_n\bigl(\gamma(s)\bigr),
\]
and the boundary energy is
\[
b_n:=\sup_{\gamma_0\in\Gamma_{0,n}}\sup_{s\in M_0}J_n\bigl(\gamma_0(s)\bigr).
\]
We use the conventions $\inf\emptyset=+\infty$ and $\sup\emptyset=-\infty$.
\end{defn}

\begin{lem}\label{lem:boundary-invariance}
In Definition~\ref{def:minimax-class}, let $c_n\in\R$ and
$\varepsilon_n>0$. Suppose that $b_n<c_n-2\varepsilon_n$ and let $\eta_n$ be the deformation of
Theorem~\ref{thm:quantitative-deformation} at $c_n$ with parameter
$\varepsilon_n$. For every $\gamma\in\Gamma_n$ and $t\in[0,1]$,
\[
 \eta_n(t,\gamma(s))=\gamma(s)\quad(s\in M_0),\qquad
 \eta_n(t,\gamma(\cdot))\in\Gamma_n .
\]
\end{lem}
\begin{proof}
Since $\gamma|_{M_0}\in\Gamma_{0,n}$, for $s\in M_0$ we have
\[
 J_n(\gamma(s))\le b_n<c_n-2\varepsilon_n .
\]
Thus $\gamma(s)$ lies outside the energy band and is fixed by
\textup{(D2)}. By continuity and \textup{(D3)}, the map
$s\mapsto\eta_n(t,\gamma(s))$ belongs to $C(M,U_n)$.
Its restriction to $M_0$ is $\gamma|_{M_0}$, so it belongs to $\Gamma_n$.
\end{proof}

\begin{prop}\label{prop:minimax-near-critical}
Let $\Gamma_n\ne\emptyset$, $b_n<c_n\in\R$ and $\alpha_n>0$. Assume that $\varepsilon_n,\delta_n>0$ and $\gamma_n\in\Gamma_n$ can be chosen simultaneously such that
\[
0<\varepsilon_n<\min\Bigl\{\frac{c_n-b_n}{4},\alpha_n\Bigr\},\qquad
\sup_{s\in M}J_n(\gamma_n(s))\le c_n+\varepsilon_n,
\]
and
\[
S_n:=\gamma_n(M),\qquad (S_n)_{3\delta_n}^{(n)}\subset U_n,\qquad
\frac{4\varepsilon_n}{\delta_n}\le\alpha_n.
\]
Then there exists $u_n\in U_n$ satisfying
\[
\dist_n(u_n,S_n)\le2\delta_n,\qquad
\abs{J_n(u_n)-c_n}\le2\varepsilon_n\le2\alpha_n,\qquad
\norm{J_n'(u_n)}_{X_n^*}\le\alpha_n.
\]
\end{prop}

\begin{proof}
Write $R_n:=J_n^{-1}([c_n-2\varepsilon_n,c_n+2\varepsilon_n])\cap(S_n)_{2\delta_n}^{(n)}$. Since $S_n$ is compact and $\sup_{S_n}J_n\ge c_n$, while $\sup_{S_n}J_n\le c_n+\varepsilon_n$, we have $R_n\ne\emptyset$. If the conclusion failed, then throughout $R_n$ we would have
\[
\norm{J_n'(u)}_{X_n^*}>\alpha_n\ge\frac{4\varepsilon_n}{\delta_n}.
\]
By Theorem~\ref{thm:quantitative-deformation} there is a deformation by homeomorphisms preserving $U_n$ such that
\[
\eta_n\bigl(1,J_n^{c_n+\varepsilon_n}\cap S_n\bigr)\subset J_n^{c_n-\varepsilon_n}.
\]
Since $\varepsilon_n<\frac{c_n-b_n}{4}$, we have $b_n<c_n-2\varepsilon_n$.
By Lemma~\ref{lem:boundary-invariance},
$\widetilde\gamma_n:=\eta_n(1,\gamma_n(\cdot))$ belongs to $\Gamma_n$.
On the other hand,
\[
\sup_{s\in M}J_n(\widetilde\gamma_n(s))\le c_n-\varepsilon_n,
\]
contradicting the definition of $c_n$.
\end{proof}

\begin{cor}\label{cor:structure-abstract-full-space-selection}
Suppose that $\Gamma_n\ne\emptyset$, $c_n\in\R$, and $b_n<c_n$. If $U_n=X_n$, then for every
$\alpha_n>0$ one can meet the simultaneous selection conditions and obtain the almost critical point of Proposition \ref{prop:minimax-near-critical}.
\end{cor}
\begin{proof}
First choose $0<\varepsilon_n<\min\{\frac{c_n-b_n}{4},\alpha_n\}$.
By the definition of the minimax value, choose $\gamma_n\in\Gamma_n$ such that
$\sup_MJ_n(\gamma_n)\le c_n+\varepsilon_n$.
Set $\delta_n=\frac{4\varepsilon_n}{\alpha_n}$. Then
$\frac{4\varepsilon_n}{\delta_n}=\alpha_n$, and
$(\gamma_n(M))_{3\delta_n}^{(n)}\subset U_n=X_n$.
Thus Proposition \ref{prop:minimax-near-critical} applies.
\end{proof}

\begin{cor}\label{rem:minimax-to-PS}
For each $n$ take $u_n$ as in Proposition~\ref{prop:minimax-near-critical}.
\begin{enumerate}[label=\textup{(\roman*)},leftmargin=2.8em]
\item If $u_n\in C_n\subset B_n$, $\alpha_n\to0$ and $a_n(C_n)\alpha_n\to0$, then $\Sigma_n(u_n)\to0$.
\item If $u_n\in\Omega_n\subset C_n$, the weight family $Q$ satisfies
the control conditions of Definition \ref{def:weight} on $\{\Omega_n\}$, and
\[
 C_{Q,n}:=\sup_{\Omega_n}Q_n<\infty,\qquad C_{Q,n}\alpha_n\to0,
\]
then $\Theta_n(u_n)\to0$. If also $c_n\to c$, then $\{u_n\}$ is a weighted Palais--Smale sequence with loss at level $c$.
\end{enumerate}
\end{cor}
\begin{proof}
We have $\mu_n(u_n)\le\alpha_n$ by Proposition~\ref{prop:minimax-near-critical}.
In case \textup{(i)}, since $\alpha_n>0$ and $a_n(C_n)\alpha_n\to0$,
we have $a_n(C_n)<\infty$ for all sufficiently large $n$.
For these $n$, Lemma~\ref{lem:loss-bound} yields
\[
 \Sigma_n(u_n)\le(1+a_n(C_n))\alpha_n\longrightarrow0.
\]
In case \textup{(ii)}, we apply Lemma~\ref{lem:weight-controls-all} to obtain
\[
 \Theta_n(u_n)\le3C_{Q,n}\alpha_n\longrightarrow0.
\]
Since $u_n\in\Omega_n$ and $Q_n\ge1$, we have
$0<\alpha_n\le C_{Q,n}\alpha_n\to0$. Thus
$|J_n(u_n)-c_n|\le2\alpha_n\to0$ and $J_n(u_n)\to c$ whenever $c_n\to c$.
These two limits are precisely the conditions in Definition \ref{def:weighted-PS}.
\end{proof}

\subsection{Nested mountain-pass geometry}

\begin{assum}\label{ass:mountain-pass-geometry}
There exist an integer $n_0\ge 1$, constants $\rho>0$ and $\beta>0$, and $e\in X_{n_0}$ with the following properties. For every $n\ge n_0$, set $e_n:=i_{n_0,n}e\in X_n$. Then $0,e_n\in U_n$ and $\{u\in X_n:\norm{u}_n=\rho\}\subset U_n$, a continuous path in $U_n$ joins $0$ to $e_n$, and
\begin{enumerate}[label=(\roman*),leftmargin=2.5em]
\item $J_n(0)=0$;
\item $\norm{e_n}_n>\rho$;
\item $\displaystyle\inf_{\norm{u}_n=\rho}J_n(u)\ge \beta$;
\item $J_n(e_n)\le 0$.
\end{enumerate}
\end{assum}

\begin{rem}\label{rem:mp-geometry-comments}
The norm-nonincreasing property of the embeddings does not ensure $\norm{e_n}_n>\rho$, so condition \textup{(ii)} of Assumption \ref{ass:mountain-pass-geometry} must be verified separately.
If $J_n(u)=\tfrac12\|E_n(u)\|_{Y_n}^2$, nonnegativity shows that \textup{(i)} and \textup{(iv)} are equivalent to $E_n(0)=0$ and $E_n(e_n)=0$, respectively.
\end{rem}

\begin{defn}\label{def:mp-class}
For $n\ge n_0$, define
\[
\Gamma_n:=\{\gamma\in C([0,1],U_n):\, \gamma(0)=0,\ \gamma(1)=e_n\},
\]
and
\[
c_n:=\inf_{\gamma\in\Gamma_n}\max_{t\in[0,1]}J_n\bigl(\gamma(t)\bigr).
\]
\end{defn}

\begin{lem}\label{lem:mp-level-lower-bound}
Under Assumption \ref{ass:mountain-pass-geometry}, for every $n\ge n_0$,
\[
c_n\ge \beta.
\]
\end{lem}

\begin{proof}
Take any $\gamma\in\Gamma_n$. Since $t\mapsto\norm{\gamma(t)}_n$ is continuous and
\[
\norm{\gamma(0)}_n=0,\qquad \norm{\gamma(1)}_n=\norm{e_n}_n>\rho,
\]
there exists $t_\gamma\in(0,1)$ such that $\norm{\gamma(t_\gamma)}_n=\rho$. By Assumption~\ref{ass:mountain-pass-geometry}\textup{(iii)},
\[
\max_{t\in[0,1]}J_n\bigl(\gamma(t)\bigr)\ge J_n\bigl(\gamma(t_\gamma)\bigr)\ge \beta.
\]
Taking the infimum over $\gamma$ proves the assertion.
\end{proof}

\subsection{Mountain-pass selection and control of the loss}

\begin{lem}\label{lem:mp-near-critical}
Under Assumption \ref{ass:mountain-pass-geometry}, fix $n\ge n_0$. Given $\varepsilon_n>0$, choose $\gamma_n\in\Gamma_n$ such that
\begin{equation}\label{eq:mp-near-optimal}
\max_{t\in[0,1]}J_n\bigl(\gamma_n(t)\bigr)\le c_n+\varepsilon_n.
\end{equation}
Set $S_n:=\gamma_n([0,1])$. For $\delta_n>0$, denote the intersection of the energy band with the closed $3\delta_n$-neighborhood of the path image $S_n$ by
\begin{equation}\label{eq:mp-near-critical-region}
R_n:=J_n^{-1}\bigl([c_n-2\varepsilon_n,c_n+2\varepsilon_n]\bigr)\cap (S_n)_{3\delta_n}^{(n)}.
\end{equation}
If the parameters satisfy
\begin{equation}\label{eq:mp-parameter}
0<\varepsilon_n<\frac{\beta}{4},\qquad \lambda_n:=\frac{4\varepsilon_n}{\delta_n},
\end{equation}
and $(S_n)_{3\delta_n}^{(n)}\subset U_n$, then there exists $u_n\in R_n$ such that
\begin{equation}\label{eq:mp-near-critical-conclusion}
\dist_n(u_n,S_n)\le 3\delta_n,\qquad \abs{J_n(u_n)-c_n}\le 2\varepsilon_n,\qquad \norm{J_n'(u_n)}_{X_n^*}\le \lambda_n.
\end{equation}
\end{lem}

\begin{proof}
The maximum energy of the nearly optimal path lies in $[c_n,c_n+\varepsilon_n]$,
and a point where this maximum is attained belongs to $R_n$. Thus $R_n\ne\emptyset$.

Suppose, to the contrary, that the conclusion fails. Then, for every $u\in R_n$,
\begin{equation}\label{eq:mp-gradient-lower}
\norm{J_n'(u)}_{X_n^*}>\lambda_n=\frac{4\varepsilon_n}{\delta_n}.
\end{equation}
In Theorem \ref{thm:quantitative-deformation}, take
$(S,c,\varepsilon,\delta)=(S_n,c_n,\varepsilon_n,\delta_n)$.
The set $R_n$ contains the intersection of the energy band with the closed $2\delta_n$-neighborhood of $S_n$ required by that theorem,
and the entire closed $3\delta_n$-neighborhood of $S_n$ is contained in $U_n$. Thus \eqref{eq:mp-gradient-lower}
verifies its lower bound for the derivative norm within the level.

Take $M=[0,1]$ and $M_0=\{0,1\}$ in Definition~\ref{def:minimax-class},
with the prescribed endpoint values $0$ and $e_n$.
By Lemma~\ref{lem:mp-level-lower-bound} and \eqref{eq:mp-parameter},
\begin{equation}\label{eq:mp-endpoints}
 b_n=\max\{J_n(0),J_n(e_n)\}=0<\frac{\beta}{2}<c_n-2\varepsilon_n .
\end{equation}
Let $\eta_n$ be the deformation just obtained.
By \eqref{eq:mp-endpoints} and Lemma~\ref{lem:boundary-invariance},
the path $\widetilde\gamma_n(t)=\eta_n(1,\gamma_n(t))$ has the same
endpoints as $\gamma_n$ and belongs to $\Gamma_n$.

By \eqref{eq:mp-near-optimal}, $S_n\subset J_n^{c_n+\varepsilon_n}$. Applying (D4) to the entire path, we obtain
\[
\max_{t\in[0,1]}J_n\bigl(\widetilde{\gamma}_n(t)\bigr)\le c_n-\varepsilon_n.
\]
This contradicts the definition $c_n=\inf_{\gamma\in\Gamma_n}\max_{t\in[0,1]}J_n(\gamma(t))$.
\end{proof}

\begin{lem}\label{lem:mp-loss-control}
For each $n\ge n_0$, let $\gamma_n\in\Gamma_n$ and $\varepsilon_n,\delta_n>0$ satisfy the hypotheses of Lemma \ref{lem:mp-near-critical}, and set $\lambda_n:=\frac{4\varepsilon_n}{\delta_n}$. Suppose that
\begin{equation}\label{eq:mp-region-admissible}
R_n\subset\Omega_n\subset C_n\subset B_n,
\end{equation}
and that the weight family $Q$ satisfies the control conditions of Definition \ref{def:weight} on $\{\Omega_n\}$, with the weight bound
\begin{equation}\label{eq:mp-weight-bound}
C_{Q,n}:=\sup_{u\in R_n}Q_n(u)<+\infty.
\end{equation}
Set $a_n:=a_n(R_n)$. Then the sequence $\{u_n\}_{n\ge n_0}$ obtained from Lemma \ref{lem:mp-near-critical}, with $u_n\in R_n$, satisfies
\begin{equation}\label{eq:mp-loss-estimates}
\begin{aligned}
\mu_n(u_n)&\le \lambda_n, & Q_n(u_n)\mu_n(u_n)&\le C_{Q,n}\lambda_n,\\
\nu_n(u_n)&\le a_n\lambda_n, & \Theta_n(u_n)&\le 3C_{Q,n}\lambda_n.
\end{aligned}
\end{equation}
If, in addition,
\begin{equation}\label{eq:mp-rate}
C_{Q,n}\lambda_n\to 0,
\end{equation}
then
\begin{equation}\label{eq:mp-Theta-to-zero}
\Theta_n(u_n)\longrightarrow 0,\qquad \Sigma_n(u_n)\longrightarrow 0.
\end{equation}
If also
\begin{equation}\label{eq:mp-summable-rate}
\sum_{n=n_0}^{\infty}a_n\lambda_n<+\infty,
\end{equation}
then the norms of the corrections between levels are summable, that is,
\begin{equation}\label{eq:mp-summable}
\sum_{n=n_0}^{\infty}\norm{G_n(u_n)J_n'(u_n)}_{n+1}<+\infty.
\end{equation}
\end{lem}

\begin{proof}
The points selected in Lemma~\ref{lem:mp-near-critical} lie in $R_n$ and satisfy $\mu_n(u_n)\le\lambda_n$.
In particular, $R_n$ is nonempty. By \eqref{eq:weight-local-loss}
and \eqref{eq:mp-weight-bound},
$a_n\le C_{Q,n}-1-\kappa_n<\infty$.
Applying Lemma~\ref{lem:loss-bound} on $R_n$, we obtain
\[
\nu_n(u_n)\le a_n\lambda_n,\qquad
Q_n(u_n)\mu_n(u_n)\le C_{Q,n}\lambda_n.
\]
Since $R_n\subset\Omega_n$, the control conditions hold at $u_n$. Hence $\Theta_n(u_n)\le3C_{Q,n}\lambda_n$ by Lemma~\ref{lem:weight-controls-all}, proving \eqref{eq:mp-loss-estimates}.
Together with $\Sigma_n\le\Theta_n$, condition \eqref{eq:mp-rate} implies \eqref{eq:mp-Theta-to-zero}.
If \eqref{eq:mp-summable-rate} holds, we obtain \eqref{eq:mp-summable} by summing $\nu_n(u_n)\le a_n\lambda_n$.
\end{proof}

\Needspace{10\baselineskip}
\subsection{The nested mountain-pass theorem}

\begin{thm}\label{thm:weighted-mountain-pass}%
\resultmark{Nested mountain pass}%
Suppose that the following conditions hold.
\begin{enumerate}[label=(MP\arabic*),leftmargin=3.2em]
\item Assumptions~\ref{ass:structure-abstract-weighted-regions}
and~\ref{ass:limit-framework} hold.
\item The mountain-pass geometry of Assumption~\ref{ass:mountain-pass-geometry}
holds at each level $n\ge n_0$.
\item The mountain-pass values satisfy $c_n\to c\in\R$.
\item For the regions $R_n$ in \eqref{eq:mp-near-critical-region},
$R_n\subset\Omega_n\subset C_n\subset B_n$. The weights satisfy
Definition~\ref{def:weight} on $\{\Omega_n\}$ and
$C_{Q,n}:=\sup_{R_n}Q_n<\infty$.
\item The paths $\gamma_n\in\Gamma_n$ and parameters
$\varepsilon_n,\delta_n>0$ defining the regions in \textup{(MP4)}
can be chosen simultaneously so that \eqref{eq:mp-near-optimal},
\eqref{eq:mp-parameter} and $(\gamma_n([0,1]))_{3\delta_n}^{(n)}
\subset U_n$ hold, with
\[
 \varepsilon_n\to0,\qquad C_{Q,n}\lambda_n\to0,\qquad
 \lambda_n=\frac{4\varepsilon_n}{\delta_n}.
\]
\item The local weighted Palais--Smale condition
$(\PS)^Q_c(\{\Omega_n\})$ of Definition~\ref{def:local-PSQ} holds.
\end{enumerate}
Then one can choose $u_n\in R_n$ satisfying \eqref{eq:mp-near-critical-conclusion} for $n\ge n_0$. There exist a subsequence $\{u_{n_j}\}$ and a point $u\in U_\infty\subset Z$ such that
\[
j_{n_j}u_{n_j}\to u\quad\text{in } Z,\qquad \dJinf(u)[\phi]=0,\qquad \forall\,\phi\in\Xalg.
\]
We have $c\ge\beta$. If the functional values are compatible, then
$J_\infty(u)=c$. In this case $u\ne0$ whenever $0\in D_{\mathrm{val}}$
and $J_\infty(0)=0$. Under Assumption~\ref{ass:el-identify}, $u$ is a weak solution of the target limiting equation.
\end{thm}

\begin{proof}
\textbf{Step 1. Selection at each level.}
For each $n\ge n_0$ choose $\varepsilon_n,\delta_n>0$ and a nearly optimal path $\gamma_n$ as in (MP4) and (MP5). With the geometry in (MP2), these choices meet the hypotheses of Lemma~\ref{lem:mp-near-critical}. Setting $\lambda_n=\frac{4\varepsilon_n}{\delta_n}$, we can thus select $u_n\in R_n$ with
\begin{equation}\label{eq:mp-proof-near-critical}
\abs{J_n(u_n)-c_n}\le 2\varepsilon_n,\qquad \norm{J_n'(u_n)}_{X_n^*}\le \lambda_n.
\end{equation}
By $c_n\to c$ in (MP3) and $\varepsilon_n\to 0$ in (MP5),
\begin{equation}\label{eq:mp-proof-energy}
\abs{J_n(u_n)-c}\le2\varepsilon_n+\abs{c_n-c}\longrightarrow0.
\end{equation}

\textbf{Step 2. Weighted estimates.}
Since $u_n\in R_n\subset\Omega_n$ by \textup{(MP4)}, we have
$1\le C_{Q,n}<\infty$. Thus $0<\lambda_n\le C_{Q,n}\lambda_n\to0$
by \textup{(MP5)}. Lemma~\ref{lem:mp-loss-control} now yields
\begin{equation}\label{eq:mp-proof-Theta}
0\le\Theta_n(u_n)\le 3C_{Q,n}\lambda_n\longrightarrow0.
\end{equation}
The points $u_n\in\Omega_n$ therefore form a weighted PS sequence at $c$.

\textbf{Step 3. Compactness and criticality.}
By \textup{(MP6)} and Definition~\ref{def:local-PSQ},
\begin{equation}\label{eq:mp-proof-tame}
\sup_{n\ge n_0}T_n(u_n)<+\infty .
\end{equation}
The finite covering condition on $\{\Omega_n\}$ also holds by
\textup{(MP6)}. Applying the compactness criterion in
Theorem~\ref{thm:weighted-PS-compactness}\textup{(i)}, we obtain a
subsequence with $j_{n_j}u_{n_j}\to u$ in $Z$. The bound on $T_n(u_n)$
places $u$ in $U_\infty$. For $\phi=j_m v$ with $v\in X_m$ and
$n_j\ge m$, \eqref{eq:mp-proof-near-critical} yields
\[
 \abs{J'_{n_j}(u_{n_j})[i_{m,n_j}v]}
 \le \lambda_{n_j}\norm{v}_m\longrightarrow0
\]
by Lemma~\ref{lem:norm-decay}. Weak compatibility in \textup{(MP1)}
therefore implies $\dJinf(u)[\phi]=0$ for every $\phi\in\Xalg$.
Since $c_n\ge\beta$ by Lemma~\ref{lem:mp-level-lower-bound},
we have $c\ge\beta$. If the functional values are compatible, then
$J_\infty(u)=c\ge\beta$ by \eqref{eq:mp-proof-energy}.
If also $J_\infty(0)=0$, then $J_\infty(u)>J_\infty(0)$, so $u\ne0$.
By Corollary~\ref{cor:dense-extension}, $\dJinf(u)$ extends by zero to
$\mathcal D$. Under Assumption~\ref{ass:el-identify}, $u$ is therefore
a weak solution of the limiting equation.
\end{proof}

The next theorem specifies when a limiting critical point represents an analytic quasiperiodic solution.

\Needspace{7\baselineskip}
\begin{thm}\label{thm:abstract-existence}%
\resultmark{From minimax points to solutions}%
Under Assumption \ref{ass:structure-abstract-weighted-regions}, suppose that the following conditions hold at some level $c\in\R$.
\begin{enumerate}[label=(\roman*),leftmargin=2.5em]
\item Minimization or minimax within the levels, together with a quantitative deformation preserving the admissible class, produces a weighted Palais--Smale sequence with loss satisfying Definition \ref{def:weighted-PS}.
\item Either $(\PS)^Q_c$ holds, or the local condition $(\PS)^Q_c(\{\Omega_n\})$ holds and the sequence in \textup{(i)} satisfies $u_j\in\Omega_{n_j}\subset C_{n_j}$.
\item Assumption~\ref{ass:limit-framework} holds for the auxiliary
functions $T_n$ used in \textup{(ii)}.
\end{enumerate}
Then the sequence in \textup{(i)} has a subsequence, still denoted by $u_j\in C_{n_j}$, whose images converge to a limiting critical point $u\in U_\infty$. More precisely,
\[
j_{n_j}u_j\longrightarrow u\quad\text{in }Z,\qquad
\dJinf(u)[\phi]=0,\quad \phi\in\Xalg.
\]
If the functional values are compatible, then $J_\infty(u)=c$.
Under Assumption~\ref{ass:el-identify}, $u$ is a weak solution of
the limiting equation.

Suppose that Assumption~\ref{ass:el-identify} holds and that $u$ has a representative $U(\theta)$ that is $2\pi$-periodic in each real phase variable and analytic in the strip
$|\operatorname{Im}\theta|_\infty<\rho_*$ for some $\rho_*>0$.
Let $p\ge1$ be an integer, $\Omega\in\R^{d\times p}$ and $\theta_0\in\R^d$. If the substitution
\[
 v(x)=U(\Omega x+\theta_0),\qquad x\in\R^p,
\]
takes weak solutions of the limiting equation to solutions of the original equation, then $v$ is an analytic quasiperiodic solution of the original equation. We use quasiperiodicity in the sense of a finite set of generating frequencies. For $p=1$, the function $v$ has no nonzero period if and only if its frequency module has rank at least two.

For the fixed pair $(\Omega,\theta_0)$, let $\mathcal N\subset Z$ consist of the points admitting a representative $U$ for which this substitution yields a trivial solution of the original equation. If $u\notin\mathcal N$, then $v$ is nontrivial. One sufficient condition is compatibility of functional values together with the energy separation
\[
c\notin J_\infty(\mathcal N\cap D_{\mathrm{val}}).
\]
Alternatively, it suffices that there exist $d_0>0$ such that
\[
\operatorname{dist}_Z(j_{n_j}u_j,\mathcal N)\ge d_0
\qquad\text{for all }j.
\]
\end{thm}

\begin{proof}
By (i), there exist $n_j\to\infty$ and $u_j\in C_{n_j}$ satisfying
\[
J_{n_j}(u_j)\longrightarrow c,\qquad
\Theta_{n_j}(u_j)\longrightarrow0.
\]
In the local case $u_j\in\Omega_{n_j}$ by \textup{(ii)}.
Condition \textup{(ii)} supplies the finite coverings and the bound
$\sup_jT_{n_j}(u_j)<\infty$. By \textup{(iii)} and
Theorem~\ref{thm:weighted-PS-compactness}\textup{(i)}, a subsequence
of $(j_{n_j}u_j)$ converges strongly in $Z$ to some $u\in U_\infty$
with $\dJinf(u)[\phi]=0$ for every $\phi\in\Xalg$.
Since $J_{n_j}(u_j)\to c\in\R$, we also have $u\in\Ueff\cap D_{\mathrm{val}}$ by Definitions~\ref{def:eff-limit-domain} and~\ref{def:value-compat}.
Under compatibility of functional values, Theorem~\ref{thm:weighted-PS-compactness}\textup{(i)} identifies the energy as $J_\infty(u)=c$. By Corollary~\ref{cor:dense-extension}, the limiting directional derivative extends by zero to $\mathcal D$. Under Assumption~\ref{ass:el-identify}, this is precisely the weak formulation of the limiting equation.

For the set $\mathcal N$ defined in the theorem, if compatibility of functional values and the energy separation condition
$c\notin J_\infty(\mathcal N\cap D_{\mathrm{val}})$ hold, then $u\in D_{\mathrm{val}}$ and $J_\infty(u)=c$ imply $u\notin\mathcal N$.
If $\mathcal N=\emptyset$, nontriviality is automatic. Otherwise, if there exists $d_0>0$ such that
$\dist_Z(j_{n_j}u_j,\mathcal N)\ge d_0$ for every $j$, then by continuity of the distance function we have
\[
\dist_Z(u,\mathcal N)
=\lim_{j\to\infty}\dist_Z(j_{n_j}u_j,\mathcal N)
\ge d_0>0,
\]
and again $u\notin\mathcal N$.

For the application to the original equation, use the substitution assumed in the theorem:
\[
v(x)=U(\Omega x+\theta_0).
\]
Periodicity of $U$ makes $v$ quasiperiodic. To verify analyticity, choose $r>0$ such that
$\norm{\Omega}_{\infty\to\infty}r<\rho_*$. Then
\[
|\operatorname{Im}x|_\infty<r
\quad\Longrightarrow\quad
|\operatorname{Im}(\Omega x+\theta_0)|_\infty
\le \norm{\Omega}_{\infty\to\infty}|\operatorname{Im}x|_\infty<\rho_*.
\]
Thus $v$ is analytic in this complex strip. By the correspondence between the substitution and the equations, the weak formulation of the target limiting equation satisfied by $u$ implies that $v$ satisfies the original equation. If also $u\notin\mathcal N$, then, by the definition of $\mathcal N$, $v$ is not a trivial solution of the original equation.

To determine the frequencies of $v$, write $\Lambda=\Omega^{\mathsf T}\Z^d$.
For $0<\rho<\rho_*$, we shift the integration contour in the Fourier coefficient formula by $-\mathrm i\rho(\operatorname{sgn}k_1,\ldots,\operatorname{sgn}k_d)$. Since $U$ is bounded on the closed substrip of width $\rho$ by periodicity, we obtain
$\|\widehat U(k)\|\le C_\rho e^{-\rho|k|_1}$. Absolute convergence permits us to group terms with the same frequency. Thus
\[
 v(x)=\sum_{\xi\in\Lambda}c_\xi e^{\mathrm i\xi\cdot x},\qquad
 c_\xi=\sum_{\substack{k\in\Z^d\\\Omega^{\mathsf T}k=\xi}}
       \widehat U(k)e^{\mathrm i k\cdot\theta_0}.
\]
For $\eta,\xi\in\Lambda$ the average of
$e^{\mathrm i(\eta-\xi)\cdot x}$ over $[-T,T]^p$ is
\[
 \prod_{\ell=1}^p
 \frac{\sin((\eta_\ell-\xi_\ell)T)}{(\eta_\ell-\xi_\ell)T},
\]
where a factor with $\eta_\ell=\xi_\ell$ is taken to be $1$.
The product is bounded in modulus by $1$ and tends to zero for
$\eta\ne\xi$. Since $\sum_{\eta\in\Lambda}\|c_\eta\|<\infty$,
termwise averaging and dominated convergence yield
\[
 c_\xi=\lim_{T\to\infty}\frac{1}{(2T)^p}
     \int_{[-T,T]^p}v(x)e^{-\mathrm i \xi\cdot x}\dd x.
\]
The frequency module of $v$ is $\operatorname{span}_{\Z}\{\xi:c_\xi\ne0\}$.
For $p=1$, suppose that $T>0$ is a period. Translation in the averaging formula then implies
$e^{\mathrm i\xi T}c_\xi=c_\xi$.
Thus $\xi\in\frac{2\pi}{T}\Z$ whenever $c_\xi\ne0$, so the module has rank at most one.
Conversely, $\Lambda$ is generated by the images of the standard
basis of $\Z^d$ and is torsion-free as a subgroup of $\R$.
It is therefore free abelian of finite rank, as is the frequency
module of $v$, a subgroup of $\Lambda$.
If it has rank zero, $v$ is constant. If it has rank one, it has a single generator $\xi_0\ne0$, and each term of the Fourier series has period $\frac{2\pi}{|\xi_0|}$.
\end{proof}

\begin{rem}\label{rem:analytic-necessity}
Let $X_n=X_{\rho_n}$ be spaces of analytic functions of widths
$\rho_n\downarrow\bar\rho>\rho^*>0$, and suppose that
$X_{\bar\rho}\Subset X_{\rho^*}=Z$ with the natural inclusions.
Suppose that every weighted PS sequence at $c$ in the prescribed
regions satisfies $\sup_jT_{n_j}(u_j)<\infty$ and that this bound
implies $\sup_j\|u_j\|_{X_{\bar\rho}}<\infty$. The compact embedding
then yields a subsequence converging in $Z$. By
Theorem~\ref{thm:weighted-PS-compactness}\textup{(i)} the covering
condition holds on these regions. Each limit has analytic width
at least $\rho^*$. If the widths tend to zero, analyticity of the
limit requires a separate regularity argument.
\end{rem}

\section{The nested linking theorem}\label{sec:9}

Following Benci--Rabinowitz \cite{BenciRabinowitz1979}, we use the linking of the boundary of a finite-dimensional cylinder with a sphere in a complementary space. This geometry supplies a lower bound for the minimax value at each level. Theorem~\ref{thm:weighted-linking} assumes that these values converge and that almost critical points with the required energy and derivative bounds exist in the prescribed regions. Under the weight bounds, local weighted compactness and weak compatibility, a subsequence converges in $Z$ to a limiting critical point. Compatibility of the values then identifies its energy with the limit of the linking values. Lemma~\ref{lem:linking-selection} shows how to select these points by applying Proposition~\ref{prop:minimax-near-critical}.

\begin{assum}\label{ass:linking-geometry}
For each $n$, there is an orthogonal Hilbert space decomposition
\begin{equation}\label{eq:linking-decomp}
X_n=V_n\oplus W_n,\qquad \dim V_n<+\infty.
\end{equation}
Moreover, there exist constants depending on $n$,
\begin{equation}\label{eq:linking-constants}
0<\rho_n<R_n,\qquad \alpha_n>\beta_n,
\end{equation}
and a vector $e_n\in W_n$ satisfying
\begin{equation}\label{eq:linking-e}
\norm{e_n}_n=1.
\end{equation}
Define the following sphere and finite-dimensional cylinder:
\begin{itemize}[leftmargin=2.5em]
\item the sphere $S_n:=\{w\in W_n:\, \norm{w}_n=\rho_n\}$;
\item the finite-dimensional cylinder $\mathcal{Q}_n:=\{v+se_n:\, v\in V_n,\ \norm{v}_n\le R_n,\ 0\le s\le R_n\}$.
\end{itemize}
Here $\partial\mathcal Q_n$ denotes the relative boundary of $\mathcal Q_n$ in $V_n\oplus\mathbb R e_n$;
the interior and boundary of the parameter cylinder are taken in $V_n\times\mathbb R$.
Require $\mathcal{Q}_n\cup S_n\subset U_n$. For $J_n$, assume
\begin{equation}\label{eq:linking-separation}
\sup_{\partial \mathcal{Q}_n}J_n\le \beta_n<\alpha_n\le \inf_{S_n}J_n.
\end{equation}
Assume also that the lower bounds $\alpha_n$ satisfy
\begin{equation}\label{eq:linking-uniform}
\liminf_{n\to\infty}\alpha_n=:\alpha>0.
\end{equation}
\end{assum}

\begin{defn}\label{def:linking-class}
Define
\begin{equation}\label{eq:linking-class}
\Gamma_n:=\{h\in C(\mathcal{Q}_n,U_n):\, h|_{\partial \mathcal{Q}_n}=\Id\}.
\end{equation}
The linking minimax value at level $n$ is
\begin{equation}\label{eq:linking-level}
c_n:=\inf_{h\in\Gamma_n}\sup_{u\in \mathcal{Q}_n}J_n\bigl(h(u)\bigr).
\end{equation}
\end{defn}

\begin{lem}\label{lem:linking-lower-bound}
Under Assumption \ref{ass:linking-geometry}, for every $n$,
\begin{equation}\label{eq:linking-lower-bound}
c_n\ge \alpha_n.
\end{equation}
\end{lem}

\begin{proof}
Take any $h\in\Gamma_n$. Let $P_{V_n}$ and $P_{W_n}$ be the orthogonal projections associated with $X_n=V_n\oplus W_n$. Consider the finite-dimensional map
\begin{equation}\label{eq:linking-F}
F(v,s):=\Bigl(P_{V_n}h(v+se_n),\, \norm{P_{W_n}h(v+se_n)}_n-\rho_n\Bigr),
\end{equation}
defined on the parameter cylinder
\begin{equation}\label{eq:linking-param-cylinder}
\widehat{\mathcal Q}_n:=\{(v,s)\in V_n\times[0,R_n]:\, \norm{v}_n\le R_n\}.
\end{equation}
Since $h=\Id$ on $\partial \mathcal{Q}_n$, for every $(v,s)\in\partial\widehat{\mathcal Q}_n$ we have $h(v+se_n)=v+se_n$, and therefore
\begin{equation}\label{eq:linking-F0}
F(v,s)=F_0(v,s):=(v,\, s-\rho_n).
\end{equation}
The map $F_0$ does not vanish on $\partial\widehat{\mathcal Q}_n$. Indeed,
\begin{itemize}[leftmargin=2.5em]
\item if $s=0$, the second component is $-\rho_n<0$;
\item if $s=R_n$, the second component is $R_n-\rho_n>0$;
\item if $\norm{v}_n=R_n$, the first component is $v\ne 0$.
\end{itemize}
Thus $F$ and $F_0$ agree on $\partial\widehat{\mathcal Q}_n$ and neither vanishes there. The straight-line homotopy between $F$ and $F_0$ is therefore fixed and nonzero on the boundary. By homotopy invariance of Brouwer degree,
\begin{equation}\label{eq:linking-degree}
\deg\bigl(F,\operatorname{int}(\widehat{\mathcal Q}_n),0\bigr)=\deg\bigl(F_0,\operatorname{int}(\widehat{\mathcal Q}_n),0\bigr)=1,
\end{equation}
because $F_0$ is a translation and its unique zero $(0,\rho_n)$ lies in $\operatorname{int}(\widehat{\mathcal Q}_n)$ (recall that $0<\rho_n<R_n$). Hence there exists an interior point $(v_*,s_*)\in\operatorname{int}(\widehat{\mathcal Q}_n)$ such that $F(v_*,s_*)=0$, that is,
\begin{equation}\label{eq:linking-zero}
P_{V_n}h(v_*+s_*e_n)=0,\qquad \norm{P_{W_n}h(v_*+s_*e_n)}_n=\rho_n.
\end{equation}
Therefore,
\begin{equation}\label{eq:linking-hit}
h(v_*+s_*e_n)\in W_n,\qquad \norm{h(v_*+s_*e_n)}_n=\rho_n,
\end{equation}
so $h(v_*+s_*e_n)\in S_n$. It follows from \eqref{eq:linking-separation} that
\begin{equation}\label{eq:linking-hit-value}
J_n\bigl(h(v_*+s_*e_n)\bigr)\ge \alpha_n.
\end{equation}
Hence
\begin{equation}\label{eq:linking-sup}
\sup_{u\in \mathcal{Q}_n}J_n\bigl(h(u)\bigr)\ge \alpha_n.
\end{equation}
Taking the infimum over $h\in\Gamma_n$ yields $c_n\ge \alpha_n$.
\end{proof}

\begin{lem}\label{lem:linking-selection}
Under Assumption~\ref{ass:linking-geometry}, fix $n$ and $\lambda_n>0$.
Suppose that $h_n\in\Gamma_n$ and $\varepsilon_n,\delta_n>0$ can be
chosen so that
\[
 \begin{aligned}
 0<\varepsilon_n&<\min\Bigl\{\frac{\alpha_n-\beta_n}{4},\lambda_n\Bigr\},&
 \max_{x\in\mathcal Q_n}J_n(h_n(x))&\le c_n+\varepsilon_n,\\
 4\varepsilon_n&\le\lambda_n\delta_n,&
 (h_n(\mathcal Q_n))_{3\delta_n}^{(n)}&\subset U_n .
 \end{aligned}
\]
If $\Omega_n\subset U_n$ contains
\[
 J_n^{-1}([c_n-2\varepsilon_n,c_n+2\varepsilon_n])
                 \cap(h_n(\mathcal Q_n))^{(n)}_{2\delta_n},
\]
then there exists $u_n\in\Omega_n$ such that
\[
 \abs{J_n(u_n)-c_n}\le2\varepsilon_n<2\lambda_n,\qquad
 \norm{J_n'(u_n)}_{X_n^*}\le\lambda_n .
\]
\end{lem}
\begin{proof}
The cylinder $\mathcal Q_n$ is compact since $V_n$ is finite dimensional.
In Definition~\ref{def:minimax-class} take $M=\mathcal Q_n$,
$M_0=\partial\mathcal Q_n$ and prescribe the identity on $M_0$.
The identity on $\mathcal Q_n$ belongs to $\Gamma_n$.
By \eqref{eq:linking-separation} and Lemma~\ref{lem:linking-lower-bound},
\[
 b_n\le\beta_n<\alpha_n\le c_n\le\max_{\mathcal Q_n}J_n<\infty .
\]
Hence $\varepsilon_n<\frac{c_n-b_n}{4}$. Apply
Proposition~\ref{prop:minimax-near-critical} with tolerance $\lambda_n$
to $h_n$. The point obtained lies within distance $2\delta_n$ of
$h_n(\mathcal Q_n)$ and its energy differs from $c_n$ by at most
$2\varepsilon_n$. It therefore belongs to $\Omega_n$.
\end{proof}

When $U_n=\Omega_n=X_n$ and $C_{Q,n}:=\sup_{X_n}Q_n<\infty$,
take $\lambda_n=\frac{1}{n(1+C_{Q,n})}$. Choose $\varepsilon_n$ in
the indicated interval, then $h_n$ by the definition of $c_n$,
and set $\delta_n=\frac{4\varepsilon_n}{\lambda_n}$.
As in Corollary~\ref{cor:structure-abstract-full-space-selection},
the neighborhood condition is automatic. In particular,
$C_{Q,n}\lambda_n\le \frac1n$.

\Needspace{7\baselineskip}
\begin{thm}\label{thm:weighted-linking}%
\resultmark{Nested linking}%
Under Assumptions \ref{ass:structure-abstract-weighted-regions} and \ref{ass:limit-framework}, suppose that the levelwise linking geometry (Assumption \ref{ass:linking-geometry}) holds and that
\begin{equation}\label{eq:linking-cn-conv}
c_n\to c\in\R.
\end{equation}
Suppose that there exist $u_n\in\Omega_n\subset C_n\subset B_n$ and $\lambda_n>0$ satisfying
\begin{equation}\label{eq:linking-near-critical}
\abs{J_n(u_n)-c_n}\le 2\lambda_n,\qquad \norm{J_n'(u_n)}_{X_n^*}\le \lambda_n.
\end{equation}
Assume that the weight family $Q$ satisfies the control conditions of Definition \ref{def:weight} on $\{\Omega_n\}$, with weight bounds
\begin{equation}\label{eq:linking-weight-bound}
C_{Q,n}:=\sup_{u\in\Omega_n}Q_n(u)<+\infty,
\end{equation}
and
\begin{equation}\label{eq:linking-rate}
C_{Q,n}\lambda_n\to 0.
\end{equation}
If the local weighted condition $(\PS)^Q_c(\{\Omega_n\})$ holds at level $c$ (Definition \ref{def:local-PSQ}), then there exist a subsequence $\{u_{n_j}\}$ and $u\in U_\infty\subset Z$ such that
\begin{equation}\label{eq:linking-conv}
j_{n_j}u_{n_j}\to u\quad\text{in } Z,
\end{equation}
and
\begin{equation}\label{eq:linking-critical}
\dJinf(u)[\phi]=0,\qquad \phi\in\Xalg.
\end{equation}
We have $c\ge\alpha>0$. If the functional values are compatible, then
\begin{equation}\label{eq:linking-value}
J_\infty(u)=c.
\end{equation}
In this case $u\ne0$ whenever $0\in D_{\mathrm{val}}$ and $J_\infty(0)=0$.
\end{thm}

\begin{proof}
Since $u_n\in\Omega_n$ and $Q_n\ge1$, \eqref{eq:linking-weight-bound}
and \eqref{eq:linking-rate} imply
\begin{equation}\label{eq:linking-lambda}
 0<\lambda_n\le C_{Q,n}\lambda_n\to0 .
\end{equation}
Combining \eqref{eq:linking-cn-conv}, \eqref{eq:linking-near-critical}
and \eqref{eq:linking-lambda}, we obtain
\begin{equation}\label{eq:linking-energy-conv}
J_n(u_n)\to c.
\end{equation}
By the weight bound \eqref{eq:linking-weight-bound},
\[
Q_n(u_n)\mu_n(u_n)\le C_{Q,n}\lambda_n\to 0.
\]
The control conditions of Definition~\ref{def:weight} hold at $u_n\in\Omega_n$. By Lemma~\ref{lem:weight-controls-all},
\begin{equation}\label{eq:linking-nu-bound}
\nu_n(u_n)=\norm{G_n(u_n)J_n'(u_n)}_{n+1}\le Q_n(u_n)\mu_n(u_n)\le C_{Q,n}\lambda_n\longrightarrow 0,
\end{equation}
and
\begin{equation}\label{eq:linking-mu-bound}
\norm{J_n'(u_n)}_{X_n^*}\le \lambda_n\to 0.
\end{equation}
Thus
\begin{equation}\label{eq:linking-Theta-zero}
\Theta_n(u_n)\le 3C_{Q,n}\lambda_n\longrightarrow 0.
\end{equation}
Hence $\{u_n\}$ is a weighted PS sequence at level $c$ lying in $\Omega_n$.

By the local condition of Definition~\ref{def:local-PSQ},
\begin{equation}\label{eq:linking-tame}
\sup_n T_n(u_n)<+\infty .
\end{equation}
The covering condition on $\{\Omega_n\}$ and
Theorem~\ref{thm:weighted-PS-compactness}\textup{(i)} yield a
subsequence $(u_{n_j})$ and a point $u\in Z$ such that
\begin{equation}\label{eq:linking-subseq-conv}
j_{n_j}u_{n_j}\to u\quad\text{in } Z.
\end{equation}
The bound on $T_n(u_n)$ places $u$ in $U_\infty$. By
Assumption~\ref{ass:limit-framework} the first variations are weakly
compatible for this same family $(T_n)$. The criticality assertion of
Theorem~\ref{thm:weighted-PS-compactness}\textup{(i)} therefore yields
\begin{equation}\label{eq:linking-subseq-critical}
\dJinf(u)[\phi]=0,\qquad \phi\in\Xalg.
\end{equation}
By Lemma \ref{lem:linking-lower-bound}, $c_n\ge \alpha_n$ for every $n$. Passing to the limit and using \eqref{eq:linking-uniform} in Assumption~\ref{ass:linking-geometry}, we obtain
\begin{equation}\label{eq:linking-c-lower}
c=\lim_{n\to\infty}c_n\ge \liminf_{n\to\infty}\alpha_n=\alpha>0.
\end{equation}
If the functional values are compatible, then
$J_\infty(u)=c\ge\alpha>0$ by \eqref{eq:linking-energy-conv}.
If also $J_\infty(0)=0$, then $u\ne0$.
\end{proof}

\section[Category, genus and equivariant multiplicity]{Lusternik--Schnirelmann category, genus, and equivariant multiplicity of limiting critical points}\label{sec:10}

For an account of limit relative category in Galerkin approximation, see Beauchemin and Frigon~\cite{BeaucheminFrigon2010}.
We estimate the Lusternik--Schnirelmann category, the Krasnosel'skii genus, and a $\T^d$-equivariant cohomological index of the compact set $K_c^\infty$ in Theorem \ref{thm:weighted-PS-compactness}.
For category and genus see \cite{Palais1966,Fadell1980}, and for cohomological indices of Lie group actions see Fadell and Rabinowitz \cite{FadellRabinowitz1978}.

We deform sets within each level. To obtain a critical point at a limiting minimax value, we can choose the bound on the derivative independently of the width of the energy band. To prove multiplicity at a common limiting value we choose a band containing the relevant minimax values. The estimate in Lemma~\ref{lem:localized-topological-deformation} allows us to lower the energy outside a neighborhood of the limiting critical set while keeping the displacement in $Z$ uniformly small.

Throughout this section, Assumptions~\ref{ass:structure-abstract-weighted-regions}
and~\ref{ass:limit-framework} hold. We fix the auxiliary functions $T_n$
and take weights $Q_n:C_n\to[1,+\infty)$.
For the deformations at each level we use the locally Lipschitz pseudogradient vector fields constructed in Lemma~\ref{lem:pseudo-gradient}. We write
\[
J_n^a=\{u\in U_n:J_n(u)\le a\},\qquad
E_n(a,\varepsilon)=J_n^{-1}([a-2\varepsilon,a+2\varepsilon]).
\]
The compactness hypothesis in this section is the global weighted
Palais--Smale condition of Definition~\ref{def:PSQ}. Its covering
condition yields the localization in
Theorem~\ref{thm:weighted-PS-compactness}\textup{(iii)}.
The bound on $(T_n)$ and weak compatibility ensure that the points
of $K_c^\infty$ are limiting critical points. We use compatibility
of functional values only to identify their energy. When $c_n\to c$,
the conditions on the energy bands and parameters need only hold
for all sufficiently large $n$.

\subsection{Deformation at a fixed level and minimax values}

\begin{defn}\label{def:layer-index}
Let $\mathcal F_n$ be a family of closed subsets of $U_n$ containing the empty set. Closedness means either relative closedness in $U_n$ or closedness in $X_n$, with this choice fixed for each minimax problem. Let
\[
I_n:\mathcal{F}_n\longrightarrow\N\cup\{0,+\infty\},\qquad I_n(\emptyset)=0.
\]
We use the following three properties.
\begin{enumerate}[label=(I\arabic*),leftmargin=2.8em]
\item If $A\subset B$ and $A,B\in\mathcal{F}_n$, then $I_n(A)\le I_n(B)$.
\item If $A,B,A\cup B\in\mathcal{F}_n$, then $I_n(A\cup B)\le I_n(A)+I_n(B)$.
\item If $\eta:X_n\to X_n$ is a homeomorphism preserving $U_n$ and the admissible class, then $I_n(\eta(A))=I_n(A)$ for $A\in\mathcal F_n$. For the genus we require $\eta$ to be odd, and for the torus index we require $\eta$ to be equivariant.
\end{enumerate}
For the genus and the torus index we shall also prove that, for admissible
sets $A,B$ closed in $X_n$, a continuous odd or equivariant map $A\to B$,
respectively, implies $I_n(A)\le I_n(B)$.
\end{defn}

\begin{lem}\label{lem:ls-deformation}
Fix $n$. Let $a\in\R$, $\varepsilon,\lambda>0$, and set
\[
E:=J_n^{-1}([a-2\varepsilon,a+2\varepsilon]).
\]
Suppose that $E$ is closed in $X_n$ and that $\mu_n(u)\ge\lambda$ for all $u\in E$.
The closedness condition holds in particular when $E\subset C_n$.
Then there exists a continuous deformation $\eta_{n,t}:X_n\to X_n$, $0\le t\le1$, with the following properties.
\begin{enumerate}[label=(\roman*),leftmargin=2.5em]
\item $\eta_{n,0}=\Id$. Each $\eta_{n,t}$ is a homeomorphism, preserves $U_n$, and is the identity on $X_n\setminus E$.
\item $J_n(\eta_{n,t}(u))\le J_n(u)$ for $u\in U_n$.
\item $\eta_{n,1}(J_n^{a+\varepsilon})\subset J_n^{a-\varepsilon}$.
\end{enumerate}
If $J_n$ is even and $U_n=-U_n$, the deformation can be chosen odd. If a compact group acts linearly, continuously, and isometrically on $X_n$, and both $U_n$ and $J_n$ are invariant, the deformation can be chosen equivariant.
\end{lem}

\begin{proof}
If $E\subset C_n$, then
\[
 E=(J_n|_{C_n})^{-1}([a-2\varepsilon,a+2\varepsilon])
\]
is closed in $C_n$ by continuity. Since $C_n$ is closed in $X_n$ by
Assumption~\ref{ass:structure-abstract-weighted-regions}, $E$ is closed in $X_n$.

By Lemma~\ref{lem:pseudo-gradient}, we can choose a locally Lipschitz pseudogradient vector field $W_n$ such that
\[
\norm{W_n(u)}_n\le1,\qquad J_n'(u)W_n(u)\ge\tfrac12\mu_n(u)
\]
on the set $\mathcal Y_n$ of noncritical points. Choose a Lipschitz function $\chi:\R\to[0,1]$ equal to $1$ on $[a-\varepsilon,a+\varepsilon]$ and to $0$ on $\R\setminus[a-2\varepsilon,a+2\varepsilon]$. At noncritical points, define
\[
V_n(u):=-\chi(J_n(u))W_n(u),
\]
and set $V_n=0$ elsewhere in $X_n$. On $\mathcal Y_n$ this field is
locally Lipschitz since $J_n$ is $C^1$. All points of $E$ lie in
$\mathcal Y_n$ by the derivative bound. Since $E$ is closed in $X_n$, each $x\in X_n\setminus E$ has
a neighborhood disjoint from $E$ on which $V_n$ vanishes. This
applies in particular to each $x\in X_n\setminus U_n$.
Thus the extension by zero is locally Lipschitz on $X_n$ and satisfies
$\norm{V_n(u)}_n\le1$.

Since $J_n'(u)V_n(u)\le0$ by the pseudogradient inequality, Lemma \ref{lem:bounded-layer-flow} with $M=1$
yields a global flow $\Phi_{n,s}$ preserving $U_n$, with nonincreasing energy in forward time.
Take $T=\frac{4\varepsilon}{\lambda}$ and set $\eta_{n,t}=\Phi_{n,Tt}$.
Then $\eta_{n,0}=\Id$ and $\eta_{n,t}$ is a homeomorphism with inverse $\Phi_{n,-Tt}$.
Each point of $X_n\setminus E$ remains fixed because $V_n$ vanishes there. This proves (i), and (ii) follows from monotonicity of the energy.

Take any $u\in J_n^{a+\varepsilon}$. Until its trajectory reaches $J_n^{a-\varepsilon}$,
its energy lies in $(a-\varepsilon,a+\varepsilon]$, so $\chi=1$ and
\[
\frac{d}{ds}J_n(\Phi_{n,s}(u))\le-\frac{\lambda}{2}.
\]
If the trajectory does not reach this sublevel set during $[0,T]$, then integrating over this interval yields
\[
J_n(\Phi_{n,T}(u))\le J_n(u)-\frac{\lambda T}{2}
\le a+\varepsilon-2\varepsilon=a-\varepsilon,
\]
contrary to $J_n(\Phi_{n,T}(u))>a-\varepsilon$. The trajectory therefore reaches $J_n^{a-\varepsilon}$ by time $T$ and remains there because the energy is nonincreasing. This proves (iii).

If $J_n$ is even and $U_n=-U_n$, Lemma \ref{lem:odd-pseudo-gradient} provides a locally Lipschitz pseudogradient vector field $W_n$ such that
\[
W_n(-u)=-W_n(u).
\]
Since $u\mapsto\chi(J_n(u))$ is even, $V_n(-u)=-V_n(u)$. By uniqueness of solutions, $\Phi_{n,s}(-u)=-\Phi_{n,s}(u)$, and hence $\eta_{n,t}$ is odd.

More generally, let a compact group $\mathcal G$ act as in the statement. Differentiating $J_n(gu)=J_n(u)$, we obtain
\[
 J_n'(gu)\circ g=J_n'(u),\qquad \mu_n(gu)=\mu_n(u),
\]
where the second equality uses the isometry of the action. Thus $\mathcal Y_n$ is invariant. Choose $\widetilde W_n$ by Lemma~\ref{lem:pseudo-gradient}. Using normalized Haar measure, define
\[
 W_n(u)=\int_{\mathcal{G}}g^{-1}\widetilde W_n(gu)\,dg
 \qquad (u\in\mathcal Y_n).
\]
The integrand is continuous in $g$. To verify local Lipschitz continuity in $u$, cover the compact orbit $\mathcal G u$ by finitely many balls $B_i=B(x_i,r_i)$ such that $B(x_i,2r_i)\subset\mathcal Y_n$ and $\widetilde W_n$ is Lipschitz on $B(x_i,2r_i)$ with constant $L_i$. If $v,w\in B(u,\min_i r_i)$ and $gu\in B_i$, then $gv,gw\in B(x_i,2r_i)$. Since $g$ and $g^{-1}$ are isometries, it follows that
\[
 \norm{W_n(v)-W_n(w)}_n\le (\max_i L_i)\norm{v-w}_n.
\]
Moreover, $\norm{W_n(u)}_n\le1$ and
\[
 J_n'(u)[W_n(u)]
 =\int_{\mathcal G}J_n'(gu)[\widetilde W_n(gu)]\,dg
 \ge\tfrac12\mu_n(u).
\]
For $h\in\mathcal G$, use right invariance of Haar measure and set $k=gh$ to obtain
\[
 W_n(hu)=\int_{\mathcal G} hk^{-1}\widetilde W_n(ku)\,dk=hW_n(u).
\]
The cutoff is invariant, so the resulting vector field is equivariant. By uniqueness, its flow is equivariant as well.
\end{proof}

\begin{prop}\label{prop:topological-near-critical}
Fix an integer $k\ge1$ and suppose that
\[
b_{k,n}:=\inf\left\{\sup_AJ_n:\ A\in\mathcal{F}_n,\ I_n(A)\ge k\right\}\longrightarrow b_k\in\R,
\]
where $\inf\emptyset=+\infty$. Suppose that \textup{(I1)}--\textup{(I3)} of Definition~\ref{def:layer-index} hold.
Assume there exist $\varepsilon_{k,n}>0$ tending to zero such that the energy band
\[
E_{k,n}:=J_n^{-1}([b_{k,n}-2\varepsilon_{k,n},b_{k,n}+2\varepsilon_{k,n}])
\]
satisfies the following conditions.
\begin{enumerate}[label=(\roman*),leftmargin=2.5em]
\item $E_{k,n}\subset\Omega_{k,n}\subset C_n$, and the family of weights $Q$ satisfies the control conditions of Definition~\ref{def:weight} on $\{\Omega_{k,n}\}$.
\item There are constants $1\le M_{k,n}<+\infty$ such that $Q_n(u)\le M_{k,n}$ for $u\in E_{k,n}$.
\end{enumerate}
Whenever the derivative bound in Lemma~\ref{lem:ls-deformation} holds on $E_{k,n}$,
assume that the deformation can be chosen to preserve $\mathcal F_n$
and to be odd or equivariant when required by \textup{(I3)}.

Then for all sufficiently large $n$ there exists $u_{k,n}\in E_{k,n}$
with $\mu_n(u_{k,n})\le 1/(nM_{k,n})$. These points form a weighted
Palais--Smale sequence with loss at level $b_k$. If $(\PS)^Q_{b_k}$ holds, then $K_{b_k}^\infty$ is nonempty and compact, and all its points are limiting critical points. Under compatibility of functional values, their energy is $b_k$.
\end{prop}

\begin{proof}
For all sufficiently large $n$, the minimax value $b_{k,n}$ is finite. Set $\lambda_{k,n}=\frac{1}{nM_{k,n}}$. By the definition of the infimum, choose $\mathcal A_n\in\mathcal{F}_n$ satisfying
\[
I_n(\mathcal A_n)\ge k,\qquad\sup_{\mathcal A_n}J_n<b_{k,n}+\varepsilon_{k,n}.
\]
Since $E_{k,n}\subset C_n$, this band is closed in $X_n$ as in the proof
of Lemma~\ref{lem:ls-deformation}.
If $\mu_n>\lambda_{k,n}$ throughout $E_{k,n}$, apply that lemma with
$a=b_{k,n}$, $\varepsilon=\varepsilon_{k,n}$ and $\lambda=\lambda_{k,n}$.
The resulting homeomorphism $\eta_{n,1}$ preserves $U_n$ and $\mathcal F_n$ and has
the required symmetry. By \textup{(I3)},
$I_n(\eta_{n,1}(\mathcal A_n))=I_n(\mathcal A_n)\ge k$, so
\[
 b_{k,n}\le\sup_{\eta_{n,1}(\mathcal A_n)}J_n
 \le b_{k,n}-\varepsilon_{k,n},
\]
contrary to $\varepsilon_{k,n}>0$. Thus there exists $u_{k,n}\in E_{k,n}$ satisfying
\[
\abs{J_n(u_{k,n})-b_{k,n}}\le2\varepsilon_{k,n},\qquad
\mu_n(u_{k,n})\le\lambda_{k,n}.
\]
By Lemma \ref{lem:weight-controls-all},
\[
\Theta_n(u_{k,n})\le3M_{k,n}\lambda_{k,n}=\frac{3}{n}\longrightarrow0.
\]
Since $\abs{J_n(u_{k,n})-b_k}\le2\varepsilon_{k,n}+\abs{b_{k,n}-b_k}\to0$, the selected points form a weighted Palais--Smale sequence at $b_k$. Under $(\PS)^Q_{b_k}$ the assertions about $K_{b_k}^\infty$ follow from Theorem \ref{thm:weighted-PS-compactness}.

Once the band and $M_{k,n}$ have been fixed, we need only choose
$\lambda_{k,n}>0$ so that $M_{k,n}\lambda_{k,n}\to0$. No uniform bound on
$M_{k,n}\varepsilon_{k,n}$ is required for this selection.
\end{proof}

\begin{lem}\label{lem:ps-neighborhood-localization}
Assume the covering condition in Definition~\ref{def:PSQ}\textup{(i)}.
Let $a_n\to c$, $\varepsilon_n>0$ and $\varepsilon_n\to0$. Assume that $E_n=E_n(a_n,\varepsilon_n)
\subset\Omega_n\subset C_n$, that the weights satisfy
Definition~\ref{def:weight} on $\{\Omega_n\}$ and that
$Q_n\le M_n<\infty$ on $E_n$, with $M_n\ge1$.
For every open set $\mathcal O\subset Z$ containing $K_c^\infty$
there is a $\lambda>0$ such that, for all sufficiently large $n$,
\[
 u\in E_n,\quad j_nu\notin\mathcal O
 \quad\Longrightarrow\quad
 \lambda<\Theta_n(u)\le 3M_n\mu_n(u).
\]
\end{lem}

\begin{proof}
Choose $\delta,\lambda>0$ and $N$ for $\mathcal O$ by
Theorem~\ref{thm:weighted-PS-compactness}\textup{(iii)}.
For all sufficiently large $n\ge N$ and $u\in E_n$,
\[
 |J_n(u)-c|\le 2\varepsilon_n+|a_n-c|\le\delta .
\]
Since $u\in C_n$, the condition $j_nu\notin\mathcal O$ implies
$\Theta_n(u)>\lambda$. On $E_n\subset\Omega_n$,
Lemma~\ref{lem:weight-controls-all} yields
$\Theta_n(u)\le3Q_n(u)\mu_n(u)\le3M_n\mu_n(u)$.
\end{proof}

\begin{lem}\label{lem:localized-topological-deformation}
Suppose that $K=K_c^\infty\ne\emptyset$ and that level $c$ satisfies $(\PS)^Q_c$. Let $a_n\to c$ and $\varepsilon_n>0$, and set
\[
E_n:=J_n^{-1}([a_n-2\varepsilon_n,a_n+2\varepsilon_n]).
\]
Assume that $E_n\subset\Omega_n\subset C_n$, that the family of weights $Q$ satisfies the control conditions of Definition \ref{def:weight} on $\{\Omega_n\}$, and that there exist $1\le M_n<+\infty$ satisfying
\begin{equation}\label{eq:topological-band-control}
Q_n(u)\le M_n\quad(u\in E_n),\qquad
M_n\varepsilon_n\to0.
\end{equation}
Then for each $\rho>0$ and all sufficiently large $n$, there exists a deformation $\eta_{n,t}:X_n\to X_n$ by homeomorphisms preserving $U_n$. It starts at $\eta_{n,0}=\Id$, has nonincreasing energy, and satisfies
\begin{equation}\label{eq:localized-topological-deformation}
\eta_{n,1}\left(J_n^{a_n+\varepsilon_n}\cap
\{u:\dist_Z(j_nu,K)\ge2\rho\}\right)
\subset J_n^{a_n-\varepsilon_n}.
\end{equation}
The deformation is the identity on $X_n\setminus E_n$, and its displacement in the common ambient space tends uniformly to zero.
If $U_n=-U_n$, $J_n(-u)=J_n(u)$, and $K=-K$, the deformation can be chosen odd.
If a compact group $\mathcal G$ acts continuously, linearly, and isometrically on each $X_n$ and on $Z$,
both $U_n$ and $K$ are invariant, and for every $g\in\mathcal G$,
\[
 J_n(gu)=J_n(u)\quad(u\in U_n),\qquad
 j_n(gu)=g\,j_nu\quad(u\in X_n),
\]
then the deformation can be chosen $\mathcal G$-equivariant.
\end{lem}

\begin{proof}
By Theorem~\ref{thm:weighted-PS-compactness}\textup{(ii)}, $K$ is
compact. Put $q_n(u)=\dist_Z(j_nu,K)$. Since
$0<\varepsilon_n\le M_n\varepsilon_n\to0$ by
\eqref{eq:topological-band-control}, we may apply
Lemma~\ref{lem:ps-neighborhood-localization} with
$\mathcal O=\{z\in Z:\dist_Z(z,K)<\rho/2\}$.
Thus there is a $\lambda>0$ such that, for all sufficiently large $n$,
\begin{equation}\label{eq:localized-gradient-lower-bound}
\mu_n(u)>\frac{\lambda}{3M_n},\qquad u\in E_n,\quad q_n(u)\ge\frac{\rho}{2}.
\end{equation}

As in Lemma \ref{lem:ls-deformation}, take a pseudogradient $W_n$ and a Lipschitz cutoff $\chi_n:\R\to[0,1]$ equal to $1$ on $[-\varepsilon_n,\varepsilon_n]$ and to $0$ outside $[-2\varepsilon_n,2\varepsilon_n]$. To keep points near $K$ fixed, choose a Lipschitz function $\xi:[0,+\infty)\to[0,1]$ equal to $0$ on $[0,\frac{\rho}{2}]$ and to $1$ on $[\rho,+\infty)$. Define
\[
V_n(u)=-\chi_n(J_n(u)-a_n)\xi(q_n(u))W_n(u)
\]
at noncritical points, and set it equal to $0$ at the remaining points and on $X_n\setminus U_n$. If
\[
\chi_n(J_n(u)-a_n)\xi(q_n(u))\ne0,
\]
then $u\in E_n$ and $q_n(u)>\frac{\rho}{2}$. By \eqref{eq:localized-gradient-lower-bound},
\[
\mu_n(u)>\frac{\lambda}{3M_n}>0,
\]
so $J_n'(u)\ne0$ and $u$ is noncritical.
Since $j_n$ is linear and bounded, $\abs{q_n(u)-q_n(v)}\le C_Z\norm{u-v}_n$. Thus $V_n$ is locally Lipschitz on $\mathcal Y_n$. At a critical point in $E_n$, \eqref{eq:localized-gradient-lower-bound} implies $q_n(u)<\rho/2$, so the distance cutoff vanishes in a neighborhood of that point. Since $E_n\subset C_n$, the band is closed in $X_n$ as in the proof of
Lemma~\ref{lem:ls-deformation}.
At every point of $X_n\setminus E_n$, including those outside $U_n$, the extended
field therefore vanishes on a neighborhood. Hence $V_n$ is locally Lipschitz
on $X_n$ and has norm at most $1$. By Lemma~\ref{lem:bounded-layer-flow},
its flow $\Phi_{n,s}$ exists for all $s\in\R$, preserves $U_n$ and fixes
$X_n\setminus E_n$ pointwise. The energy is nonincreasing in forward time.

Set
\[
T_n^*=\frac{12M_n\varepsilon_n}{\lambda},\qquad \eta_{n,t}=\Phi_{n,T_n^*t}.
\]
By the uniform estimate for the embeddings into the common ambient space, for $0\le s\le T_n^*$,
\[
\norm{j_n\Phi_{n,s}(u)-j_nu}_Z\le C_Zs\le C_ZT_n^*\longrightarrow0.
\]
Take $n$ sufficiently large that $C_ZT_n^*<\frac{\rho}{2}$. If $q_n(u)\ge2\rho$, then $q_n(\Phi_{n,s}(u))>\frac{3\rho}{2}$ throughout the trajectory, so the distance cutoff equals $1$. If the initial energy is at most $a_n+\varepsilon_n$ and has not fallen to $a_n-\varepsilon_n$ by the final time, the energy cutoff also equals $1$ throughout the time interval. In this case,
\[
\frac{d}{ds}J_n(\Phi_{n,s}(u))
\le-\tfrac12\mu_n(\Phi_{n,s}(u))
\le-\frac{\lambda}{6M_n}.
\]
The energy drop is at least $\frac{\lambda T_n^*}{6M_n}=2\varepsilon_n$, contradicting the assumption that the trajectory has not reached the lower sublevel. This proves \eqref{eq:localized-topological-deformation}. In the symmetric and equivariant cases, $q_n$ is invariant, so the deformation retains the symmetry of the pseudogradient chosen in Lemma \ref{lem:ls-deformation}. For quantitative deformations controlling displacement and energy decrease, see \cite{Corvellec1999}.
\end{proof}

\begin{lem}\label{lem:topological-multiplicity-contradiction}
Suppose that \textup{(I1)}--\textup{(I3)} of Definition~\ref{def:layer-index} hold.
Whenever the hypotheses of Lemma~\ref{lem:ls-deformation} or
Lemma~\ref{lem:localized-topological-deformation} hold on the band $E_n$
specified below, suppose that the corresponding deformation can be chosen
to preserve $\mathcal F_n$ and to be odd or equivariant when required by
\textup{(I3)}. Let
\[
b_{\ell,n}:=\inf\{\sup_AJ_n:\ A\in\mathcal{F}_n,\ I_n(A)\ge\ell\},
\]
and suppose that $b_{\ell,n}\to c\in\R$ for $\ell=k,k+r$, where $k\ge1$ and $r\ge0$ are integers. Set
\[
g_n:=b_{k+r,n}-b_{k,n}\ge0,\qquad
a_n:=\tfrac12(b_{k,n}+b_{k+r,n}).
\]
Assume that there exist $\varepsilon_n>0$ satisfying
\begin{equation}\label{eq:topological-level-gap}
g_n\le\varepsilon_n,
\end{equation}
and that level $c$ satisfies $(\PS)^Q_c$. Define the band centered at $a_n$ by $E_n=J_n^{-1}([a_n-2\varepsilon_n,a_n+2\varepsilon_n])$. Assume that $E_n\subset\Omega_n\subset C_n$, that the family of weights $Q$ satisfies the control conditions of Definition \ref{def:weight} on $\{\Omega_n\}$, and that \eqref{eq:topological-band-control} holds for some $1\le M_n<+\infty$.
Then $K:=K_c^\infty$ is nonempty, and for all sufficiently large $n$ the class
\[
 \mathcal N_n:=\left\{A\in\mathcal F_n:
 I_n(A)\ge k+r,\quad \sup_A J_n<b_{k+r,n}+\tfrac14\varepsilon_n\right\}
\]
is nonempty.

Put $q_n(u)=\dist_Z(j_nu,K)$. For each $\rho>0$ there is an integer
$n_\rho$ such that the following assertion holds for every $n\ge n_\rho$.
If $A\in\mathcal N_n$ and both sets
\[
 A^-:=A\cap\{q_n\le2\rho\},\qquad A^+:=A\cap\{q_n\ge2\rho\}
\]
belong to $\mathcal F_n$, then
\begin{equation}\label{eq:low-index-pullback-neighborhood}
 I_n(A^+)\le k-1,\qquad I_n(A^-)\ge r+1 .
\end{equation}
\end{lem}

\begin{proof}
Since $b_{k+r,n}\to c\in\R$, this minimax value is finite for all large $n$.
Hence $\mathcal N_n\ne\varnothing$ by the definition of the infimum.

By \eqref{eq:topological-band-control}, $\varepsilon_n\to0$.
We first prove that $K\ne\varnothing$ using only the deformation of
Lemma~\ref{lem:ls-deformation}. Take $A\in\mathcal N_n$. Since
$g_n\le\varepsilon_n$,
\[
 \sup_A J_n<b_{k+r,n}+\tfrac14\varepsilon_n
 \le a_n+\tfrac34\varepsilon_n .
\]
If $\mu_n>\frac{1}{nM_n}$ throughout $E_n$, the lemma and \textup{(I3)}
yield an admissible image of $A$ of index at least $k+r$ contained
in $J_n^{a_n-\varepsilon_n}$. This contradicts $b_{k+r,n}\ge a_n$.
Thus there exists $u_n\in E_n$ with $\mu_n(u_n)\le\frac{1}{nM_n}$.
By Lemma~\ref{lem:weight-controls-all},
$\Theta_n(u_n)\le\frac{3}{n}$, and $J_n(u_n)\to c$ since $a_n\to c$.
Theorem~\ref{thm:weighted-PS-compactness} now yields $K\ne\varnothing$.

Fix $\rho>0$. For every sufficiently large $n$,
Lemma~\ref{lem:localized-topological-deformation} provides a
deformation $\eta_{n,t}$ satisfying
\eqref{eq:localized-topological-deformation}. The choice of $n_\rho$
depends on $\rho$ and the prescribed bands and is independent of $A$.
Take $n\ge n_\rho$ and $A\in\mathcal N_n$ with $A^-,A^+\in\mathcal F_n$.
The estimate for $\sup_A J_n$ above places $A$ in
$J_n^{a_n+\varepsilon_n}$. Thus
\[
 \eta_{n,1}(A^+)\subset J_n^{a_n-\varepsilon_n},\qquad
 a_n-\varepsilon_n<b_{k,n}=a_n-\tfrac12 g_n ,
\]
where the strict inequality follows from \eqref{eq:topological-level-gap}.
If $I_n(A^+)\ge k$, then $\eta_{n,1}(A^+)$ is admissible and has
index at least $k$ by \textup{(I3)}. The definition of $b_{k,n}$
would imply
\[
 b_{k,n}\le\sup_{\eta_{n,1}(A^+)}J_n\le a_n-\varepsilon_n<b_{k,n}.
\]
Hence $I_n(A^+)\le k-1$. This includes the case
$A^+=\varnothing$, since $I_n(\varnothing)=0$.
Since $A=A^-\cup A^+$, subadditivity yields
\[
 k+r\le I_n(A)\le I_n(A^-)+I_n(A^+)\le I_n(A^-)+k-1 .
\]
It follows that $I_n(A^-)\ge r+1$.
\end{proof}

\begin{prop}\label{prop:fixed-band-level-gap}
Suppose that the minimax values
$b_{k,n}$ and $b_{k+r,n}$ defined in Lemma \ref{lem:topological-multiplicity-contradiction} both converge to $c\in\mathbb R$, and set
\[
 g_n:=b_{k+r,n}-b_{k,n}\ge0,\qquad
 a_n:=\frac12(b_{k,n}+b_{k+r,n}).
\]
Assume that there is a fixed $b>0$ such that
\[
\widehat E_n:=J_n^{-1}([c-b,c+b])\subset\widehat\Omega_n\subset C_n,
\]
that the family of weights $Q$ satisfies the control conditions of Definition \ref{def:weight} on $\{\widehat\Omega_n\}$, and that
\[
Q_n(u)\le\widehat M_n<+\infty\quad(u\in\widehat E_n),\qquad
\widehat M_n\ge1.
\]
If
\[
\widehat M_ng_n\longrightarrow0,
\]
then the $\varepsilon_n$ required in Lemma \ref{lem:topological-multiplicity-contradiction} can be chosen. Specifically, for sufficiently large $n$, one may take
\[
\varepsilon_n=\sqrt{\frac{g_n}{\widehat M_n}}+\frac{1}{n\widehat M_n}.
\]
\end{prop}

\begin{proof}
We have $\widehat M_n\varepsilon_n=\sqrt{\widehat M_ng_n}+\frac{1}{n}\to0$, hence $\varepsilon_n\to0$. When $g_n>0$,
\[
\frac{g_n}{\varepsilon_n}\le\sqrt{\widehat M_ng_n}\to0.
\]
For $g_n=0$ the inequality $g_n\le\varepsilon_n$ is automatic, so it holds for all sufficiently large $n$. As $a_n\to c$ and $\varepsilon_n\to0$, we also have $E_n\subset\widehat E_n$ eventually. Thus \eqref{eq:topological-band-control} and \eqref{eq:topological-level-gap} hold with $\Omega_n=\widehat\Omega_n$ and $M_n=\widehat M_n$.
\end{proof}

\subsection{Nested L--S category}

\begin{defn}\label{def:layer-cat}
Let $A\subset U_n$. Define
\[
\cat_n(A):=\cat_{U_n}(A),
\]
as the smallest number of open sets needed to cover $A$, where openness is relative to $U_n$ and the inclusion of each open set is homotopic in $U_n$ to a constant map. Set $\cat_n(\emptyset)=0$, and take $+\infty$ if no finite cover exists. Below, admissible closed sets are always relatively closed in $U_n$.
\end{defn}

\begin{rem}
Since the Banach space $X_n$ is contractible, $\cat_{X_n}(A)=1$ for every nonempty subset $A\subset X_n$. Ordinary L--S multiplicity therefore depends on the topology of the domain $U_n$. If $U_n$ is contractible in itself, only the first minimax level can be finite. In the presence of symmetries we can instead use the genus or equivariant index defined below.
\end{rem}

\begin{defn}\label{def:ls-levels}
For $k\ge1$ define the L--S minimax values at level $n$ by
\[
c_{k,n}:=\inf\{a\in\R:\ \cat_n(J_n^a)\ge k\}.
\]
If $c_{k,n}\to c_k\in\R$, we call $c_k$ the $k$th nested L--S minimax level. Equivalently,
\[
c_{k,n}=\inf\{\sup_AJ_n:\ A\subset U_n\text{ relatively closed},\ \cat_n(A)\ge k\}.
\]
Indeed, if an admissible $A$ has $\cat_n(A)\ge k$ and $a=\sup_A J_n<+\infty$, then $A\subset J_n^a$, so $\cat_n(J_n^a)\ge k$. Conversely, each $J_n^a$ is relatively closed in $U_n$ and $\sup_{J_n^a}J_n\le a$. Taking the two infima proves the equality.
\end{defn}

\Needspace{7\baselineskip}
\begin{thm}\label{thm:ls-critical}%
\resultmark{Category minimax levels}%
Suppose that $c_{k,n}\to c_k\in\R$. If the energy-band conditions of Proposition \ref{prop:topological-near-critical} hold with $b_{k,n}=c_{k,n}$ and level $c_k$ satisfies $(\PS)^Q_{c_k}$, then $K_{c_k}^\infty\ne\emptyset$ and there exist points $u_{k,n}\in E_{k,n}$ for all sufficiently large $n$, a subsequence $n_j\to\infty$, and $u_k\in U_\infty$ such that
\[
j_{n_j}u_{k,n_j}\to u_k\quad\text{in }Z,\qquad
\dJinf(u_k)[\phi]=0\quad(\phi\in\Xalg).
\]
If compatibility of functional values holds, then $J_\infty(u_k)=c_k$.
\end{thm}

\begin{proof}
Restricting an open cover proves monotonicity under inclusion, and combining two covers proves subadditivity. A homeomorphism $\eta$ of $U_n$ preserves relative closedness. If $H$ contracts an open subset $V$ in $U_n$, then $(t,u)\mapsto\eta(H(t,\eta^{-1}(u)))$ contracts $\eta(V)$ in $U_n$. Applying the same argument to $\eta^{-1}$ proves invariance of the L--S category.

The deformations of Lemma \ref{lem:ls-deformation} restrict to homeomorphisms of $U_n$. We can therefore choose the points $u_{k,n}$ by Proposition \ref{prop:topological-near-critical}. The subsequence and the criticality of its limit follow from Theorem \ref{thm:weighted-PS-compactness}, as does the energy identity when the functional values are compatible.
\end{proof}

\begin{assum}\label{ass:ls-homotopy}
There exists an open set $M\subset Z$ in the common ambient space such that $j_n(U_n)\subset M$. For every sufficiently large $n$, there exists a continuous map $R_n:M\to U_n$ such that
\[
R_n\circ j_n|_{U_n}\simeq\Id_{U_n}
\quad\text{in }U_n.
\]
The set $K_c^\infty$ is contained in $M$.
\end{assum}

\begin{lem}\label{lem:ls-category-pullback}
Under Assumption \ref{ass:ls-homotopy}, for any $\mathcal O\subset M$ and every sufficiently large $n$ for which $R_n$ exists,
\[
\cat_{U_n}(j_n^{-1}(\mathcal O)\cap U_n)\le\cat_M(\mathcal O).
\]
\end{lem}

\begin{proof}
Fix $n$ satisfying the assumption. If $\mathcal O=\emptyset$ or $\cat_M(\mathcal O)=+\infty$, the conclusion is immediate. Henceforth assume that $m:=\cat_M(\mathcal O)$ is a positive integer.
By the definition of category, there are open sets $V_1,\ldots,V_m$ in $M$ covering $\mathcal O$ and, for each $i$, a continuous homotopy
\[
H_i:[0,1]\times V_i\to M,\qquad
H_i(0,z)=z,\qquad H_i(1,z)=p_i\in M.
\]
Set $A_i:=j_n^{-1}(V_i)\cap U_n$. By continuity of $j_n$, each $A_i$ is open in $U_n$, and these sets cover $j_n^{-1}(\mathcal O)\cap U_n$.
Define
\[
F_i:[0,1]\times A_i\to U_n,\qquad
F_i(t,u):=R_n\bigl(H_i(t,j_nu)\bigr).
\]
Since $j_nu\in V_i$, $H_i(t,j_nu)\in M$, and $R_n:M\to U_n$ is continuous, $F_i$ is a continuous homotopy with values in $U_n$, satisfying
\[
F_i(0,u)=R_n(j_nu),\qquad F_i(1,u)=R_n(p_i).
\]
Restricting the homotopy in Assumption \ref{ass:ls-homotopy} to $A_i$ shows that the inclusion $A_i\hookrightarrow U_n$ is homotopic in $U_n$ to $R_n\circ j_n|_{A_i}$.
The homotopy $F_i$ then contracts this map to $u\mapsto R_n(p_i)$ in $U_n$. By transitivity, the inclusion is homotopic to that constant map.
Thus the $m$ open sets above satisfy the covering and homotopy conditions in Definition \ref{def:layer-cat}, so
\[
\cat_{U_n}(j_n^{-1}(\mathcal O)\cap U_n)\le m=\cat_M(\mathcal O).
\]
\end{proof}

\Needspace{7\baselineskip}
\begin{thm}\label{thm:ls-multiplicity}%
\resultmark{Coincident minimax levels}%
Let $k\ge1$ and $r\ge0$ be integers, and suppose $c_{k,n},c_{k+r,n}\to c\in\R$. Assume that level $c$ satisfies $(\PS)^Q_c$ and that Assumption \ref{ass:ls-homotopy} holds. Set
\[
a_n=\tfrac12(c_{k,n}+c_{k+r,n}),\qquad g_n=c_{k+r,n}-c_{k,n}
\]
and suppose that for some $\varepsilon_n>0$ we have
\[
 g_n\le\varepsilon_n,\qquad E_n=E_n(a_n,\varepsilon_n)\subset\Omega_n\subset C_n.
\]
Assume that $Q$ satisfies the control conditions of Definition~\ref{def:weight}
on $\{\Omega_n\}$ and that \eqref{eq:topological-band-control} holds for
some $1\le M_n<+\infty$. Then
\[
\cat_M(K_c^\infty)\ge r+1.
\]
In particular, $K_c^\infty$ contains at least $r+1$ distinct limiting critical points. Under compatibility of functional values, all these points have energy $c$. If $M$ is connected and $r\ge1$, then $K_c^\infty$ contains infinitely many distinct limiting critical points.
\end{thm}

\begin{proof}
By the proof of Theorem~\ref{thm:ls-critical}, the category satisfies
\textup{(I1)}--\textup{(I3)} on the class of relatively closed subsets
of $U_n$. The homeomorphisms of Lemmas~\ref{lem:ls-deformation}
and~\ref{lem:localized-topological-deformation} preserve this class.
Lemma~\ref{lem:topological-multiplicity-contradiction} yields
$K=K_c^\infty\ne\varnothing$. Since $u\mapsto\dist_Z(j_nu,K)$ is continuous,
both intersections in that lemma are relatively closed in $U_n$ for every
admissible set. By Theorem \ref{thm:weighted-PS-compactness}, $K$ is compact and consists of limiting critical points, all of energy $c$ under compatibility of functional values.

For $r=0$ the claim follows from $\cat_M(K)\ge1$. Suppose now that $r\ge1$ and $\cat_M(K)\le r$. By the definition of category, there is an open neighborhood $\mathcal O$ of $K$ in $M$ with $\cat_M(\mathcal O)\le r$. Since $M$ is open in $Z$ and $K$ is compact, one can choose $\rho>0$ such that
\[
\{z\in Z:\dist_Z(z,K)\le2\rho\}\subset\mathcal O.
\]
For sufficiently large $n$, take $A\in\mathcal N_n$ as in
Lemma~\ref{lem:topological-multiplicity-contradiction} and put
$B=A\cap\{u:\dist_Z(j_nu,K)\le2\rho\}$. By
\eqref{eq:low-index-pullback-neighborhood}, $\cat_n(B)\ge r+1$.
On the other hand, $B\subset j_n^{-1}(\mathcal O)\cap U_n$.
Monotonicity and Lemma~\ref{lem:ls-category-pullback} imply
\[
 \cat_n(B)\le \cat_{U_n}(j_n^{-1}(\mathcal O)\cap U_n)
 \le\cat_M(\mathcal O)\le r .
\]
This contradiction proves $\cat_M(K)\ge r+1$.

A set of $m$ points can be covered by $m$ small balls contractible in $M$, so its L--S category is at most $m$. Hence $K$ contains at least $r+1$ points.
If $M$ is connected, then $M$ is path connected because it is open in a Banach space. Every finite nonempty set can be covered by pairwise disjoint small convex balls. Contract each ball to its center and then along a path in $M$ to a common base point. Thus the union of these balls is contractible in $M$. Consequently, the category $\cat_M$ of every finite nonempty set equals $1$, contradicting $\cat_M(K_c^\infty)\ge2$ when $r\ge1$.
\end{proof}

\subsection{Even functionals and a nested version of Krasnosel'skii genus}

In this subsection, assume that $U_n,C_n$ and the control regions are symmetric
about the origin, that $J_n,Q_n,\sigma_n$ are even, and that $G_n(-u)=G_n(u)$ on $C_n$.
Since $J_n'(-u)=-J_n'(u)$, we have $\mu_n(-u)=\mu_n(u)$,
$\nu_n(-u)=\nu_n(u)$ and $\Theta_n(-u)=\Theta_n(u)$.
Negating the terms of a weighted Palais--Smale sequence thus preserves
the two limits in Definition~\ref{def:weighted-PS}. By linearity of $j_n$,
$K_c^\infty=-K_c^\infty$ for every $c\in\R$.

\begin{defn}\label{def:genus}
Let $A\subset X_n\setminus\{0\}$ be a symmetric set closed in $X_n$. Define $\gamma_n(A)$ as the smallest integer $m$ for which there exists a continuous odd map
\[
A\longrightarrow\R^m\setminus\{0\}
\]
and set it equal to $+\infty$ if no such $m$ exists. Set $\gamma_n(\emptyset)=0$. The genus $\gamma_Z$ in the common ambient space $Z$ is defined in the same way. The same definition by maps is used for symmetric open neighborhoods avoiding the origin.
\end{defn}

\begin{lem}\label{lem:odd-pseudo-gradient}
If $J_n$ is even and $U_n=-U_n$, there exists a locally Lipschitz odd map $W_n$ on the set $\mathcal Y_n$ of noncritical points such that
\[
\norm{W_n(u)}_n\le1,\qquad J_n'(u)W_n(u)\ge\tfrac12\mu_n(u).
\]
\end{lem}

\begin{proof}
Choose $\widetilde W_n$ by Lemma~\ref{lem:pseudo-gradient} and set
\[
W_n(u)=\tfrac12(\widetilde W_n(u)-\widetilde W_n(-u)).
\]
This field is locally Lipschitz and odd. The norm bound follows from the triangle inequality, while $J_n'(-u)=-J_n'(u)$ ensures that the two terms being averaged have the same lower bound on the directional derivative.
\end{proof}

\begin{lem}\label{lem:genus-neighborhood}
Genus is monotone under inclusion and under continuous odd maps, invariant under odd homeomorphisms, and subadditive for closed symmetric covers. If $A$ is symmetric, closed in the ambient Banach space, does not contain the origin, and $\gamma(A)<+\infty$, it has a symmetric open neighborhood $\mathcal O$ avoiding the origin with $\gamma(\mathcal O)=\gamma(A)$. In particular, if $K\subset Z\setminus\{0\}$ is compact and symmetric and $\gamma_Z(K)\le r$, there exists $\rho>0$ such that
\[
\gamma_n(B)\le r
\]
for every closed symmetric set $B$ satisfying $\dist_Z(j_nu,K)\le2\rho$ for all $u\in B$.
\end{lem}

\begin{proof}
Composition of odd maps proves monotonicity. Invariance under odd homeomorphisms follows by applying monotonicity to the map and its inverse. For $A=\emptyset$ take the empty neighborhood. If $A$ is nonempty and $m=\gamma(A)<+\infty$, normalize a defining odd map to obtain $f:A\to S^{m-1}$. Extend each coordinate to the ambient Banach space by the Tietze extension theorem. If $\widetilde f$ denotes this extension, then
\[
 F(u)=\tfrac12\bigl(\widetilde f(u)-\widetilde f(-u)\bigr)
\]
is continuous and odd, and $F|_A=f$. Thus $\mathcal O=\{F\ne0\}$ is a symmetric open neighborhood avoiding the origin, with $\gamma(\mathcal O)\le m$. The reverse inequality follows from $A\subset\mathcal O$.

To prove subadditivity, it suffices to consider two nonempty closed symmetric sets $A_1,A_2$ of finite genera $m_1,m_2$. For each $i$, construct as above a continuous odd map $F_i$ from the ambient space to $\R^{m_i}$ that is nonzero on $A_i$. Thus
\[
 u\longmapsto(F_1(u),F_2(u))\qquad (u\in A_1\cup A_2)
\]
is a continuous odd map into $\R^{m_1+m_2}\setminus\{0\}$, proving subadditivity.

If $K=\emptyset$, the distance condition forces $B=\emptyset$,
with the convention $\dist_Z(z,\emptyset)=+\infty$.
For nonempty compact $K$ of genus at most $r$, take $A=K$ in the construction of $F$. By compactness we can choose $\rho>0$ so that $F$ is nonzero on the closed $2\rho$-neighborhood of $K$. Then $F\circ j_n$ restricts to a continuous odd map on $B$ that never vanishes, so $\gamma_n(B)\le r$.
\end{proof}

\begin{defn}\label{def:genus-levels}
For $k\ge1$ set
\[
\mathcal A_{k,n}:=\{A\subset U_n\setminus\{0\}:\ A\text{ is closed in }X_n,\ A=-A,\ \gamma_n(A)\ge k\},
\]
and define
\[
d_{k,n}:=\inf_{A\in\mathcal A_{k,n}}\sup_AJ_n.
\]
If $d_{k,n}\to d_k\in\R$, we call $d_k$ the $k$th nested genus minimax level.
\end{defn}

\Needspace{7\baselineskip}
\begin{thm}\label{thm:genus-critical}%
\resultmark{Multiplicity by genus}%
Under the symmetry conditions of this subsection, let $k\ge1$ be an integer and let $d_{k,n}$ be given by Definition \ref{def:genus-levels}. Then the following conclusions hold.
\begin{enumerate}[label=(\roman*),leftmargin=2.5em]
\item If $d_{k,n}\to d_k\in\R$, level $d_k$ satisfies $(\PS)^Q_{d_k}$, and the energy-band conditions of Proposition \ref{prop:topological-near-critical} hold with $b_{k,n}=d_{k,n}$, then the weighted limiting critical set $K_{d_k}^\infty$ is nonempty, compact, and symmetric, and every $u\in K_{d_k}^\infty$ satisfies
\[
\dJinf(u)[\phi]=0,\qquad \phi\in\Xalg.
\]
\item Let $r\ge0$ be an integer, and suppose that $d_{k,n},d_{k+r,n}\to d\in\R$. Set
\[
a_n:=\tfrac12(d_{k,n}+d_{k+r,n}),\qquad
g_n:=d_{k+r,n}-d_{k,n}\ge0.
\]
Assume that level $d$ satisfies $(\PS)^Q_d$ and that $0\notin K_d^\infty$.
Suppose that for some $\varepsilon_n>0$ and symmetric regions $\Omega_n$ we have
\[
 g_n\le\varepsilon_n,\qquad E_n=E_n(a_n,\varepsilon_n)\subset\Omega_n\subset C_n.
\]
Assume that $Q$ satisfies the control conditions of Definition~\ref{def:weight}
on $\{\Omega_n\}$ and that \eqref{eq:topological-band-control} holds for
some $1\le M_n<+\infty$.
Then $K_d^\infty$ is a nonempty compact symmetric set avoiding the origin, and
\[
\gamma_Z(K_d^\infty)\ge r+1.
\]
When $r=0$, $K_d^\infty$ contains at least one pair of nonzero limiting critical points. When $r\ge1$, $K_d^\infty$ contains infinitely many distinct pairs $\{u,-u\}$ of nonzero limiting critical points.
\end{enumerate}
If compatibility of functional values also holds, then $J_\infty(u)=d_k$ for every $u\in K_{d_k}^\infty$ in (i), and $J_\infty(u)=d$ for every $u\in K_d^\infty$ in (ii).
Under compatibility of functional values, $0\in D_{\mathrm{val}}$ and $d\ne J_\infty(0)$ are sufficient for $0\notin K_d^\infty$ in (ii).
\end{thm}

\begin{proof}
In Proposition \ref{prop:topological-near-critical} and Lemma \ref{lem:topological-multiplicity-contradiction}, take
\[
\mathcal F_n:=\{A\subset U_n\setminus\{0\}:\ A\text{ is closed in }X_n,\ A=-A\},
\qquad I_n(A):=\gamma_n(A).
\]
By Lemma \ref{lem:genus-neighborhood}, $I_n$ is monotone under inclusion and subadditive.
If $\eta:X_n\to X_n$ is an odd homeomorphism preserving $U_n$, then $\eta(0)=0$, and $\eta$ preserves closedness in $X_n$ and symmetry. By injectivity, images of nonzero points remain nonzero, so $\eta(A)\in\mathcal F_n$ for every $A\in\mathcal F_n$.
By monotonicity of genus under the continuous odd maps $\eta$ and $\eta^{-1}$,
\[
\gamma_n(\eta(A))=\gamma_n(A).
\]
This verifies \textup{(I3)} for the genus.

(i) Whenever the derivative bound of Lemma~\ref{lem:ls-deformation}
holds, the deformation can be chosen odd. In
Proposition~\ref{prop:topological-near-critical}, set $b_{k,n}=d_{k,n}$ to obtain a weighted Palais--Smale sequence with loss at level $d_k$.
By Theorem \ref{thm:weighted-PS-compactness}, a subsequence converges strongly in $Z$ to a point of $K_{d_k}^\infty$. This set is compact and consists of limiting critical points.
Its symmetry follows from the observation at the start of this subsection.

(ii) By \eqref{eq:topological-band-control} and $M_n\ge1$ we have $\varepsilon_n\to0$.
Take $\varepsilon_{k,n}=\frac{\varepsilon_n}{2}$ in \textup{(i)}. Since
\[
\abs{a_n-d_{k,n}}=\frac{g_n}{2}\le\frac{\varepsilon_n}{2},
\]
the corresponding energy band is contained in $E_n$, and the remaining conditions are part of the hypotheses in (ii). Therefore (i) shows that $K:=K_d^\infty$ is nonempty, compact, and symmetric about the origin.

Set $q_n(u):=\dist_Z(j_nu,K)$. Since $j_n$ is linear and continuous and $K=-K$, $q_n$ is continuous and satisfies $q_n(-u)=q_n(u)$.
Thus, for every $A\in\mathcal F_n$ and $\rho>0$, the two sets
\[
A\cap\{q_n\le2\rho\},\qquad A\cap\{q_n\ge2\rho\}
\]
are closed in $X_n$, symmetric about the origin, and avoid the origin, so both belong to $\mathcal F_n$. Since $K=-K$, the deformation in Lemma~\ref{lem:localized-topological-deformation}
can also be chosen odd. This verifies the remaining hypotheses of
Lemma~\ref{lem:topological-multiplicity-contradiction}.

Since $0\notin K$ and $K\ne\emptyset$, we have $\gamma_Z(K)\ge1$. This proves the bound when $r=0$.
Let $r\ge1$ and suppose that $\gamma_Z(K)\le r$. By Lemma \ref{lem:genus-neighborhood}, there exists $\rho>0$ such that, for all sufficiently large $n$ and every $B\in\mathcal F_n$,
\[
\dist_Z(j_nu,K)\le2\rho\quad(u\in B)
\quad\Longrightarrow\quad \gamma_n(B)\le r.
\]
For sufficiently large $n$, take $A\in\mathcal N_n$ in
Lemma~\ref{lem:topological-multiplicity-contradiction} with
$b_{\ell,n}=d_{\ell,n}$. The set $B=A\cap\{q_n\le2\rho\}$
satisfies the distance bound above, whereas
\eqref{eq:low-index-pullback-neighborhood} yields $\gamma_n(B)\ge r+1$.
Hence $\gamma_Z(K)\ge r+1$.

Since $K$ is nonempty, symmetric about the origin, and avoids the origin, it contains at least one pair of nonzero limiting critical points.
If $r\ge1$ and $K$ contained only finitely many distinct pairs, we could write
\[
K=\{\pm u_1,\ldots,\pm u_m\},
\]
where the $u_i$ represent distinct pairs. Define
\[
f(u_i)=1,\qquad f(-u_i)=-1,\qquad i=1,\ldots,m.
\]
Then $f(-u)=-f(u)$ and $f(u)\ne0$ for $u\in K$. The map is continuous because every point of the finite set $K$ is isolated.
Thus $f:K\to\R^1\setminus\{0\}$ is a continuous odd map, so by Definition \ref{def:genus},
\[
\gamma_Z(K)\le1.
\]
Since $K\ne\emptyset$, we also have $\gamma_Z(K)\ge1$, and hence $\gamma_Z(K)=1$.
This contradicts $\gamma_Z(K)\ge r+1\ge2$. Therefore $K$ contains infinitely many distinct pairs.

The energy identities under compatibility of functional values follow from Theorem \ref{thm:weighted-PS-compactness}.
In particular, if $0\in D_{\mathrm{val}}$ and $d\ne J_\infty(0)$, then $0\notin K_d^\infty$, since otherwise the energy identity would imply $J_\infty(0)=d$.
\end{proof}

\begingroup
\subsection{Nested equivariant multiplicity for torus actions}

Fix an integer $d\ge1$ and put $G=\T^d=(\R/2\pi\Z)^d$. We use the
same group at every level. For $d>1$ a nonfixed orbit may have
dimension less than $d$. We shall take account of this fact both
in the definition of the minimax classes and in the passage to the
limiting critical set.

\begin{assum}\label{ass:equivariant}
Let $G$ act linearly and continuously on each $X_n$ and on $Z$,
isometrically on each $X_n$, and assume
\[
 j_n(gu)=gj_nu\qquad(g\in G,\ u\in X_n).
\]
The sets $U_n,C_n$ and the control regions are invariant, as are
$J_n,Q_n,\sigma_n$ on their respective domains. For $u\in C_n$,
$g\in G$ and $\ell\in X_n^*$ assume
\[
 G_n(gu)g^*\ell=gG_n(u)\ell,\qquad
 (g^*\ell)[v]=\ell[g^{-1}v]\quad(v\in X_n).
\]
\end{assum}

\begin{lem}\label{lem:equivariant-invariance}
Under Assumption~\ref{ass:equivariant}, each $i_n$ is equivariant.
For $g\in G$ and $u\in U_n$ we have
\[
 J_n'(gu)=g^*J_n'(u),\qquad \mu_n(gu)=\mu_n(u).
\]
On $C_n$ the functions $\nu_n$ and $\Theta_n$ are invariant.
For every $c\in\R$ the set $K_c^\infty$ is invariant.
\end{lem}

\begin{proof}
By \eqref{eq:carrier-compat} and equivariance of the embeddings into $Z$,
for $u\in X_n$ and $g\in G$ we have
\[
 j_{n+1}i_n(gu)=j_n(gu)=g j_nu
 =g j_{n+1}i_nu=j_{n+1}(g i_nu).
\]
Since $j_{n+1}$ is injective, $i_n(gu)=g i_nu$.
For $u\in U_n$ and $v\in X_n$, differentiate
$J_n(gu+tv)=J_n(u+tg^{-1}v)$ at $t=0$ to obtain
\[
 J_n'(gu)[v]=J_n'(u)[g^{-1}v]=(g^*J_n'(u))[v].
\] Since $g$ is an isometry on $X_n$, the dual
action preserves the norm, so $\mu_n(gu)=\mu_n(u)$.
For $u\in C_n$, equivariance of $G_n$ and the isometry on $X_{n+1}$ yield
\[
 \nu_n(gu)=\|G_n(gu)g^*J_n'(u)\|_{n+1}
           =\|gG_n(u)J_n'(u)\|_{n+1}=\nu_n(u).
\]
Since $Q_n$ and $\sigma_n$ are invariant, so is $\Theta_n$ by
Definition~\ref{def:Theta}.

Let $u\in K_c^\infty$ and choose a weighted Palais--Smale sequence
$v_j\in C_{n_j}$ at level $c$ with $j_{n_j}v_j\to u$ in $Z$.
For fixed $g\in G$ we have $gv_j\in C_{n_j}$ and
\[
 J_{n_j}(gv_j)=J_{n_j}(v_j)\to c,\qquad
 \Theta_{n_j}(gv_j)=\Theta_{n_j}(v_j)\to0.
\]
Thus $(gv_j)$ is a weighted Palais--Smale sequence at $c$ by
Definition~\ref{def:weighted-PS}. Since $j_{n_j}(gv_j)=g j_{n_j}v_j\to gu$,
we have $gK_c^\infty\subset K_c^\infty$. Applying the same argument
to $g^{-1}$ proves the reverse inclusion. If $(\PS)^Q_c$ holds,
then $\sup_j T_{n_j}(gv_j)<\infty$ by Definition~\ref{def:PSQ}\textup{(ii)},
irrespective of whether $T_n$ is invariant.
\end{proof}

\begin{rem}\label{rem:invariant-carrier-norm}
For each $z\in Z$ the set $Gz$ is compact. By the uniform boundedness
principle $L=\sup_{g\in G}\|g\|_{\mathcal L(Z)}<\infty$. Hence
\[
 \|z\|_Z\le\|z\|_{Z,*}:=\sup_{g\in G}\|gz\|_Z\le L\|z\|_Z,\qquad
 \|hz\|_{Z,*}=\sup_{g\in G}\|ghz\|_Z=\|z\|_{Z,*}.
\]
In this norm $\|j_nu\|_{Z,*}\le LC_Z\|u\|_n$. Convergence and
compactness in $Z$ are unchanged. A ball of radius $\varepsilon/L$
in the original norm lies in the ball of radius $\varepsilon$ with
the same center in the invariant norm, which in turn lies in the
original $\varepsilon$-ball. Thus the covering condition in
Definition~\ref{def:PSQ}\textup{(i)} is unchanged as well. We retain
the notation $\|\cdot\|_Z,C_Z$ for the invariant norm and the
embedding bound.
\end{rem}

\begin{defn}\label{def:equivariant-index}
For a metrizable $G$-space $V$ put
\[
 V_G=EG\times_G V,\qquad p_V:V_G\longrightarrow BG,\qquad
 p_V([e,v])=[e].
\]
We use Alexander--Spanier cohomology with rational coefficients.
For $EG$ take the product of $d$ unit spheres in a separable
infinite-dimensional complex Hilbert space, with the right action
of $G$ by coordinatewise complex multiplication. Each sphere is
contractible, and its quotient by scalar rotations is an
infinite-dimensional complex projective space. The bundle $EG\to BG$ is locally trivial, as one can normalize the
phase of a nonzero coordinate in each factor. Since the base is
metrizable and $EG$ is contractible, this is a universal principal
$G$-bundle. Thus $BG\simeq(\mathbb{CP}^{\infty})^d$.
By the K\"unneth formula,
\[
 H^*(BG;\mathbb Q)=\mathbb Q[\zeta_1,\ldots,\zeta_d],\qquad
 \deg\zeta_j=2,\qquad \mathfrak m=(\zeta_1,\ldots,\zeta_d).
\]
Here $\zeta_j$ is the first Chern class of the line bundle associated
with the $j$th coordinate character. For $V\ne\varnothing$ define
\[
 \ell_G(V)=\min\{q\in\mathbb N:q\ge1,\ p_V^*(\mathfrak m^q)=0\},
 \qquad \ell_G(\varnothing)=0,
\]
where $\min\varnothing=+\infty$. Equivalently, the condition on $q$ is
\[
 p_V^*(\zeta_1^{\alpha_1}\cdots\zeta_d^{\alpha_d})=0
 \quad\text{for all }\alpha_j\in\mathbb Z_{\ge0}
 \text{ with }\alpha_1+\cdots+\alpha_d=q .
\]
Let $Y$ be a real Banach space with a continuous linear $G$-action.
For an invariant subset $A$ of $Y$ put
\[
 \ind_Y(A)=\min\{\ell_G(V): A\subseteq V\subseteq Y,\
                 V\text{ open in }Y,\ GV=V\}.
\]
We write $\ind_n$ for $\ind_{X_n}$.
\end{defn}

The ideal $\ker p_V^*$ is the Fadell--Husseini index
\cite{FH88}. For $V\ne\varnothing$, $\ell_G(V)$ is the least
positive integer $q$ for which this ideal contains $\mathfrak m^q$,
with value $+\infty$ if there is no such integer. We take the
minimum of these numerical indices over invariant open neighborhoods
in $Y$ to compare sets closed in $X_n$ with their images in $Z$.
Since $Y$ itself is admissible and the values are nonnegative
integers or $+\infty$, the minimum is attained.
In particular,
$\ind_Y(\varnothing)=0$ and $\ind_Y(A)\ge1$ for $A\ne\varnothing$.

\begin{lem}\label{lem:equivariant-index-properties}
Let $Y,Y'$ be as in Definition~\ref{def:equivariant-index} and let
$A\subseteq Y$, $B\subseteq Y'$ be invariant.
\begin{enumerate}[label=\textup{(\roman*)},leftmargin=*]
\item If $f:Y\to Y'$ is continuous and equivariant and
$f(A)\subseteq B$, then $\ind_Y(A)\le\ind_{Y'}(B)$.
The same inequality holds for a continuous equivariant map
$f:A\to B$ if $A$ is closed in $Y$.
\item For invariant $A_1,A_2\subseteq Y$,
\[
 \ind_Y(A_1\cup A_2)\le\ind_Y(A_1)+\ind_Y(A_2).
\]
\item There exists an open invariant neighborhood $V$ of $A$ in
$Y$ such that $\ind_Y(V)=\ell_G(V)=\ind_Y(A)$.
\item Write $G_u=\{g\in G:gu=u\}$. If $G_u$ is infinite for some
$u\in A$, then $\ind_Y(A)=+\infty$. If $A$ is a nonempty finite
union of orbits with finite stabilizers, then $\ind_Y(A)=1$.
\end{enumerate}
\end{lem}

\begin{proof}
\textup{(i)} Let $h:V\to W$ be continuous and equivariant. Then
\[
 h_G:V_G\to W_G,\qquad [e,v]\longmapsto[e,h(v)],\qquad
 p_W\circ h_G=p_V .
\]
For every $P\in H^*(BG;\mathbb Q)$,
$p_V^*P=h_G^*p_W^*P$. Thus $\ell_G(V)\le\ell_G(W)$. Applying this
inequality to the inclusion of $A$ in each of its invariant open
neighborhoods, we obtain
\[
 \ell_G(A)\le\ind_Y(A),\qquad
 \ell_G(A)=\ind_Y(A)\quad\text{if }A\text{ is open in }Y .
\]
For $f:Y\to Y'$ as in \textup{(i)} and any invariant open
neighborhood $W$ of $B$ we have
\[
 A\subseteq f^{-1}(W),\qquad
 \ind_Y(A)\le\ell_G(f^{-1}(W))\le\ell_G(W).
\]
Taking the minimum over $W$ proves the first assertion.

Suppose now that $A$ is closed and $f$ is defined only on $A$.
We may assume $\varnothing\ne A\ne Y$. We first extend $f$ to a map
from $Y$ into $Y'$ by the construction of Dugundji~\cite[Theorem~4.1]{Dugundji1951}
and then average over $G$. For $x\notin A$ let
$\delta_x=\dist_Y(x,A)$ and choose $a_x\in A$ with
$\|x-a_x\|_Y<2\delta_x$. On $Y\setminus A$ take a locally finite
partition of unity $\{\varphi_i\}$ subordinate to the covering by
the balls $B(x,\delta_x/3)$. Choose $x_i$ so that
$\operatorname{supp}\varphi_i\subset B(x_i,\delta_{x_i}/3)$ and put
\[
 F(y)=\sum_i\varphi_i(y)f(a_{x_i})\quad(y\notin A),\qquad F|_A=f .
\]
For $\varphi_i(y)>0$ and $a\in A$ we have
\[
 \frac23\delta_{x_i}\le\dist_Y(y,A)\le\|y-a\|_Y,\qquad
 \|a_{x_i}-a\|_Y\le\frac73\delta_{x_i}+\|y-a\|_Y\le5\|y-a\|_Y .
\]
As $y\to a$, all the points $a_{x_i}$ with $\varphi_i(y)>0$ approach $a$ uniformly in $i$. Since $F(y)$ is a convex combination of the corresponding values of $f$,
we have $F(y)\to f(a)$. Averaging with respect to
normalized Haar measure, we obtain a continuous map
\[
 \widetilde F(y)=\int_G g^{-1}F(gy)\,dg .
\]
For $a\in A$ the integrand equals $f(a)$. Changing variables to $k=gh$, we find
\[
 \widetilde F(hy)=\int_G hk^{-1}F(ky)\,dk=h\widetilde F(y).
\]
Thus $\widetilde F$ is an equivariant extension into $Y'$, and the
first assertion applies.

\textup{(ii)} It suffices to consider
$0<a=\ind_Y(A_1)<\infty$ and $0<b=\ind_Y(A_2)<\infty$.
Choose invariant open $V_i\supseteq A_i$ with
$\ell_G(V_1)=a$, $\ell_G(V_2)=b$. Put
\[
 V=V_1\cup V_2,\qquad X=V_G,\qquad X_i=(V_i)_G .
\]
The images $X_i$ of $EG\times V_i$ under the quotient map are open
in $X$, since their inverse images are precisely $EG\times V_i$.
The spaces $X,X_i$ are metrizable as quotients of metrizable
spaces by a compact group. They are locally contractible, since
they are associated bundles over the product of projective Hilbert
spaces with fibers $V,V_i$ open in $Y$. On these spaces the natural
comparison between Alexander--Spanier and singular cohomology is
an isomorphism. We compute the products in singular cohomology.

Let $P,Q$ be monomials of polynomial degrees $a,b$, respectively.
The restrictions of $p_V^*P$ to $X_1$ and of $p_V^*Q$ to $X_2$
vanish. By exactness for the two pairs these classes lift to
\[
 \widetilde P\in H^{2a}(X,X_1;\mathbb Q),\qquad
 \widetilde Q\in H^{2b}(X,X_2;\mathbb Q).
\]
Since $X=X_1\cup X_2$ is an open cover, the relative cup
product satisfies
\[
 \widetilde P\smile\widetilde Q
 \in H^{2(a+b)}(X,X_1\cup X_2;\mathbb Q)=0 .
\]
Its image in absolute cohomology is $p_V^*(PQ)$. Every monomial of
degree $a+b$ is a product of this form. Consequently
\[
 p_V^*(\mathfrak m^{a+b})=0,\qquad
 \ind_Y(A_1\cup A_2)\le\ell_G(V)\le a+b .
\]

\textup{(iii)} Take $V$ attaining the minimum in
Definition~\ref{def:equivariant-index}. By \textup{(i)},
$\ind_Y(A)\le\ind_Y(V)\le\ell_G(V)=\ind_Y(A)$.

\textup{(iv)} Let $H=G_u$. The map $gH\mapsto gu$ identifies
$G/H$ with $Gu$. Under this identification,
\[
 (Gu)_G=EG\times_G(G/H)\simeq EG/H,\qquad
 [e,gH]\longmapsto egH .
\]
Here $EG/H$ is a model for $BH$, and $p_{Gu}$ is the projection
$EG/H\to EG/G$. Thus $p_{Gu}^*$ is the restriction induced by
$H\hookrightarrow G$. If $H$ is
infinite, its identity component is a positive-dimensional torus,
since $H$ is a closed subgroup of $G$. Hence there is an inclusion
$\iota:\T\to H$ given in $G$ by
$\iota(t)=(v_1t,\ldots,v_dt)$ for a primitive vector $v\in\Z^d$.
Under this inclusion the $j$th coordinate character restricts to
$t\mapsto e^{\ii v_jt}$. The first Chern class of the corresponding
tensor power is $v_j\zeta$, where $\zeta\in H^2(B\T;\mathbb Q)$
is the class for the standard character. If $v_j\ne0$, pullback
along $B\iota:B\T\to BH$ yields
\[
 (B\iota)^*p_{Gu}^*(\zeta_j^q)=v_j^q\zeta^q\ne0\qquad(q\ge1).
\]
It follows that $\ell_G(Gu)=+\infty$. Since $Gu\subseteq A$, \textup{(i)} and $\ell_G(Gu)\le\ind_Y(Gu)$ imply
$\ind_Y(A)=+\infty$.

Finally let $A=\bigcup_{i=1}^s Gu_i$, where the orbits are distinct
and $|G_{u_i}|<\infty$. Choose a positive integer $L$ divisible by each $|G_{u_i}|$.
In multiplicative coordinates put
\[
 G[L]=\{g\in G:g^L=1\},\qquad
 h(gu_i)=(g_1^L,\ldots,g_d^L).
\]
Since $G_{u_i}\subseteq G[L]$, the map is well defined on each orbit.
The orbits are compact and relatively open in their finite union.
Thus $h$ is continuous and equivariant into
$W=(\C\setminus\{0\})^d$ for the action
$g\cdot z=(g_1^Lz_1,\ldots,g_d^Lz_d)$. Coordinatewise normalization
retracts $W$ equivariantly onto the orbit $G/G[L]$. In particular
$W_G\simeq EG/G[L]$. The covering $\pi:EG\to EG/G[L]$ has $L^d$
sheets. Summing over the lifts of each singular simplex defines the
transfer with $\operatorname{tr}\circ\pi^*=L^d\mathrm{Id}$.
Thus $\pi^*$ is injective over $\mathbb Q$. Since $EG$ is contractible,
$H^q(EG/G[L];\mathbb Q)=0$ for $q>0$. The spaces are metrizable
and locally contractible, so this computation also holds in
Alexander--Spanier cohomology. Now $A$ is closed in $Y$ and $W$ is open in
$\C^d$. By \textup{(i)},
\[
 1\le\ind_Y(A)\le\ind_{\C^d}(W)=\ell_G(W)=1 .
\]
\end{proof}

By Lemma~\ref{lem:equivariant-index-properties}\textup{(iv)}, a single orbit with an
infinite stabilizer would have infinite index. We therefore
restrict the minimax classes to points with finite stabilizers.

\begin{defn}\label{def:equivariant-levels}
For $Y=X_n$ or $Z$ write
\[
 Y_{\mathrm{fin}}=\{u\in Y:|G_u|<\infty\}.
\]
Put
\begin{align*}
 \mathcal F_n&=\{A\subset U_n\cap(X_n)_{\mathrm{fin}}:
                  A\text{ is closed in }X_n,\ GA=A\},\\
 \mathcal E_{k,n}&=\{A\in\mathcal F_n:\ind_n(A)\ge k\},\qquad
 e_{k,n}=\inf_{A\in\mathcal E_{k,n}}\sup_A J_n
 \qquad(k\ge1).
\end{align*}
We use $\inf\varnothing=+\infty$. If $e_{k,n}\to e_k\in\R$, we call
$e_k$ the $k$th nested $G$-equivariant minimax level.
\end{defn}

Since $\mathcal E_{k+1,n}\subset\mathcal E_{k,n}$, we have
$e_{k,n}\le e_{k+1,n}$. For $u\in U_n\cap(X_n)_{\mathrm{fin}}$,
$Gu$ is compact, $\ind_n(Gu)=1$ and $\sup_{Gu}J_n=J_n(u)$.
Conversely, every $A\in\mathcal E_{1,n}$ contains such an orbit. Hence
\[
 e_{1,n}=\inf_{u\in U_n\cap(X_n)_{\mathrm{fin}}}J_n(u).
\]

\Needspace{8\baselineskip}
\begin{thm}\label{thm:equivariant-critical}%
\resultmark{Multiplicity by the torus index}%
Let Assumptions~\ref{ass:structure-abstract-weighted-regions}, \ref{ass:limit-framework}
and~\ref{ass:equivariant} hold. Fix an integer $k\ge1$.
\begin{enumerate}[label=\textup{(\roman*)},leftmargin=*]
\item Suppose $e_{k,n}\to e_k\in\R$ and $(\PS)^Q_{e_k}$
holds. Assume the energy-band conditions of
Proposition~\ref{prop:topological-near-critical} for $b_{k,n}=e_{k,n}$ with
$\Omega_{k,n}$ invariant. Then $K_{e_k}^\infty$ is nonempty,
compact and invariant. Each $u\in K_{e_k}^\infty$ satisfies
\[
 D_\infty J(u)[\varphi]=0\qquad(\varphi\in\Xalg).
\]
\item Let $r\ge0$ be an integer and suppose that
$e_{k,n},e_{k+r,n}\to e\in\R$ and $(\PS)^Q_e$ holds.
Put
\[
 a_n=\tfrac12(e_{k,n}+e_{k+r,n}),\qquad
 g_n=e_{k+r,n}-e_{k,n}.
\]
For some $\varepsilon_n>0$ assume
\[
 0\le g_n\le\varepsilon_n,\qquad
 E_n=E_n(a_n,\varepsilon_n)\subset\Omega_n\subset C_n,
 \qquad G\Omega_n=\Omega_n .
\]
Suppose the control conditions of Definition~\ref{def:weight} hold
on $\Omega_n$ and that there are $1\le M_n<\infty$ satisfying \eqref{eq:topological-band-control}. Then $K_e^\infty$ is a
nonempty compact invariant set of limiting critical points and
\[
 \ind_Z(K_e^\infty)\ge r+1 .
\]
If, in addition, $K_e^\infty\subset Z_{\mathrm{fin}}$, then
$K_e^\infty$ contains at least one $d$-dimensional critical orbit
for $r=0$ and infinitely many distinct $d$-dimensional critical
orbits for $r\ge1$.
\end{enumerate}
Under compatibility of values in Definition~\ref{def:value-compat},
$J_\infty=e_k$ on $K_{e_k}^\infty$ in \textup{(i)} and
$J_\infty=e$ on $K_e^\infty$ in \textup{(ii)}.
\end{thm}

\begin{proof}
\step{1}{The admissible class}
On the class $\mathcal F_n$ of Definition~\ref{def:equivariant-levels} let $I_n=\ind_n$.
Properties \textup{(I1)} and \textup{(I2)} follow from
Lemma~\ref{lem:equivariant-index-properties}\textup{(i),(ii)}.
If $\eta:X_n\to X_n$ is an equivariant homeomorphism preserving
$U_n$, then
\[
 g\eta(u)=\eta(u)
 \quad\Longleftrightarrow\quad
 \eta(gu)=\eta(u)
 \quad\Longleftrightarrow\quad gu=u .
\]
Thus $G_{\eta(u)}=G_u$ and $\eta$ preserves $\mathcal F_n$. Applying
Lemma~\ref{lem:equivariant-index-properties}\textup{(i)} to $\eta$ and $\eta^{-1}$, we have
\[
 \ind_n(A)\le\ind_n(\eta(A))\le\ind_n(A).
\]
This proves (I3). By Lemma~\ref{lem:ls-deformation} we can choose the
deformations at each level to be equivariant.

\step{2}{The limiting critical set}
Under the assumptions of \textup{(i)}, apply
Proposition~\ref{prop:topological-near-critical} with $b_{k,n}=e_{k,n}$.
Since $(\PS)^Q_{e_k}$ holds, $K_{e_k}^\infty$ is a nonempty compact set
of limiting critical points. Its invariance follows from
Lemma~\ref{lem:equivariant-invariance}. This proves \textup{(i)}.

\step{3}{The index at the common level}
Under the assumptions of \textup{(ii)}, $0<\varepsilon_n\le M_n\varepsilon_n\to0$ and
\[
 |a_n-e_{k,n}|=\frac{g_n}{2}\le\frac{\varepsilon_n}{2},\qquad
 E_n(e_{k,n},\varepsilon_n/2)\subset E_n(a_n,\varepsilon_n).
\]
Taking $\Omega_{k,n}=\Omega_n$, $\varepsilon_{k,n}=\varepsilon_n/2$ and $M_{k,n}=M_n$
in \textup{(i)}, we see that $K=K_e^\infty$ is nonempty, compact
and invariant. Each point of $K$ is a limiting critical point.
By Remark~\ref{rem:invariant-carrier-norm} and $gK=K$, the function
$q_n(u)=\dist_Z(j_nu,K)$ satisfies
\[
 q_n(gu)=\dist_Z(j_n(gu),K)
 =\inf_{z\in K}\|g(j_nu-z)\|_Z
 =\dist_Z(j_nu,K)=q_n(u).
\]
Consequently for $A\in\mathcal F_n$ and $\rho>0$ both
$A\cap\{q_n\le2\rho\}$ and $A\cap\{q_n\ge2\rho\}$ belong to
$\mathcal F_n$. The deformations of Lemma~\ref{lem:localized-topological-deformation} can be chosen equivariant.
By Step~1 they preserve the class and satisfy \textup{(I3)}. We may therefore
apply Lemma~\ref{lem:topological-multiplicity-contradiction}.

Suppose that $\ind_Z(K)\le r$. By
Lemma~\ref{lem:equivariant-index-properties}\textup{(iii)} there is an invariant open
neighborhood $V$ of $K$ in $Z$ with $\ind_Z(V)\le r$. By
compactness of $K$, for some $\rho>0$,
\[
 \{z\in Z:\dist_Z(z,K)\le2\rho\}\subset V .
\]
For sufficiently large $n$, choose $A\in\mathcal N_n$ in
Lemma~\ref{lem:topological-multiplicity-contradiction} with
$b_{\ell,n}=e_{\ell,n}$ and set $B=A\cap\{q_n\le2\rho\}$.
By \eqref{eq:low-index-pullback-neighborhood}, $\ind_n(B)\ge r+1$.
But $j_n$ restricts to a continuous equivariant map from $B$ to $V$,
so Lemma~\ref{lem:equivariant-index-properties}\textup{(i)} implies
\[
 \ind_n(B)\le\ind_Z(V)\le r ,
\]
contrary to the lower bound.
Thus $\ind_Z(K)\ge r+1$. Under compatibility of values the
equalities for $J_\infty$ in both parts follow from
Theorem~\ref{thm:weighted-PS-compactness}.

\step{4}{The critical orbits}
Suppose $K\subset Z_{\mathrm{fin}}$. For $u\in K$ the quotient
$G/G_u$ is a $d$-dimensional torus homeomorphic to $Gu$.
Since $K$ is nonempty, it contains at least one such orbit.
If $K$ were a finite union of orbits, Lemma~\ref{lem:equivariant-index-properties}\textup{(iv)}
would imply $\ind_Z(K)=1$. For $r\ge1$ this contradicts Step~3.
\end{proof}

\begin{prop}\label{prop:torus-finite-stabilizers}%
\resultmark{A criterion for finite stabilizers}%
Suppose that $Z$ is a Banach space of functions on $\T^d$,
that the Fourier coefficients are continuous on $Z$ and determine
each function, and that the action is $(\tau_a u)(\theta)=u(\theta+a)$.
For $u\in Z$, put
\[
 \Lambda(u)=\operatorname{span}_{\Z}
                  \{k\in\Z^d:\widehat u(k)\ne0\}.
\]
Then $u\in Z_{\mathrm{fin}}$ if and only if $\Lambda(u)$ has rank $d$.
The stabilizer is trivial if and only if $\Lambda(u)=\Z^d$.

For each integer $L\ge1$ define
\[
 b_L(u)=\max_{\substack{k_1,\ldots,k_d\in\Z^d,\ |k_i|_1\le L\\
                         \det(k_1,\ldots,k_d)\ne0}}
             \min_{1\le i\le d}\|\widehat u(k_i)\| .
\]
Here $|k|_1=\sum_i|k_i|$. Under the hypotheses yielding the
index bound in Theorem~\ref{thm:equivariant-critical}\textup{(ii)}, $K_e^\infty\subset Z_{\mathrm{fin}}$ if and only if
there are $L,n_0\in\mathbb N$ and $\beta,\delta,\lambda>0$ such that
\[
 n\ge n_0,\quad u\in C_n,\quad |J_n(u)-e|\le\delta,\quad
 \Theta_n(u)\le\lambda
 \quad\Longrightarrow\quad b_L(j_nu)\ge\beta .
\]
\end{prop}
\begin{proof}
Since $\widehat{\tau_a u}(k)=e^{\ii k\cdot a}\widehat u(k)$,
\[
 G_u=\{a\in\T^d:k\cdot a\in2\pi\Z\ \text{for all }k\in\Lambda(u)\}.
\]
Let $h$ be the rank of $\Lambda(u)$. By the Smith normal form,
in suitable integral coordinates $\Lambda(u)$ is generated by
$s_1e_1,\ldots,s_he_h$ with $s_i\ge1$. In the dual coordinates
the conditions on $a$ are $s_i a_i\in2\pi\Z$ for $1\le i\le h$,
and the remaining $d-h$ coordinates are arbitrary. Hence
\[
 G_u\simeq\prod_{i=1}^h(\Z/s_i\Z)\times\T^{d-h},\qquad
 |G_u|<\infty\ \Longleftrightarrow\ h=d,\qquad
 G_u=\{0\}\ \Longleftrightarrow\ \Lambda(u)=\Z^d .
\]

Each $b_L$ is continuous, since both extrema are taken over finite
sets. The rank condition is equivalent to the existence of $d$
linearly independent modes with nonzero coefficients. Thus
$b_L\le b_{L+1}$ and
\[
 Z_{\mathrm{fin}}=\bigcup_{L\ge1}\{u\in Z:b_L(u)>0\}.
\]
Put $K=K_e^\infty$. If $K\subset Z_{\mathrm{fin}}$, compactness of $K$ and the nesting
of these open sets imply that $K\subset\{b_L>0\}$ for some $L$. Take $\beta=\frac12\min_K b_L>0$ and apply
Theorem~\ref{thm:weighted-PS-compactness}\textup{(iii)} to
$\{z\in Z:b_L(z)>\beta\}$.
Conversely, let $u\in K$ and take a sequence $u_j\in C_{n_j}$
realizing $u$. For all large $j$ we have
$n_j\ge n_0$, $|J_{n_j}(u_j)-e|\le\delta$ and
$\Theta_{n_j}(u_j)\le\lambda$. Therefore
\[
 b_L(u)=\lim_{j\to\infty}b_L(j_{n_j}u_j)\ge\beta>0,
\]
so $u\in Z_{\mathrm{fin}}$.
\end{proof}
\endgroup


\section{Convergence of iterations on nested scales of spaces}\label{sec:11}

In the preceding minimax arguments the points at successive levels could be chosen independently. When each point is obtained by correcting the preceding one, the corrections determine the successive differences in $Z$. We can then prove convergence of the entire sequence by summing their norms.

Write the equation at level $n$ as $E_n(u)=0$, where $E_n:U_n\subset X_n\to Y_n$ is continuously differentiable. Given a bounded linear operator $K_n(u):Y_n\to X_{n+1}$, we use the residual $E_n(u)$ to define the correction and the next iterate by
\[
H_n(u):=-K_n(u)E_n(u),\qquad
u_{n+1}=i_nu_n+H_n(u_n).
\]
The correction lies in the next space of the scale, so the iteration can accommodate loss of regularity. In Newton-type methods, the correction is obtained by solving the linearized equation \cite{Hamilton1982,Zehnder1975}.

Under the scale and embedding hypotheses of Theorem \ref{thm:abstract-kam}, admissibility of the iterates and summability of the correction norms ensure that $j_nu_n$ converges to some $u_\infty$ in the complete space $Z$. To conclude that $E_\infty(u_\infty)=0$, we also use $\norm{E_n(u_n)}_{Y_n}\to0$ and the compatibility of the equations in Assumption \ref{ass:limit-equation}.

The iteration also applies to equations without a variational structure. If $Y_n$ is a Hilbert space, one may introduce the least-squares functional
\[
J_n(u)=\frac12\norm{E_n(u)}_{Y_n}^2.
\]
Since $E_n$ is $C^1$, so is $J_n$. Writing $R_{Y_n}:Y_n\to Y_n^*$
for the Riesz map, we obtain by the chain rule
\[
 J_n'(u)=E_n'(u)^*R_{Y_n}E_n(u).
\]
In general, $J_n'(u)=0$ need not imply $E_n(u)=0$. We therefore estimate the residual separately.

Let $M_n>0$ bound the operator norm of $K_n(u)$ on $U_n$.
For a strictly decreasing sequence of positive analytic widths
$\rho_n$, write
\begin{equation}\label{eq:radius-loss}
\delta_n:=\rho_n-\rho_{n+1}>0 .
\end{equation}
In this case, for a fixed small-divisor constant $\gamma>0$, we use the bound
\begin{equation}\label{eq:uniform-loss-bound}
 M_n=C\gamma^{-q}\delta_n^{-\sigma},
\end{equation}
where $C>0$, $q\ge 0$ and $\sigma>0$ are independent of $n$ and the frequency $\omega$.

\begin{assum}\label{ass:residual-framework}
For each $n$, let $Y_n$ be a Banach space,
$E_n\in C^1(U_n,Y_n)$ and $K_n:U_n\to L(Y_n,X_{n+1})$.
There is a constant $M_n>0$ such that for every $u_0\in U_n$
one can choose $\bar R_n>0$ and $L_n>0$ with
\[
 \norm{K_n(u)}_{L(Y_n,X_{n+1})}\le M_n,\qquad
 \norm{K_n(u)-K_n(v)}_{L(Y_n,X_{n+1})}\le L_n\norm{u-v}_n
\]
for all $u,v\in B_{\bar R_n}(u_0)\cap U_n$.
Only $\bar R_n$ and $L_n$ may depend on $u_0$.
\end{assum}

\begin{rem}\label{rem:H-parallel}
Here $H_n(u)=-K_n(u)E_n(u)$ is defined in terms of the equation
residual. In Definition~\ref{def:correction} the correction
$H_n(u)=-G_n(u)J_n'(u)$ is defined in terms of the first variation.
\end{rem}

\begin{defn}\label{def:residual-control}
For each $n\in\N$ and $u\in U_n$, define the \textbf{residual--correction control quantity}
\[
S_n(u):=\norm{E_n(u)}_{Y_n}+\norm{K_n(u)E_n(u)}_{n+1}.
\]
If the least-squares functional
\[
J_n(u)=\frac12\norm{E_n(u)}_{Y_n}^2
\]
is continuously differentiable on $U_n$, one may also define the \textbf{derivative--correction control quantity}
\[
\widetilde{\Sigma}_n(u):=\norm{J_n'(u)}_{X_n^*}+\norm{K_n(u)E_n(u)}_{n+1}.
\]
Even if $\widetilde{\Sigma}_n(u_n)\to0$, we still need to control the residual through $S_n$ or a separate estimate.
\end{defn}

\begin{lem}\label{rem:residual-two-sided}
Under Assumption~\ref{ass:residual-framework}, for every $u\in U_n$,
\[
 \norm{H_n(u)}_{n+1}\le M_n\norm{E_n(u)}_{Y_n}
\]
and
\[
 \|E_n(u)\|_{Y_n}\le S_n(u)\le(1+M_n)\|E_n(u)\|_{Y_n}.
\]
If the continuously differentiable least-squares functional in Definition \ref{def:residual-control} is used, then also
\[
 \|J_n'(u)\|_{X_n^*}\le\widetilde\Sigma_n(u)
 \le\|J_n'(u)\|_{X_n^*}+M_n\|E_n(u)\|_{Y_n}.
\]
For a sequence $u_n\in U_n$ these bounds have the following consequences.
\begin{enumerate}[label=\textup{(\roman*)},leftmargin=2.8em]
\item $S_n(u_n)\to0$ implies $\|E_n(u_n)\|_{Y_n}\to0$.
If $\|E_n(u_n)\|_{Y_n}\to0$ and $M_n\|E_n(u_n)\|_{Y_n}\to0$, then $S_n(u_n)\to0$.
In particular, if $\sup_nM_n<\infty$, then $S_n(u_n)\to0$ is equivalent to convergence of the residual norm to zero.
\item $\|J_n'(u_n)\|_{X_n^*}\to0$ and $M_n\|E_n(u_n)\|_{Y_n}\to0$
together imply $\widetilde\Sigma_n(u_n)\to0$.
\end{enumerate}
\end{lem}
\begin{proof}
Fix $u\in U_n$ and take $u_0=u$ in
Assumption~\ref{ass:residual-framework}. Since $M_n$ is independent
of the center, $\norm{K_n(u)}\le M_n$ throughout $U_n$. Hence
\[
 \norm{H_n(u)}_{n+1}=\norm{K_n(u)E_n(u)}_{n+1}
 \le\norm{K_n(u)}_{L(Y_n,X_{n+1})}\norm{E_n(u)}_{Y_n}
 \le M_n\norm{E_n(u)}_{Y_n}.
\]
Substitute this estimate into the definitions of $S_n$ and $\widetilde\Sigma_n$ to obtain the upper bounds.
The lower bounds follow from nonnegativity of the summands.
Applying these inequalities to the sequences in \textup{(i) and (ii)} proves both assertions.
\end{proof}

\begin{assum}\label{ass:limit-equation}
Let $Z$ be the common ambient space in Definition \ref{def:carrier}, let $j_n:X_n\to Z$ be its continuous linear embeddings, and let
\[
E_\infty:D(E_\infty)\subset Z\to Y_\infty
\]
be a given operator with values in a vector space $Y_\infty$. Consider the limiting equation $E_\infty(u)=0$. Assume that, for any sequence $\{u_n\}_{n\in\N}$ satisfying
\begin{enumerate}[label=(\roman*),leftmargin=2.5em]
\item $u_n\in U_n$ for all $n$, and $j_nu_n\to u_\infty$ in $Z$;
\item $\norm{E_n(u_n)}_{Y_n}\to 0$,
\end{enumerate}
we have $u_\infty\in D(E_\infty)$ and
\[
E_\infty(u_\infty)=0\quad\text{in}\ Y_\infty.
\]
\end{assum}

\Needspace{7\baselineskip}
\begin{thm}\label{thm:abstract-kam}%
\resultmark{Convergence of the iterates}%
Let $X$ be a nested Banach scale with common ambient space $Z$
as in Definitions~\ref{def:scale} and~\ref{def:carrier}.
For maps $E_n:U_n\to Y_n$ and $K_n:U_n\to L(Y_n,X_{n+1})$
with $Y_n$ Banach, consider the iteration
\[
u_{n+1}=i_nu_n+H_n,\qquad H_n:=-K_n(u_n)E_n(u_n)\in X_{n+1},
\]
with initial point $u_1\in U_1$. Suppose the following conditions hold.
\begin{enumerate}[label=(\roman*),leftmargin=2.5em]
\item The iterates are admissible, i.e., $u_n\in U_n$ for every $n\ge1$.
\item The correction norms are summable,
\[
\sum_{n=1}^{\infty}\norm{H_n}_{n+1}<+\infty.
\]
\end{enumerate}
Then $\{j_nu_n\}$ is a Cauchy sequence in $Z$. Since $Z$ is complete, there exists $u_\infty\in Z$ such that
\[
j_nu_n\to u_\infty\quad\text{in}\ Z.
\]
If, in addition,
\[
\norm{E_n(u_n)}_{Y_n}\to 0,
\]
and Assumption \ref{ass:limit-equation} holds, then
\[
E_\infty(u_\infty)=0.
\]
\end{thm}

\begin{proof}
Apply $j_{\ell+1}$ to $u_{\ell+1}=i_\ell u_\ell+H_\ell$. By the compatibility relation $j_{\ell+1}\circ i_\ell=j_\ell$ in Definition \ref{def:carrier}(ii),
\[
j_{\ell+1}u_{\ell+1}=j_{\ell+1}\bigl(i_\ell u_\ell+H_\ell\bigr)=j_\ell u_\ell+j_{\ell+1}H_\ell.
\]
Thus the difference between consecutive terms in $Z$ is
\[
j_{\ell+1}u_{\ell+1}-j_\ell u_\ell=j_{\ell+1}H_\ell.
\]
For $m>n$, these identities read
\begin{align*}
j_{n+1}u_{n+1}-j_nu_n&=j_{n+1}H_n,\\
j_{n+2}u_{n+2}-j_{n+1}u_{n+1}&=j_{n+2}H_{n+1},\\
&\ \,\vdots\\
j_mu_m-j_{m-1}u_{m-1}&=j_mH_{m-1}.
\end{align*}
Summing from $\ell=n$ to $m-1$ cancels the intermediate terms $j_{n+1}u_{n+1},\allowbreak j_{n+2}u_{n+2},\allowbreak\dots,\allowbreak j_{m-1}u_{m-1}$, leaving
\[
j_mu_m-j_nu_n=\sum_{\ell=n}^{m-1}j_{\ell+1}H_\ell.
\]
Using $\norm{j_{\ell+1}H_\ell}_Z\le C_Z\norm{H_\ell}_{\ell+1}$ from Definition \ref{def:carrier}(i), we obtain
\[
\norm{j_mu_m-j_nu_n}_Z\le \sum_{\ell=n}^{m-1}\norm{j_{\ell+1}H_\ell}_Z\le C_Z\sum_{\ell=n}^{m-1}\norm{H_\ell}_{\ell+1}.
\]
The last sum is bounded by the tail of the convergent series $\sum_{\ell=1}^{\infty}\norm{H_\ell}_{\ell+1}$. The bound tends to zero uniformly in $m>n$ as $n\to\infty$, so $\{j_nu_n\}$ is Cauchy in $Z$.

Since $Z$ is complete, there exists $u_\infty\in Z$ such that $j_nu_n\to u_\infty$. If also $\norm{E_n(u_n)}_{Y_n}\to 0$ and Assumption~\ref{ass:limit-equation} holds, then $u_\infty\in D(E_\infty)$ and $E_\infty(u_\infty)=0$.
\end{proof}

\begin{rem}\label{rem:summability-not-enough}
For this iteration, the condition
\[
\sum_n\norm{K_n(u_n)E_n(u_n)}_{n+1}<+\infty
\]
ensures convergence of the iterates in the complete common ambient space, but does not automatically imply
\[
\norm{E_n(u_n)}_{Y_n}\to 0.
\]
Indeed, under Assumption~\ref{ass:residual-framework},
Lemma~\ref{rem:residual-two-sided} bounds the correction from above in terms of the residual,
\[
\norm{K_n(u_n)E_n(u_n)}_{n+1}\le M_n\norm{E_n(u_n)}_{Y_n}.
\]
Assumption~\ref{ass:residual-framework} permits $K_n\equiv0$.
In this case every correction vanishes regardless of the residual.
One can deduce residual decay from a separate estimate, for instance
\[
J_n(u_n)=\frac12\norm{E_n(u_n)}_{Y_n}^2\to 0,
\]
or from a Newton--KAM recurrence estimate for the residuals.
\end{rem}

\begin{assum}\label{ass:superlinear-recursion}
The iterates $u_{n+1}=i_nu_n-K_n(u_n)E_n(u_n)$ starting at
$u_1\in U_1$ satisfy $u_n\in U_n$ for every $n$. The residual norms
$e_n:=\norm{E_n(u_n)}_{Y_n}$ satisfy
\begin{equation}\label{eq:residual-recurrence}
 e_{n+1}\le C_ne_n^{1+\kappa}+R_n,\qquad n\ge1,
\end{equation}
where $\kappa>0$, $C_n>0$ and $R_n\ge0$. With $\delta_n$ and $M_n$
as in \eqref{eq:radius-loss} and \eqref{eq:uniform-loss-bound},
assume the following bounds.
\begin{enumerate}[label=(\roman*),leftmargin=2.5em]
\item There are constants $C>0$, $q_1\ge0$ and $\sigma_1>0$,
independent of $n$ and $\omega$, such that
\begin{equation}\label{eq:recursion-constant}
 C_n\le C\gamma^{-q_1}\delta_n^{-\sigma_1}\qquad(n\ge1).
\end{equation}
\item The truncation remainders satisfy $\sum_{n\ge1}M_nR_n<\infty$.
\item There is a positive sequence $\alpha_n\to0$ such that
\[
 e_n\le\alpha_n\quad(n\ge1),\qquad \sum_{n\ge1}M_n\alpha_n<\infty .
\]
\end{enumerate}
\end{assum}

\begin{lem}\label{lem:residual-comparison}
Suppose that the nonnegative numbers $e_n$ satisfy
\eqref{eq:residual-recurrence} with $C_n>0$, $\kappa>0$ and $R_n\ge0$.
If a positive sequence $(\alpha_n)$ satisfies
\[
 e_1\le\alpha_1,\qquad C_n\alpha_n^{1+\kappa}+R_n\le\alpha_{n+1}
 \quad(n\ge1),
\]
then $e_n\le\alpha_n$ for every $n$. If also $\inf_n M_n>0$ and
$\sum_n M_n\alpha_n<\infty$, then $\alpha_n\to0$ and $\sum_n M_ne_n<\infty$.
\end{lem}
\begin{proof}
The initial inequality holds by hypothesis. If $e_n\le\alpha_n$, then
\[
 e_{n+1}\le C_ne_n^{1+\kappa}+R_n
 \le C_n\alpha_n^{1+\kappa}+R_n\le\alpha_{n+1}.
\]
Induction proves the first assertion. If $M_n\ge m>0$, then
$m\sum_n\alpha_n\le\sum_n M_n\alpha_n<\infty$, so $\alpha_n\to0$.
The bound $e_n\le\alpha_n$ yields $\sum_n M_ne_n\le\sum_n M_n\alpha_n<\infty$.
\end{proof}

For the weights in \eqref{eq:uniform-loss-bound},
$M_n\ge C\gamma^{-q}\rho_1^{-\sigma}>0$ since $0<\delta_n\le\rho_1$.
To verify Assumption~\ref{ass:superlinear-recursion}\textup{(iii)},
choose $\alpha_n>0$ with $\sum_n M_n\alpha_n<\infty$ and
$e_1\le\alpha_1$. By Lemma~\ref{lem:residual-comparison} and
\eqref{eq:recursion-constant}, it suffices to check that
\[
 C\gamma^{-q_1}\delta_n^{-\sigma_1}\alpha_n^{1+\kappa}
 \le \tfrac12\alpha_{n+1},\qquad
 R_n\le \tfrac12\alpha_{n+1}.
\]
The second inequality compares $R_n$ with the prescribed bound at
level $n+1$. The summability in \textup{(ii)} alone does not imply
this pointwise estimate.

\begin{cor}\label{rem:kam-convergence}
Let Assumptions~\ref{ass:residual-framework} and~\ref{ass:limit-equation}
hold. For the iteration in Theorem~\ref{thm:abstract-kam}, suppose
that $u_n\in U_n$ for every $n$. Assume part \textup{(iii)} of
Assumption~\ref{ass:superlinear-recursion}, namely that for some
positive sequence $\alpha_n\to0$,
\[
 e_n:=\norm{E_n(u_n)}_{Y_n}\le\alpha_n,\qquad
 \sum_{n=1}^\infty M_n\alpha_n<\infty ,
\]
where $M_n$ is the bound in Assumption~\ref{ass:residual-framework}.
Then
$j_nu_n\to u_\infty$ in $Z$ for some $u_\infty\in D(E_\infty)$
with $E_\infty(u_\infty)=0$.
\end{cor}
\begin{proof}
Since $0\le e_n\le\alpha_n$, we have $e_n\to0$.
Lemma~\ref{rem:residual-two-sided} yields
\[
 \sum_{n=1}^\infty\norm{H_n(u_n)}_{n+1}
 \le\sum_{n=1}^\infty M_ne_n
 \le\sum_{n=1}^\infty M_n\alpha_n<\infty .
\]
Theorem~\ref{thm:abstract-kam} now implies that $j_nu_n$ converges
in $Z$. Since $e_n\to0$, Assumption~\ref{ass:limit-equation}
places the limit in $D(E_\infty)$ and yields $E_\infty(u_\infty)=0$.
\end{proof}

\section{Selection, compactness and Nehari constraints on nested scales}\label{sect:ne}
We return to the independent selection of almost critical points.
The growth of the weights needed for compactness must be compatible
with the rate at which the minimax values coalesce. We first determine
the two compactness thresholds for numerical weights. We then study
selection from finitely many action values and on natural constraints.

\subsection{Compactness thresholds and minimax gaps}\label{fr:uniform}
Let Assumption~\ref{ass:structure-abstract-weighted-regions} hold and
fix the common space of Definition~\ref{def:carrier} and regions
$\Omega_n\subset C_n$. For any weights satisfying the control
conditions of Definition~\ref{def:weight} on these regions, write
$r_n=Q_n\mu_n$. By Lemma~\ref{lem:weight-controls-all}, $r_n\le\Theta_n\le3r_n$
on $\Omega_n$. Fix $c\in\R$. A sequence $u_j\in\Omega_{n_j}$, $n_j\to\infty$,
is a weighted PS sequence at $c$ precisely when
$|J_{n_j}(u_j)-c|+r_{n_j}(u_j)\to0$.

The covering criterion in
Theorem~\ref{thm:weighted-PS-compactness}\textup{(i)} is unchanged
if we replace $\Theta_n$ by $r_n$ on these regions. Indeed, putting
\[
 F_m^r(c;\Omega)=\bigcup_{n\ge m}
 j_n\{u\in\Omega_n:|J_n(u)-c|+r_n(u)\le 1/m\},
\]
we obtain
\[
 F_{3m}^r(c;\Omega)\subset F_m(c;\Omega)\subset F_m^r(c;\Omega).
\]
The first inclusion follows from
$|J_n-c|+\Theta_n\le3(|J_n-c|+r_n)$, and the second from
$r_n\le\Theta_n$. Thus for each radius a finite cover for one
family yields a finite cover for the other, possibly at a larger
index.

We now ask when a single family $(T_n)$ with relatively compact
sublevel sets as in Definition~\ref{def:tame} suffices to verify
the local weighted condition. We define $T_n$ on $\Omega_n$ and
extend it by $+\infty$ to $U_n\setminus\Omega_n$. Consider the
three conditions
\begin{equation}\label{sel:criteria}
 \begin{aligned}
 &\exists\,u_j\in\Omega_{n_j},\quad n_j\to\infty,\quad
     |J_{n_j}(u_j)-c|+r_{n_j}(u_j)\to0,\\
 &\forall\,(n_j,v_j),\quad
    v_j\in\Omega_{n_j},\quad n_j\to\infty,\quad
    |J_{n_j}(v_j)-c|+r_{n_j}(v_j)\to0
    \ \Longrightarrow\ \sup_j T_{n_j}(v_j)<\infty,\\
 &\forall\,R>0,\quad
     \overline{\bigcup_n j_n\{u\in\Omega_n:T_n(u)\le R\}}^{\,Z}
                              \quad\text{is compact}.
 \end{aligned}
\end{equation}
The first line concerns the selection of a sequence. We call $(T_n)$
a \emph{common compactness control at $c$} on $\{\Omega_n\}$ if
the last two conditions hold. The same family must work for every
weighted PS sequence at $c$, although the bound may depend on the
sequence. The last condition is Definition~\ref{def:tame}.
By Lemma~\ref{lem:tame-subseq}, every such sequence then has a
subsequence whose images converge strongly in $Z$. By the equivalence
in Theorem~\ref{thm:weighted-PS-compactness}\textup{(i)}, the finite
covering condition follows. Thus $(\PS)^Q_c(\{\Omega_n\})$ holds
for this family. To conclude that the limits are critical we also
need weak compatibility on the limiting domain determined by $(T_n)$.

For the construction of a common compactness control we shall use
a condition on the sublevel sets at each fixed level. For every
$n\ge1$ and $R>0$ we require that
\begin{equation}\label{fr:fixed-sublevels}
 S_{n,R}:=j_n\{u\in\Omega_n:|J_n(u)|+r_n(u)\le R\}
 \quad\text{be relatively compact in } Z.
\end{equation}
The finite covering criterion of Theorem~\ref{thm:weighted-PS-compactness}
does not require \eqref{fr:fixed-sublevels}. This distinction matters
when $\Omega_n$ contains an open ball. Since $|J_n|+r_n$ is finite
on $\Omega_n$, the closed sets $j_n^{-1}(\overline{S_{n,m}}^{\,Z})$,
$m\ge1$, cover the ball. As in the argument following
Definition~\ref{def:local-PSQ}, the Baire category theorem then
implies that $j_n$ is compact.

\begin{prop}\label{fr:level}%
\resultmark{Compactness in an energy band}%
Assume \eqref{fr:fixed-sublevels}. There exists a common compactness
control at $c$ on $\{\Omega_n\}$ if and only if for some $\delta>0$
the set
\begin{equation}\label{fr:levelset}
 \bigcup_n j_n\{u\in\Omega_n:
              |J_n(u)-c|+r_n(u)\le\delta\}
\end{equation}
is relatively compact in $Z$.
\end{prop}
\begin{proof}
Suppose that such a family exists. As shown after
Definition~\ref{def:local-PSQ}, there are $m\ge1$ and $M>0$ such
that $T_n(u)\le M$ whenever $n\ge m$, $u\in\Omega_n$ and
$|J_n(u)-c|+\Theta_n(u)\le 1/m$. Take $\delta=1/(3m)$. For
$u\in\Omega_n$ with $|J_n(u)-c|+r_n(u)\le\delta$ we have
\[
 |J_n(u)-c|+\Theta_n(u)\le3\bigl(|J_n(u)-c|+r_n(u)\bigr)\le 1/m .
\]
The part of the union in \eqref{fr:levelset}
with $n\ge m$ is therefore contained in the relatively compact set
$K_M$ of Definition~\ref{def:tame}. At each of the finitely many
levels $n<m$ we have $|J_n(u)|+r_n(u)\le |c|+\delta$ on the indicated
set. Its image is contained in $S_{n,|c|+\delta}$, which is relatively
compact by \eqref{fr:fixed-sublevels}. This proves the necessity.

Conversely, suppose that the set $S_\delta$ in \eqref{fr:levelset}
is relatively compact. Put
\[
 T_n(u)=
 \begin{cases}
 0,&u\in\Omega_n,\quad |J_n(u)-c|+r_n(u)\le\delta,\\
 n+|J_n(u)|+r_n(u),&u\in\Omega_n,\quad |J_n(u)-c|+r_n(u)>\delta,\\
 +\infty,&u\notin\Omega_n.
 \end{cases}
\]
Outside $S_\delta$, the image of a point with $T_n(u)\le R$ can
only occur at a level $n\le R$ and belongs to $S_{n,R}$. Hence
\[
 K_R=\bigcup_n j_n\{u\in U_n:T_n(u)\le R\}
 \subset S_\delta\cup\bigcup_{n\le R} S_{n,R}.
\]
This finite union is relatively compact by \eqref{fr:fixed-sublevels}
and the hypothesis on $S_\delta$. If $u_j\in\Omega_{n_j}$,
$J_{n_j}(u_j)\to c$
and $\Theta_{n_j}(u_j)\to0$, then $r_{n_j}(u_j)\to0$ and
$T_{n_j}(u_j)=0$ for all large $j$. Each remaining value is finite
because $u_j\in\Omega_{n_j}$. Thus $(T_n)$ is bounded along every
such sequence and is a common compactness control at $c$.
\end{proof}

\begin{thm}\label{fr:slow}%
\resultmark{Enlargement of the weights}%
Assume \eqref{fr:fixed-sublevels}. Then the following assertions are
equivalent.
\begin{enumerate}
\item[\rm (i)] Every sequence $u_j\in\Omega_{n_j}$ with
$n_j\to\infty$, bounded $J_{n_j}(u_j)$ and
$r_{n_j}(u_j)\to0$ has a subsequence whose images under $j_{n_j}$
converge strongly in $Z$.
\item[\rm (ii)] For every numerical sequence $D_n\ge1$ with
$D_n\to\infty$, there exists a family $(T_n)$ which is a common
compactness control on $\{\Omega_n\}$ at every $c\in\R$ for the
weights $\widetilde Q_n=D_n Q_n$. The family may depend on $(D_n)$.
\end{enumerate}
\end{thm}
\begin{proof}
Assume \textup{(i)}. For any specified $D_n$ take
\[
 T_n(u)=|J_n(u)|+D_n r_n(u)\qquad(u\in\Omega_n)
\]
and set $T_n=+\infty$ elsewhere.
Fix $R>0$ and take a sequence of points $j_{n_j}u_j\in K_R$
with $T_{n_j}(u_j)\le R$. Passing to a subsequence, we may assume
that $n_j$ is constant or tends to infinity. If $n_j=n$, then
$D_n\ge1$ implies $|J_n(u_j)|+r_n(u_j)\le R$. The images thus lie
in $S_{n,R}$, which is relatively compact by \eqref{fr:fixed-sublevels}.
If $n_j\to\infty$, then
\[
 |J_{n_j}(u_j)|\le R,\qquad
 r_{n_j}(u_j)\le R/D_{n_j}\longrightarrow0 ,
\]
so \textup{(i)} applies. This proves relative compactness of $K_R$.
The enlarged weights satisfy Definition~\ref{def:weight} with
the same $G_n$ and $\sigma_n$. Along any weighted PS sequence for
$\widetilde Q$ in the prescribed regions, the values converge and
$D_{n_j}r_{n_j}(u_j)\le\widetilde\Theta_{n_j}(u_j)\to0$.
Hence $(T_n)$ is bounded along the sequence, and the same family
works at every energy.

Conversely, assume \textup{(ii)} and take a sequence as in \textup{(i)}.
Since the values are bounded, we can pass to a subsequence, still
denoted by $(u_j)$, such that $J_{n_j}(u_j)\to c$ for some $c\in\R$,
the indices $n_j$ increase strictly and $r_{n_j}(u_j)\le j^{-2}$.
Set $D_n=1$ for $n<n_1$ and $D_n=j$ for $n_j\le n<n_{j+1}$.
Then $D_n\to\infty$ and
\[
 0\le\widetilde\Theta_{n_j}(u_j)
 \le 3D_{n_j}r_{n_j}(u_j)\le 3/j .
\]
The extracted sequence is a weighted PS sequence at $c$ for
$\widetilde Q$. The family supplied by \textup{(ii)} is bounded
along it and satisfies Definition~\ref{def:tame}. By
Lemma~\ref{lem:tame-subseq} the images of a further subsequence
converge strongly in $Z$.
\end{proof}

For numerical weights the distinction comes from the estimate for
$\mu_n$. Along a weighted PS sequence $Q_n\mu_n$ tends to zero.
On a sublevel of $|J_n|+Q_n\mu_n$ we have only a bound on $Q_n\mu_n$.
The next theorem determines how large $Q_n$ must be in each case.

\Needspace{11\baselineskip}
\begin{thm}\label{fr:endpoint}
\resultmark{Two thresholds for a numerical weight}
Let $a_n\ge1$ and suppose that the following conditions hold.
\begin{enumerate}[label=\textup{(\roman*)}]
\item For every sequence $u_j\in\Omega_{n_j}$ with $n_j\to\infty$,
bounded $J_{n_j}(u_j)$ and $a_{n_j}\mu_{n_j}(u_j)\to0$,
the sequence $(j_{n_j}u_j)$ has a strongly convergent subsequence in $Z$.
\item There exist $c\in\R$ and $b,t_0>0$ such that for every
fixed $t\in(0,t_0)$ one can choose $u_n(t)\in\Omega_n$ for all
sufficiently large $n$ with
\[
 J_n(u_n(t))\to c,\qquad a_n\mu_n(u_n(t))\le bt .
\]
For each such $t$ the sequence $(j_nu_n(t))_n$ has no convergent
subsequence in $Z$.
\end{enumerate}
Let $Q_n$ be numerical weights satisfying Definition~\ref{def:weight}
on $\Omega_n$. At the energy $c$ in \textup{(ii)} the following
assertions hold.
\begin{enumerate}
\item[\rm (a)] The finite covering condition for $F_m(c;\Omega)$
holds if and only if
\[
 \liminf_{n\to\infty}\frac{Q_n}{a_n}>0 .
\]
Equivalently, this inequality is necessary and sufficient for every
weighted PS sequence at $c$ in the regions $\Omega_n$ to have a
subsequence whose images converge strongly in $Z$.
\item[\rm (b)] If there exists a common compactness control at $c$
on $\{\Omega_n\}$, then
\[
 \frac{Q_n}{a_n}\longrightarrow\infty .
\]
Under \eqref{fr:fixed-sublevels} this condition is also sufficient.
\end{enumerate}
Both sufficient conditions apply at every energy. In \textup{(b)}
one can choose a single family that works at all energies.
\end{thm}
\begin{proof}
\textup{(a)} Suppose that $Q_n\ge\eta a_n$ for some $\eta>0$ and
all sufficiently large $n$. For a weighted PS sequence at any energy
in the prescribed regions, the values are bounded and
\[
 a_{n_j}\mu_{n_j}(u_j)\le \eta^{-1}Q_{n_j}\mu_{n_j}(u_j)
 \le \eta^{-1}\Theta_{n_j}(u_j)\longrightarrow0 .
\]
Hypothesis \textup{(i)} yields a subsequence whose images converge
strongly in $Z$. Since this holds for every such sequence,
Theorem~\ref{thm:weighted-PS-compactness}\textup{(i)} yields the
finite coverings. Neither a bound on auxiliary functions nor
relative compactness at fixed levels enters this argument.

If $\liminf_{n\to\infty}Q_n/a_n=0$, choose strictly increasing $n_j$ with
$Q_{n_j}/a_{n_j}\to0$. Fix $t\in(0,t_0)$ and take the points
of \textup{(ii)} at these levels. Then $J_{n_j}(u_{n_j}(t))\to c$ and
\[
 \Theta_{n_j}(u_{n_j}(t))
 \le 3Q_{n_j}\mu_{n_j}(u_{n_j}(t))
 \le 3bt\,\frac{Q_{n_j}}{a_{n_j}}\longrightarrow0 .
\]
This is a weighted PS sequence at $c$ whose images have no
convergent subsequence by \textup{(ii)}. The finite covering
condition therefore fails.

\textup{(b)} Suppose first that $Q_n/a_n$ does not tend to
infinity. Choose $M>0$ and strictly increasing indices $n_j$ such
that $Q_{n_j}/a_{n_j}\le M$. We show that no $F_m(c;\Omega)$ is
relatively compact. Fix $m$ and choose $0<t<t_0$ so small that
$Mbt<1/(6m)$. By \textup{(ii)}, for all sufficiently large $j$,
\[
 \begin{aligned}
 |J_{n_j}(u_{n_j}(t))-c|+r_{n_j}(u_{n_j}(t))
 &\le |J_{n_j}(u_{n_j}(t))-c|+Mbt\\
 &<\frac{1}{3m}.
 \end{aligned}
\]
Taking $n_j\ge3m$, we obtain
$j_{n_j}u_{n_j}(t)\in F_{3m}^r(c;\Omega)\subset F_m(c;\Omega)$.
These points have no convergent subsequence by \textup{(ii)}.
On the other hand, a common compactness control at $c$ would place
some $F_m(c;\Omega)$ in a relatively compact sublevel set, as shown
after Definition~\ref{def:local-PSQ}. This proves necessity without
any compactness assumption at a fixed level.

Conversely, assume \eqref{fr:fixed-sublevels} and $Q_n/a_n\to\infty$.
Set
\[
 T_n(u)=|J_n(u)|+Q_n\mu_n(u)\quad (u\in\Omega_n),
 \qquad T_n(u)=+\infty\quad (u\in U_n\setminus\Omega_n).
\]
Along every weighted PS sequence at any energy $\ell$ in these
regions, $T_{n_j}(u_j)\to|\ell|$, since
$Q_{n_j}\mu_{n_j}(u_j)\le\Theta_{n_j}(u_j)\to0$.
To verify Definition~\ref{def:tame}, fix $R>0$ and take any sequence
$j_{n_j}u_j$ with $T_{n_j}(u_j)\le R$. If $n_j=n$ for infinitely
many $j$, the corresponding images belong to $S_{n,R}$ and admit
a convergent subsequence by \eqref{fr:fixed-sublevels}.
Otherwise $n_j\to\infty$ and
\[
 |J_{n_j}(u_j)|\le R,\qquad
 a_{n_j}\mu_{n_j}(u_j)\le R\,\frac{a_{n_j}}{Q_{n_j}}\longrightarrow0 .
\]
By \textup{(i)} the images again have a convergent subsequence.
Thus $K_R$ is relatively compact in $Z$.
\end{proof}

For numerical weights as in Theorem~\ref{fr:endpoint}, suppose
that its hypotheses \textup{(i)} and \textup{(ii)} hold and that
$\liminf_{n\to\infty}Q_n/a_n>0$ but $Q_n/a_n$ does not tend to
infinity. For each $\varepsilon>0$, some $F_m(c;\Omega)$ admits a
finite cover by $\varepsilon$-balls, although no single $F_m(c;\Omega)$
is relatively compact. Thus the local weighted condition holds with
$T_n\equiv0$, while no common compactness control exists at $c$.

Increasing the weights preserves the finite covering condition
(Remark~\ref{rem:cerami-weight}). In
Lemma~\ref{lem:topological-multiplicity-contradiction}, however,
$g_n\le\varepsilon_n$ and $Q_n\varepsilon_n\to0$ together require
$Q_ng_n\to0$ when $M_n=Q_n$. This limits how fast the weights can grow.

\Needspace{9\baselineskip}
\begin{cor}\label{fr:weight-gap}%
\resultmark{Choice of weights for coalescing minimax values}%
Assume \textup{(i)} and \textup{(ii)} of Theorem~\ref{fr:endpoint}
on the fixed regions $\Omega_n\subset C_n$. Write $s_n$ for the
scale $a_n$ and $c$ for the energy in \textup{(ii)}.
For the given $G_n$ and $\sigma_n$, fix $\kappa_n\ge1$ with
$\sigma_n\le\kappa_n\mu_n$ on $\Omega_n$ and set
\[
 L_n=1+\kappa_n+\sup_{u\in\Omega_n}
          \|G_n(u)\|_{L(X_n^*,X_{n+1})}
 \qquad(\Omega_n\ne\varnothing).
\]
Set $L_n=1$ if $\Omega_n=\varnothing$. Assume $L_n<\infty$ for all
$n$ and fix $g_n\ge0$ independently of the weights.

Consider numerical weights satisfying Definition~\ref{def:weight}
on $\Omega_n$ with these $\kappa_n$. Such weights can be chosen to
satisfy both the finite covering condition at $c$ on $\{\Omega_n\}$
and $Q_ng_n\to0$ if and only if
\begin{equation}\label{fr:gap-criterion}
 g_n\max\{L_n,s_n\}\longrightarrow0 .
\end{equation}
The same criterion holds if we also require $Q_n/s_n\to\infty$.
If the sets
\[
 j_n\{u\in\Omega_n:|J_n(u)|+\mu_n(u)\le R\}
\]
are relatively compact in $Z$ for each fixed $n$ and $R>0$, we may
replace the finite covering condition by the existence of a common
compactness control at $c$.
\end{cor}

\begin{proof}
For the prescribed $\kappa_n$, the control conditions reduce to
$Q_n\ge L_n$ by \eqref{eq:weight-control}. By
Theorem~\ref{fr:endpoint}\textup{(a)}, finite coverings at $c$ are
equivalent to $Q_n\ge\eta s_n$ for some $\eta>0$ and all large $n$.
Thus $g_n\max\{L_n,s_n\}\le\max\{1,\eta^{-1}\}Q_ng_n$ eventually,
which proves necessity. Conversely, under \eqref{fr:gap-criterion}
we may take $Q_n=\max\{L_n,s_n\}$.

For any numerical weights $Q_n$ satisfying these bounds and
$Q_ng_n\to0$, set
\[
 x_n=Q_ng_n,\qquad D_n=1+\frac{1}{\sqrt{x_n+1/n}},\qquad
 \widetilde Q_n=D_nQ_n .
\]
Since $x_n\to0$, we have $D_n\to\infty$, even if some gaps vanish.
For all large $n$,
\[
 \frac{\widetilde Q_n}{s_n}\ge\eta D_n\to\infty,\qquad
 0\le\widetilde Q_ng_n
 =x_n+\frac{x_n}{\sqrt{x_n+1/n}}\le x_n+\sqrt{x_n}\to0 .
\]
The enlarged weights still satisfy the control and covering conditions.
Under the additional hypothesis, \eqref{fr:fixed-sublevels} holds
for $\widetilde Q_n$ since $\widetilde Q_n\ge1$.
Theorem~\ref{fr:endpoint}\textup{(b)} then yields a common compactness
control. Conversely, any such control implies finite coverings at $c$.
\end{proof}

Thus the two thresholds differ for prescribed weights. When the
weights may be chosen, the stronger growth condition requires no
faster decay of the minimax gaps.

For the minimax values in Lemma~\ref{lem:topological-multiplicity-contradiction},
assume
$b_{k,n},b_{k+r,n}\to c$ and $g_n=b_{k+r,n}-b_{k,n}$. Suppose that
$J_n^{-1}([c-b,c+b])\subset\Omega_n$ for some $b>0$ and all large
$n$. For either choice of weights in Corollary~\ref{fr:weight-gap},
Proposition~\ref{prop:fixed-band-level-gap} with $\widehat M_n=Q_n$
yields $\varepsilon_n\ge g_n$ with $Q_n\varepsilon_n\to0$.
For all large $m$, $n\ge m$ and $|J_n(u)-c|\le1/m<b$ imply
$u\in\Omega_n$. Hence $F_m(c;C)=F_m(c;\Omega)$ for all such $m$.
Since the sets decrease with $m$, the finite coverings at each
radius hold globally.
To apply Lemma~\ref{lem:topological-multiplicity-contradiction}
we also need the bound in
Definition~\ref{def:PSQ}\textup{(ii)} on $C_n$, weak compatibility
for the same auxiliary functions and the hypotheses on the index,
the admissible class and the deformations.

\subsection{Selecting points by comparing action values}\label{osc:section}
Suppose we can evaluate the action at finitely many points but do not know its derivative at those points.
With a bound on the Hessian, we can estimate the derivative norm by comparing nearby values of the action. The homotopy below ensures that the differences of the sampled values can be used to locate an almost critical point in the interior.

Let $C_n$ be a compact connected set with nonempty boundary
in a finite-dimensional normed space $X_n$. Denote the closed
unit ball by $B_n^1$. For $0\le t\le1$ let $J_{n,t}$ depend
continuously on $t$ in $C^2$ on a neighborhood of $C_n+h_nB_n^1$,
where $h_n>0$. Put $J_n=J_{n,1}$. Since $C_n+h_nB_n^1$ is compact
and $J_n''$ is continuous, we may shrink the neighborhood and
choose $\mathfrak B_n\ge1$ bounding $\|J_n''\|$ there. Write
$\delta_n=\mathfrak B_nh_n$ and define
\begin{equation}\label{osc:def}
 \Delta_{n,t}(v)=
 \max_{\|w\|_n\le1}
 \frac{|J_{n,t}(v+h_n w)-J_{n,t}(v)|}{h_n},
 \qquad v\in C_n .
\end{equation}

\Needspace{7\baselineskip}
\begin{thm}\label{osc:thm}%
\resultmark{Selecting points by comparing action values}%
Suppose the following conditions hold on each sufficiently large
level.
\begin{enumerate}
\item[\rm (i)] $J_{n,0}$ has a critical point in $C_n$.
\item[\rm (ii)] $\|J_{n,t}'(v)\|>8\delta_n$ for every
$v\in\partial C_n$ and every $t$.
\item[\rm (iii)] For each $t\in[0,1]$ and each $v\in C_n$ with
$\|J_{n,t}'(v)\|=3\delta_n$,
there is a $z\in X_n$ with $\|z\|_n\le1$ and
\begin{equation}\label{osc:dir}
 \|J_{n,t}''(v)[z,\,\cdot\,]+J_{n,t}'(v)\|
 \le \tfrac14\|J_{n,t}'(v)\| .
\end{equation}
\end{enumerate}
For every sufficiently large $n$ one can select $v_n$ independently
by the rule
\begin{equation}\label{osc:rule}
 v_n\in C_n,\qquad
 4\delta_n\le\Delta_{n,1}(v_n)\le6\delta_n .
\end{equation}
Given the above neighborhood and Hessian bound, finitely many
sampled values of $J_n$ on $C_n+h_nB_n^1$ with absolute error at
most $h_n\delta_n/16$ per value suffice for this selection.
Every such point satisfies
\begin{equation}\label{osc:rate}
 3\delta_n\le\mu_n(v_n)\le7\delta_n .
\end{equation}
If Assumption~\ref{ass:structure-abstract-weighted-regions} and the bounds of Definition~\ref{def:weight}
hold on $C_n$ and $\delta_n\sup_{C_n}Q_n\to0$, then $\Theta_n(v_n)\to0$.
Suppose in addition that Assumption~\ref{ass:limit-framework} holds,
that $(J_n(v_n))$ is bounded and that the condition of
Definition~\ref{def:local-PSQ} holds with $\Omega_n=C_n$ at every
subsequential limit of $(J_n(v_n))$. Then a subsequence of
$(j_nv_n)$ converges strongly in $Z$ to a limiting critical point.
\end{thm}
\begin{proof}
Fix a sufficiently large $n$ and write $J_t=J_{n,t}$. Put $J=J_1$, $C=C_n$,
$B=\mathfrak B_n$, $h=h_n$ and $\delta=Bh$.

\step{1}{An estimate on the minimum of the derivative norm}
Let
\[
 a(t)=\min_{v\in C}\|J_t'(v)\|,\qquad
 |a(t)-a(s)|\le\max_{v\in C}\|J_t'(v)-J_s'(v)\| .
\]
Thus $a$ is continuous and $a(0)=0$ by \textup{(i)}.
By \textup{(ii)} at $t=0$, the critical point in \textup{(i)}
lies in $\operatorname{int}C$.
If $a(t)=3\delta$, condition \textup{(ii)} places every minimizer $v$ in
$\operatorname{int}C$. Fix such a $v$ and choose $z$ by \textup{(iii)}. As
$\lambda\downarrow0$, $v+\lambda z\in C$ and
\begin{align*}
 \|J_t'(v+\lambda z)\|
 &\le(1-\lambda)\|J_t'(v)\|
   +\lambda\|J_t''(v)[z,\cdot]+J_t'(v)\|+o(\lambda)\\
 &\le (1-3\lambda/4)a(t)+o(\lambda)<a(t).
\end{align*}
This contradicts the definition of $a(t)$. Consequently
$\max_{0\le t\le1}a(t)<3\delta$ by continuity.

\step{2}{Selection by action values}
Write $\mu(v)=\|J'(v)\|$ and $\Delta(v)=\Delta_{n,1}(v)$.
For $\|w\|\le1$ put $D_h(v,w)=[J(v+hw)-J(v)]/h$. Then
\begin{align*}
 |D_h(v,w)-J'(v)[w]|
 &=\left|h\int_0^1(1-s)J''(v+shw)[w,w]\,ds\right|\le\delta/2,\\
 \|D_vD_h(v,w)\|
 &=\left\|\int_0^1J''(v+shw)[w,\cdot]\,ds\right\|\le B .
\end{align*}
It follows that
\begin{equation}\label{osc:taylor}
 |\Delta(v)-\mu(v)|\le\delta/2 .
\end{equation}
Let $E\subset B_n^1$ be a finite $1/16$-net of the unit ball and set $F(v)=\max_{w\in E}|D_h(v,w)|$.
Choose a unit vector at which $J'(v)$ attains its dual norm and approximate it by a point of $E$ within $1/16$. By the Taylor estimate,
\[
 \tfrac{15}{16}\mu(v)-\delta/2
 \le F(v)\le\Delta(v)\le \mu(v)+\delta/2 .
\]
By Step~1 and \textup{(ii)},
$\min_C F<7\delta/2$ and $\min_{\partial C}F>7\delta$.
As $C$ is connected, $F(v_*)=5\delta$ for some $v_*\in C$.

\step{3}{A finite choice of the center}
Choose $r>0$ such that the estimate on $J''$ holds throughout the
closed $r$-neighborhood of $C+hB_n^1$. Let $V\subset C$ be a finite
net of mesh at most $\min\{r,h/4\}$. If $C$ is convex, the mesh
$h/4$ suffices. Sample $J$ on $V\cup\{v+hw:v\in V,\ w\in E\}$.
Suppose that at each of these points
\[
 |\widetilde J(u)-J(u)|\le e,\qquad e\le h\delta/16.
\]
Form $\widetilde F$ with these values in place of $J$ and take
$\widehat v\in\arg\min_{v\in V}|\widetilde F(v)-5\delta|$.
Choose $v^0\in V$ nearest to $v_*$ and put
$v_s=(1-s)v_*+sv^0$. If the mesh is at most $r$, then
$\|v_s+\tau hw-(v_*+\tau hw)\|\le r$ for $0\le s,\tau\le1$ and $w\in E$.
If $C$ is convex, $v_s+\tau hw$ belongs to $C+hB_n^1$ whatever the mesh.
Thus $\|D_vD_h(v_s,w)\|\le B$ along the segment, even if it leaves $C$.
Integrating in $s$, taking the maximum over $E$ and accounting for the sampling errors, we obtain
\begin{align*}
 |F(v^0)-F(v_*)|&\le B\|v^0-v_*\|\le\delta/4,\\
 |\widetilde F(v)-F(v)|&\le 2e/h\qquad(v\in V),\\
 |F(\widehat v)-5\delta|&\le
 2e/h+|\widetilde F(v^0)-5\delta|\le\delta/4+4e/h\le\delta/2 .
\end{align*}
Thus $\mu(\widehat v)\le(16/15)6\delta=32\delta/5$. If
$\|w-w'\|\le1/16$ and both vectors belong to the unit ball, then
\[
 |D_h(\widehat v,w)-D_h(\widehat v,w')|
 \le(\mu(\widehat v)+Bh)/16 .
\]
It follows that
\begin{align*}
 4\delta<F(\widehat v)\le\Delta(\widehat v)
 &\le F(\widehat v)+(\mu(\widehat v)+\delta)/16\\
 &\le (11/2+37/80)\delta<6\delta.
\end{align*}
This proves \eqref{osc:rule}. For every point satisfying this rule,
\eqref{osc:rate} follows from \eqref{osc:taylor}. By \textup{(ii)}
such a point lies in $\operatorname{int}C$.

\step{4}{The weighted Palais--Smale sequence}
Assume now that Assumption~\ref{ass:structure-abstract-weighted-regions}
holds, that the bounds of Definition~\ref{def:weight} hold on $C_n$
and that $\delta_n\sup_{C_n}Q_n\to0$. By Lemma~\ref{lem:weight-controls-all},
\[
 0\le\Theta_n(v_n)\le3Q_n(v_n)\mu_n(v_n)
       \le21\delta_n\sup_{C_n}Q_n\longrightarrow0.
\]
Under the remaining hypotheses, the values $J_n(v_n)$ are bounded.
Choose $n_j\to\infty$ with $J_{n_j}(v_{n_j})\to c$.
Then $(v_{n_j})$ is a weighted PS sequence at $c$ in $C_{n_j}$.
Since the weighted condition holds at $c$ with $\Omega_n=C_n$,
Theorem~\ref{thm:weighted-PS-compactness}\textup{(i)} yields a further
subsequence whose images converge strongly in $Z$ to a limiting
critical point.
\end{proof}

\subsection{Selection on a natural constraint}\label{sec:natural}
In minimization on a constraint, one controls the derivative only along tangent vectors. To apply the weighted condition on the full space, we must also account for the norm of the projection onto the tangent space.

Suppose Assumption~\ref{ass:structure-abstract-weighted-regions} holds, each $X_n$ is a Hilbert space
and the bounds in Definition~\ref{def:weight} hold on the indicated regions.
For a $C^1$ submanifold $\mathcal M_n\subset U_n$ write
\[
 \|d(J_n|_{\mathcal M_n})(u)\|
 =\sup_{\substack{w\in T_u\mathcal M_n\\\|w\|_n\le1}}|J_n'(u)[w]|.
\]

\begin{thm}\label{ne:reg}%
\resultmark{Selection on a natural constraint}%
Let the level spaces be finite-dimensional and let $V_n\subset U_n$
be open. Let $\Phi_n:V_n\to F_n$ be $C^1$, with $F_n$ a finite-dimensional
Hilbert space, and let $\mathcal M_n=\Phi_n^{-1}(0)$ be nonempty.
At every $u\in\mathcal M_n$ suppose that a linear map
$R_n(u):F_n\to X_n$ satisfies
\[
 J_n'(u)R_n(u)=0,\qquad
 D\Phi_n(u) R_n(u)\ \text{is invertible}.
\]
Write
\[
 \beta_n(u)=\left\| I-R_n(u)(D\Phi_n(u)R_n(u))^{-1}D\Phi_n(u)\right\|.
\]
Let $\ell_n=\inf_{\mathcal M_n}J_n$ be finite with $\ell_n\to c$.
For some $d_n>0$ suppose the set
$L_n=\{u\in\mathcal M_n:J_n(u)\le\ell_n+d_n\}$ is complete in
the level norm, contained in $C_n$, and satisfies
\[
 M_n=\sup_{u\in L_n} Q_n(u) \beta_n(u)<\infty .
\]
Assume the control inequalities above on $L_n$. There exist
$u_n\in L_n$ with $J_n(u_n)\to c$ and $\Theta_n(u_n)\to0$.
Under Assumption~\ref{ass:limit-framework} and the local weighted condition
$(\PS)_c^Q(\{L_n\})$ of Definition~\ref{def:local-PSQ}, a subsequence
of $(j_nu_n)$ converges strongly in $Z$ to a limiting critical point.
If values are compatible, its value is $c$. The point is nonzero
if $0\notin U_\infty$, or if values are compatible,
$0\in D_{\mathrm{val}}$ and $J_\infty(0)\ne c$.
\end{thm}
\begin{proof}
\step{1}{The full derivative}
At $u\in\mathcal M_n$ we have
\[
 D\Phi_n(u)\bigl[R_n(u)(D\Phi_n(u)R_n(u))^{-1}\bigr]=I_{F_n}.
\]
Thus $D\Phi_n(u)$ is onto. By the implicit function theorem,
$\mathcal M_n$ is a $C^1$ submanifold near $u$ with tangent space
$\ker D\Phi_n(u)$.
Suppressing $u$, put $\mathscr P=I-R_n(D\Phi_nR_n)^{-1}D\Phi_n$.
Then
\[
 D\Phi_n\mathscr P=0,\qquad
 \mathscr P|_{\ker D\Phi_n}=I,\qquad J_n'(I-\mathscr P)=0.
\]
For $\|w\|_n\le1$ we have
\[
 |J_n'(u)[w]|=|J_n'(u)[\mathscr Pw]|
 \le \beta_n(u)\|d(J_n|_{\mathcal M_n})(u)\|.
\]
Taking the supremum over these vectors yields
\begin{equation}\label{ne:transport}
 \mu_n(u)\le \beta_n(u)\,\|d(J_n|_{\mathcal M_n})(u)\| .
\end{equation}
In particular, every constrained critical point is a critical point of $J_n$ on $U_n$.

\step{2}{Selection}
If $C_n\subset V_n$, completeness of $L_n$ follows from its
inclusion in $C_n$. Indeed, $L_n$ is relatively closed in $V_n$
by continuity of $\Phi_n$ and $J_n$. Every limit in $X_n$ of
points of $L_n$ belongs to the closed set $C_n$, hence to $V_n$
and therefore to $L_n$. In general we use the stated completeness
of $L_n$.
Choose
$0<\epsilon_n\le1/(n(1+M_n))$ with $\epsilon_n^2<d_n$.
The infimum of $J_n$ on the complete metric space $L_n$ is $\ell_n$. Starting from a point of $L_n$ with value at most $\ell_n+\epsilon_n^2$, we apply
Ekeland's variational principle \cite{Ekeland} to obtain $u_n\in L_n$
with $J_n(u_n)\le\ell_n+\epsilon_n^2$ and
\[
 J_n(v)\ge J_n(u_n)-\epsilon_n\|v-u_n\|_n\qquad(v\in L_n).
\]
For $w\in T_{u_n}\mathcal M_n$ choose a $C^1$ curve $\zeta$ in
$\mathcal M_n$ with $\zeta(0)=u_n$, $\zeta'(0)=w$. Since
$J_n(u_n)<\ell_n+d_n$, we have $\zeta(t)\in L_n$ for
small $|t|$. Substituting $v=\zeta(t)$ and letting $t\to0^\pm$ yields
\[
 |J_n'(u_n)[w]|\le\epsilon_n\|w\|_n.
\]
Hence the constrained derivative has norm at most $\epsilon_n$. By \eqref{ne:transport} and Lemma~\ref{lem:weight-controls-all},
\[
 \Theta_n(u_n)\le3Q_n(u_n)\beta_n(u_n)\epsilon_n\le3/n .
\]
Since $\ell_n\le J_n(u_n)\le\ell_n+\epsilon_n^2$ and $\ell_n\to c$,
the points $u_n\in L_n$ form a weighted PS sequence at $c$.
Under $(\PS)_c^Q(\{L_n\})$ and Assumption~\ref{ass:limit-framework},
Theorem~\ref{thm:weighted-PS-compactness}\textup{(i)} yields a
subsequence whose images converge in $Z$ to a limiting critical
point in $U_\infty$. When the values are compatible its energy is
$c$. Either of the stated conditions for nontriviality therefore
excludes zero.
\end{proof}

On a finite-dimensional Hilbert level $X_n=X_n^+\oplus X_n^-$, let $J_n\in C^2(U_n,\R)$. The generalized
Nehari--Pankov equations \cite{SzulkinWeth2009} are
\begin{equation}\label{ne:condition}
 u^+\ne0,\qquad J_n'(u)[u]=0,\qquad J_n'(u)|_{X_n^-}=0 .
\end{equation}
Take $V_n=\{u\in U_n:u^+\ne0\}$ in Theorem~\ref{ne:reg}.
Denote by $P_n^-$ the orthogonal
projection onto $X_n^-$ and put
\[
 \Phi_n(u)=\big(J_n'(u)[u],P_n^-\nabla_n J_n(u)\big),\qquad
 R_n(u)(a,h)=au+h,\quad (a,h)\in\R\oplus X_n^- .
\]
Here we take the splitting to be orthogonal. On $\Phi_n^{-1}(0)$,
$J_n'(u)[au+h]=0$. Hence for $(a,h),(b,k)\in\R\oplus X_n^-$,
\[
 \begin{aligned}
 \left\langle D\Phi_n(u)R_n(u)(a,h),(b,k)\right\rangle
 &=J_n''(u)[au+h,bu+k]+bJ_n'(u)[au+h]\\
 &=J_n''(u)[au+h,bu+k].
 \end{aligned}
\]
Since $u^+\ne0$, $R_n(u)$ identifies $\R\oplus X_n^-$ with
$\R u\oplus X_n^-$. Negative definiteness on this
space suffices for invertibility of $D\Phi_n(u)R_n(u)$. The norm of the resulting projection determines
the factor $\beta_n(u)$ in \eqref{ne:transport}.
As the spaces of test vectors increase, the solution sets of \eqref{ne:condition} need not be nested.
To conclude that the limit has least energy, one would also need to compare
the limit of the infima with the energy of every competing limiting critical point.

\begingroup
\providecommand{\co}{\operatorname{co}}
\providecommand{\dist}{\operatorname{dist}}
\providecommand{\abs}[1]{\lvert#1\rvert}
\providecommand{\norm}[1]{\lVert#1\rVert}
\subsection{Several maximizers on a fiber}\label{nfib:sec:several}
At a degenerate maximum on a Nehari fiber, $D\Phi_n(u)R_n(u)$ may be singular,
so we cannot rely on the projection in \eqref{ne:transport}. There is a second difficulty.
If the maximum of $f(a,y)$ in $y$ is attained at several points, the reduced functional
need not be differentiable. In the generalized Nehari problem studied by
de Paiva, Kryszewski and Szulkin~\cite{DePaivaEtAl2017}, the maximizers can form a
line segment and the reduced functional is locally Lipschitz.
In general, a convex combination of the base derivatives at several maximizers
can be small even when no individual derivative is small. We therefore seek to pass from
\[
 \sum_i\theta_i D_a f(a,y_i)\simeq0,\qquad
 f(a,y_i)\simeq\max_z f(a,z)
\]
to bounds on \emph{both} $D_a f$ and $D_y f$ at a single point near the maximum.
Theorem~\ref{nfib:thm:lift} estimates these derivatives in terms of the error in the concavity inequality. Theorem~\ref{nfib:thm:transfer}
accounts for the additional factor introduced by polar coordinates on the positive subspace.

All spaces in this subsection are finite-dimensional real Hilbert spaces,
with gradients identified by the given inner products. Let $A,Y$ be such
spaces, $O\subset A$ open, and $K\subset Y$ compact and convex with
nonempty interior. Assume $f$ is $C^1$ on a neighborhood of $O\times K$.
Use the notation
\begin{align*}
 \Psi(a)&=\max_{y\in K}f(a,y),&
 M_\eta(a)&=\{y\in K:f(a,y)\ge\Psi(a)-\eta\},\\
 \mathcal G_\eta(a)&=\co\{D_a f(a,y):y\in M_\eta(a)\},&
 m_\eta(a)&=\dist(0,\mathcal G_\eta(a))
\end{align*}
for $\eta\ge0$. In particular $M_0$ is the set of exact maximizers.
For a locally Lipschitz function the Clarke directional derivative
\cite{Clarke1981} is
$\Psi^\circ(a;h)=\limsup_{b\to a,\ t\downarrow0}
(\Psi(b+th)-\Psi(b))/t$. The Clarke subdifferential consists of the
linear forms dominated by this function of $h$.

We prove Danskin's directional derivative formula \cite{Danskin1966} in this setting and identify the Clarke subdifferential.
\begin{lem}\label{nfib:lem:danskin}
The function $\Psi$ is locally Lipschitz and
\[
 \Psi'(a;h)=\Psi^\circ(a;h)=
 \max_{y\in M_0(a)}D_a f(a,y)[h],
 \qquad \partial^C\Psi(a)=\mathcal G_0(a).
\]
Here the ordinary directional derivative is one-sided.
\end{lem}
\begin{proof}
On the product of a closed ball in $O$ with $K$, fix $B$ such that $\norm{D_a f}\le B$. Taking maxima in $y$ in the inequality $f(a,y)\le f(b,y)+B\norm{a-b}$ and interchanging $a$ and $b$, we find
$|\Psi(a)-\Psi(b)|\le B\norm{a-b}$.
Fix $h$ and $y\in M_0(a)$. For $t>0$ small,
\[
 \frac{\Psi(a+th)-\Psi(a)}t\ge
 \frac{f(a+th,y)-f(a,y)}t\longrightarrow D_af(a,y)[h].
\]
For the reverse bound, take $b_j\to a$, $t_j\downarrow0$ and
$y_j\in M_0(b_j+t_jh)$. Pass to a subsequence realizing the upper limit of the difference quotients for $\Psi$. By compactness of $K$ and continuity of $f$ and $\Psi$,
we may further assume $y_j\to\bar y\in M_0(a)$.
Thus
\[
 \frac{\Psi(b_j+t_jh)-\Psi(b_j)}{t_j}
 \le\int_0^1 D_af(b_j+s t_jh,y_j)[h]\dd s
 \longrightarrow D_af(a,\bar y)[h].
\]
The lower bound holds for every maximizer, and the upper bound holds along arbitrary sequences $b_j\to a$, $t_j\downarrow0$. Hence the one-sided and Clarke directional derivatives both equal the stated maximum.
This maximum is the support function of the compact convex set
$\mathcal G_0(a)$. By separation, a linear form is dominated by this
support function exactly when it belongs to $\mathcal G_0(a)$.
The formula for $\partial^C\Psi(a)$ follows from its definition.
\end{proof}

Fix $a_0\in O$ and $R>0$ with $\overline B_R(a_0)\subset O$.
We call $\delta\ge0$ a Jensen deficit on this ball if
\begin{equation}\label{nfib:eq:jensen}
 f\left(a,\sum_i\theta_i y_i\right)\ge
       \sum_i\theta_i f(a,y_i)-\delta
\end{equation}
for each $a$ in the ball and every finite probability vector
$(\theta_i)$ on points of $K$. In fact we will use this only for
$y_i\in M_\eta(a_0)$, including the interior point specified below.
We require the inequality for those \emph{same} points as $a$ varies.

\begin{prop}\label{nfib:prop:exact}
Suppose $\delta=0$ in \eqref{nfib:eq:jensen} and $M_0(a_0)$ contains an
interior point of $K$. Then
\[
 \{D_a f(a_0,y):y\in M_0(a_0)\}=\partial^C\Psi(a_0),
 \qquad D_y f(a_0,y)=0\quad (y\in M_0(a_0)).
\]
Consequently the least full gradient norm on this fiber of maximizers
equals $m_0(a_0)$.
\end{prop}
\begin{proof}
A convex combination of maximizers is a maximizer. The difference
of the two sides of \eqref{nfib:eq:jensen} for such a combination is
nonnegative near $a_0$ and vanishes at $a_0$. Its derivative there is
zero, so the base derivative is affine on $M_0(a_0)$.
Its image is therefore convex, and the first assertion follows from Lemma~\ref{nfib:lem:danskin}. Fix an interior maximizer $y_*$ and any $y\in M_0(a_0)$.
For $0<t\le1$ the point $(1-t)y+ty_*$ is an interior maximizer,
so the fiber derivative vanishes there. Letting $t\downarrow0$ proves the second assertion by continuity.
The full gradient norm thus equals the base gradient norm at every maximizer, and its minimum is $m_0(a_0)$.
\end{proof}

Let $0<\alpha\le1$. For the quantitative statement assume
\begin{align}
 \norm{D_a f(a,y)-D_a f(b,y)}&\le L_a\norm{a-b}^{\alpha},
       \label{nfib:eq:basehold}\\
 \norm{D_y f(a_0,y)-D_y f(a_0,z)}&\le L_y\norm{y-z}^{\alpha}
       \label{nfib:eq:fibhold}
\end{align}
on the indicated ball and $K$, with $L_a,L_y>0$. No estimate of
mixed derivatives is used.

For $\eta>0$, the set $M_\eta(a_0)$ always contains an interior
point of $K$. Indeed, take a maximizer $y_0$ of $f(a_0,\cdot)$
on $K$ and a closed ball $\overline B_{\rho_0}(z)\subset K$
with $\rho_0>0$. By convexity,
\[
 y_s=(1-s)y_0+sz,\qquad
 \overline B_{s\rho_0}(y_s)=(1-s)y_0+s\overline B_{\rho_0}(z)
 \subset K\qquad(0<s\le1).
\]
Since $f(a_0,y_s)\to\Psi(a_0)$ as $s\downarrow0$, we may take
$y_*=y_s\in M_\eta(a_0)$ for small $s>0$. The radius of the
ball and the size of the base derivative at $y_*$ both enter the
estimates below.

\begin{thm}\label{nfib:thm:lift}
\resultmark{Simultaneous derivative estimates near a fiber maximum}
Suppose \eqref{nfib:eq:jensen}--\eqref{nfib:eq:fibhold} hold. Let
$y_*\in M_\eta(a_0)$ satisfy
$\overline B_\rho(y_*)\subset K$ with $\rho>0$ and
$\norm{D_a f(a_0,y_*)}\le G$. Take a convex combination
$p=\sum_i\theta_iD_a f(a_0,y_i)$ with $y_i\in M_\eta(a_0)$.
Set $E=\eta+\delta>0$. For any $0<r\le R$ and $0<q\le\rho$
there is $y\in K$ with $\overline B_q(y)\subset K$ such that
\begin{align}
 0\le \Psi(a_0)-f(a_0,y)&\le E, \label{nfib:eq:energy}\\
 \norm{D_a f(a_0,y)}
 &\le \norm p+\frac{Gq}{\rho}+\frac{E}{r}
                +\frac{2L_a}{1+\alpha}r^\alpha,\label{nfib:eq:base}\\
 \norm{D_y f(a_0,y)}
 &\le \frac{E}{q}+\frac{L_y}{1+\alpha}q^\alpha.\label{nfib:eq:fiber}
\end{align}
In particular we may take $\norm p=m_\eta(a_0)$. If
$r=(E/L_a)^{1/(1+\alpha)}$ and
$q=(E/L_y)^{1/(1+\alpha)}$ are admissible, the error in the
full gradient norm above $\norm p$ is at most
\begin{equation}\label{nfib:eq:rate}
 \big(3L_a^{1/(1+\alpha)}+2L_y^{1/(1+\alpha)}\big)E^{\alpha/(1+\alpha)}
   +\frac G\rho (E/L_y)^{1/(1+\alpha)}.
\end{equation}
\end{thm}
\begin{proof}
\step{1}{The point in the fiber}
Put $\lambda=q/\rho$ and
$y=(1-\lambda)\sum_i\theta_i y_i+\lambda y_*$.
For $\norm w\le q$, convexity yields
\[
 y+w=(1-\lambda)\sum_i\theta_i y_i+\lambda(y_*+w/\lambda)
 \in K,\qquad \norm{w/\lambda}\le\rho.
\]
Write $y=\sum_i\sigma_i z_i$ for the combination including $y_*$.
By \eqref{nfib:eq:jensen},
\[
 \Psi(a_0)\ge f(a_0,y)\ge
 \sum_i\sigma_i f(a_0,z_i)-\delta\ge\Psi(a_0)-E .
\]

\step{2}{The base derivative}
Consider $g(a)=f(a,y)-\sum_i\sigma_i f(a,z_i)$. We have
$g(a)\ge-\delta$, $g(a_0)\le\eta$ and
$[Dg]_{C^{0,\alpha}}\le2L_a$. If $Dg(a_0)\ne0$, choose a unit vector
$v$ in its direction of steepest decrease. Integration along $v$ yields
\[
 -\delta\le g(a_0+rv)\le\eta-r\norm{Dg(a_0)}
                +2L_a r^{1+\alpha}/(1+\alpha).
\]
If $Dg(a_0)=0$, the resulting bound is automatic. Hence
\[
 \begin{aligned}
 \norm{D_a f(a_0,y)}
 &\le (1-\lambda)\norm p+\lambda G+\norm{Dg(a_0)}\\
 &\le \norm p+Gq/\rho+E/r+2L_a r^\alpha/(1+\alpha).
 \end{aligned}
\]
\step{3}{The fiber derivative}
If $D_y f(a_0,y)\ne0$, choose the unit vector $w$ in the direction
of this gradient. Then
\[
 E\ge f(a_0,y+qw)-f(a_0,y)
 \ge q\norm{D_y f(a_0,y)}-L_yq^{1+\alpha}/(1+\alpha).
\]
This proves \eqref{nfib:eq:fiber}, which is immediate if the fiber gradient vanishes.
Bounding the full gradient norm by the sum of the two partial gradient norms and substituting the stated radii in \eqref{nfib:eq:base} and \eqref{nfib:eq:fiber}, we obtain \eqref{nfib:eq:rate}.
\end{proof}

\begin{rem}\label{nfib:rem:clear}
If $\overline B_q(y_i)\subset K$ for each chosen $y_i$, one may use their
convex combination directly and omit $Gq/\rho$. For $\alpha=1$, if
$r=\sqrt{E/L_a}$ and $q=\sqrt{2E/L_y}$ are admissible, the respective errors are
$2\sqrt{L_aE}$ and $\sqrt{2L_yE}$ in addition to the term $Gq/\rho$.
The unoptimized form is useful when the available radii shrink.
\end{rem}

The following estimate shows how a test involving only the envelope
produces the required combination.
\begin{cor}\label{nfib:cor:oracle}
Assume \eqref{nfib:eq:basehold}. Let $B$ bound $\norm{D_af}$ on
$\overline B_R(a_0)\times K$. Such a bound exists by continuity
and compactness. Fix $0<t\le R$ and $\gamma\ge0$. If
$\Psi(a_0+tv)\ge\Psi(a_0)-\gamma$ for every unit vector $v\in A$, then
\[
 m_{\gamma+Bt}(a_0)
       \le\gamma/t+L_a t^\alpha/(1+\alpha).
\]
\end{cor}
\begin{proof}
If $A=\{0\}$, then $m_{\gamma+Bt}(a_0)=0$. Otherwise fix a unit
vector $v$ and choose a maximizer $y_v$ at $a_0+tv$. Since $\norm{D_af}\le B$,
\[
 f(a_0,y_v)\ge \Psi(a_0+tv)-Bt\ge\Psi(a_0)-\gamma-Bt.
\]
Thus $y_v\in M_{\gamma+Bt}(a_0)$. By \eqref{nfib:eq:basehold},
\[
 -\gamma\le f(a_0+tv,y_v)-f(a_0,y_v)
 \le tD_af(a_0,y_v)[v]+\frac{L_a}{1+\alpha}t^{1+\alpha}.
\]
It follows that $D_af(a_0,y_v)[v]\ge-\gamma/t-L_at^\alpha/(1+\alpha)$. Let $p$ be the point of $\mathcal G_{\gamma+Bt}(a_0)$ closest to zero.
If $\norm p$ exceeded the claimed bound, choose $v=-p/\norm p$. By the projection inequality,
$\langle z-p,p\rangle\ge0$ for every $z$ in this convex hull, so $D_af(a_0,y_v)[v]\le-\norm p$.
This contradicts the estimate just obtained.
\end{proof}

\subsubsection{Two-point inequalities and the number of gradients}\label{nfib:sec:binary}
A two-point version of \eqref{nfib:eq:jensen} suffices. The number of
gradients needed for an approximate convex combination can be chosen
independently of the dimension.
\begin{prop}\label{nfib:prop:binary}
Suppose \eqref{nfib:eq:jensen} holds for two arbitrary points of $K$ and
all weights with deficit $d\ge0$. Assume the H\"older bounds
\eqref{nfib:eq:basehold} and \eqref{nfib:eq:fibhold} and the
conditions on $y_*$ in Theorem~\ref{nfib:thm:lift}.
Let $B$ bound $\norm{D_af(a_0,\cdot)}$ on the compact set $M_\eta(a_0)$.
For every integer $m\ge1$, the conclusions of that theorem
hold with
\begin{equation}\label{nfib:eq:binary}
 E=\eta+d\lceil\log_2(m+1)\rceil,\qquad
 \norm p\ \text{replaced by}\ m_\eta(a_0)+B/\sqrt m,
\end{equation}
provided $E>0$. Alternatively one may take $m=\dim A+1$ and omit the
sampling error.
\end{prop}
\begin{proof}
The two-point inequality implies \eqref{nfib:eq:jensen} for any combination of $k$ points with deficit at most
$d\lceil\log_2 k\rceil$. Indeed, discard zero weights, split the remaining points into two groups
whose sizes differ by at most one, normalize the weights in each group by
their sum, and apply the two-point bound to the two barycenters.
The claim follows by induction on $k$, since the deficits of the two groups enter with weights summing to one
and $\lceil\log_2\lceil k/2\rceil\rceil=\lceil\log_2 k\rceil-1$ for $k\ge2$.

Represent a point of least norm in $\mathcal G_\eta(a_0)$ by a finite
distribution on near-active gradients, and let $P_1,\ldots,P_m$ be independent
draws with that distribution and mean $p_0$. Then
\[
 \mathbb E\left\|\frac1m\sum_{j=1}^m P_j-p_0\right\|^2
 =\frac1m\mathbb E\norm{P_1-p_0}^2\le B^2/m .
\]
One sample realizes the indicated bound. The proof of
Theorem~\ref{nfib:thm:lift} for this sample uses at most $m+1$ points
including $y_*$. For the alternative take an exact representation
by Carath\'eodory's theorem.
\end{proof}
For fixed $\alpha$, uniformly bounded constants and radii bounded
away from zero, set
$u=d+\eta\in(0,1/2)$, $\beta=\alpha/(1+\alpha)$ and
$m=\lceil u^{-2\beta}\rceil$. The error above $m_\eta(a_0)$ is then
$O((u\log(2/u))^\beta)$ as $u\downarrow0$, independently of the
dimension. Indeed, $m^{-1/2}\le u^\beta$ and
$E=O(u\log(2/u))$ in \eqref{nfib:eq:binary}. With fixed positive upper bounds for the H\"older constants,
the radii used in \eqref{nfib:eq:rate} are admissible for small $u$, and
$1/(1+\alpha)\ge\beta$.

A different sufficient condition for the full inequality is concavity of
$y\mapsto f(a,y)-\kappa\norm y^2/2$, for $\kappa\ge0$. The deficit
is bounded by $\kappa\sum_i\theta_i\norm{y_i-\bar y}^2/2$ where
$\bar y=\sum_i\theta_i y_i$. The identity
$\sum_i\theta_i\norm{y_i-\bar y}^2
=\sum_{i,j}\theta_i\theta_j\norm{y_i-y_j}^2/2$
shows that $\kappa(\operatorname{diam}K)^2/4$ is an admissible deficit.

\subsection{Weighted transfer from a fiber to the full level space}\label{nfib:sec:nested}
\subsubsection{Polar coordinates and regular constraints}
Let $X$ be a finite-dimensional Hilbert level with its given norm and fix an orthogonal splitting $X=E^0\oplus E^+\oplus E^-$. Write
\[
 u=c+te+y,\qquad e\in S(E^+),\quad t>0,\quad c\in E^0,\quad y\in E^- .
\]
With $f(c,e;t,y)=J(u)$ the base is $(c,e)$ and the fiber is $(t,y)$.
Use the chart $v\mapsto(e+v)/\norm{e+v}$ on $e^\perp\cap E^+$,
whose derivative at zero is the inclusion. At its center,
\begin{equation}\label{nfib:eq:polar}
 \norm{J'(u)}^2=\norm{D_cf}^2+t^{-2}\norm{D_e f}^2+
                   \abs{\partial_t f}^2+\norm{D_yf}^2 .
\end{equation}
Indeed the four derivatives test mutually orthogonal summands,
and $D_e f[v]=tJ'(u)[v]$. The estimates for the base apply in
this chart, with the actual chart constants in \eqref{nfib:eq:basehold}.

When $E^0=\{0\}$, vanishing of the fiber derivatives is equivalent to
$J'(u)[u]=0$ and $J'(u)|_{E^-}=0$ with $u^+\ne0$. These are
the generalized Nehari conditions. If $c$ is free, the radial
condition instead tests $u-c$ after the negative directions have
been tested. For $t=0$ one must work in Cartesian coordinates
and retain the entire positive derivative. A maximization in negative
variables alone is an ordinary saddle reduction.

For comparison, let $V(u)$ be a $C^1$ family of linear maps
$\R^\ell\to X$ and put $\Phi(u)=V(u)^* \nabla J(u)$ for $J\in C^2$.
If $D\Phi\,V$ is invertible, set $T=(D\Phi\,V)^{-1}D\Phi$.
Then $I-VT$ maps into $\ker D\Phi$. Splitting each test vector $w$ as $(I-VT)w+VTw$ and using $J'(u)[VTw]=\langle\Phi(u),Tw\rangle$, we obtain
\[
 \norm{J'(u)}\le \norm{I-VT}\,\norm{J'(u)|_{\ker D\Phi}}
                       +\norm T\,\norm{\Phi(u)} .
\]
The derivative $D\Phi$ includes the variation of $V$. If $D\Phi\,V$ is singular at a degenerate
maximum, we can still use \eqref{nfib:eq:polar} together with
Theorem~\ref{nfib:thm:lift}, provided the hypotheses of that theorem hold.

\subsubsection{Nested levels}
On each finite-dimensional level use the orthogonal decomposition
$X_n=E_n^0\oplus E_n^+\oplus E_n^-$ and the coordinates above.
Write $a_n=(c_n,e_n)$ for the base point, represented by $(c_n,0)$
in the chart centered at $e_n$. We may first split $E_n^-=Y_n\oplus W_n$
orthogonally and maximize over $W_n$ along a $C^1$ graph
$z=\zeta_n(a,t,y)$ of interior maximizers, where $y\in Y_n$.
If no variable is eliminated, take $Y_n=E_n^-$, $W_n=\{0\}$ and $\zeta_n=0$.
Fix a compact convex set $K_n\subset(0,\infty)\times Y_n$ with nonempty
interior, independent of $a$ in the chart. All represented points
are assumed to lie in $U_n$. Let $f_n$ be the resulting function
of $a$ and $(t,y)$, and put $\Psi_n(a)=\max_{(t,y)\in K_n}f_n(a,t,y)$.

\Needspace{8\baselineskip}
\begin{thm}\label{nfib:thm:transfer}
\resultmark{Weighted transfer from several maximizers}
For each $n$ assume one of the following alternatives at $a_n$.
\begin{enumerate}[label=\textup{(\roman*)}]
\item Under the hypotheses of Proposition~\ref{nfib:prop:exact}, put
$b_n=m_0(a_n)$, $d_n=\varepsilon_n=0$.
\item Under the hypotheses of Theorem~\ref{nfib:thm:lift}, put $\varepsilon_n=\eta_n+\delta_n$ and take $b_n,d_n$ to be the right sides of \eqref{nfib:eq:base} and \eqref{nfib:eq:fiber}, respectively.
\item Under the two-point hypotheses of Proposition~\ref{nfib:prop:binary}, use the same bounds with the replacements in \eqref{nfib:eq:binary} and take $\varepsilon_n$ to be the resulting $E$ at level $n$.
\end{enumerate}
Here the fiber derivative is taken with respect to $(t,y)\in\R\times Y_n$.
There are $(t_n,y_n)\in K_n$ such that the points
$u_n=c_n+t_ne_n+y_n+\zeta_n(a_n,t_n,y_n)$ satisfy
\begin{equation}\label{nfib:eq:fulltransfer}
 0\le\Psi_n(a_n)-J_n(u_n)\le\varepsilon_n,\qquad
 \mu_n(u_n)^2\le\max\{1,t_n^{-2}\} b_n^2+d_n^2 .
\end{equation}
If $u_n\in C_n$, $\Psi_n(a_n)\to\ell$, $\varepsilon_n\to0$ and
\[
 Q_n(u_n)\big(\max\{1,t_n^{-1}\}b_n+d_n\big)\to0 ,
\]
then $J_n(u_n)\to\ell$ and $Q_n(u_n)\mu_n(u_n)\to0$. In this test
$t_n$ can be replaced by $\min_{(t,y)\in K_n}t>0$ and $Q_n(u_n)$
by any upper bound for the weight on the part of the chosen fiber contained in $C_n$.
\end{thm}
\begin{proof}
In case \textup{(i)} choose the exact maximizer attaining the least
base derivative norm. In case \textup{(ii)} use the point selected
in Theorem~\ref{nfib:thm:lift}. In case \textup{(iii)} apply Proposition~\ref{nfib:prop:binary} with the chosen sample size. Denote the unreduced function by $f$.
At $z=\zeta_n(a,t,y)$, stationarity and the chain rule imply
\[
 D_z f=0,\qquad
 D[f(\cdot,\zeta_n(\cdot))]=D_{(a,t,y)} f+D_zf\,D\zeta_n=D_{(a,t,y)} f .
\]
Restoring $z$ therefore leaves the gradient norm unchanged. Substituting the bounds on the base and fiber derivatives in \eqref{nfib:eq:polar},
we obtain \eqref{nfib:eq:fulltransfer}. Consequently,
\[
 |J_n(u_n)-\ell|\le|\Psi_n(a_n)-\ell|+\varepsilon_n,\qquad
 Q_n(u_n)\mu_n(u_n)
 \le Q_n(u_n)\big(\max\{1,t_n^{-1}\}b_n+d_n\big).
\]
Both right sides tend to zero under the stated assumptions.
\end{proof}

\begin{cor}\label{nfib:ne:lifting}
Assume the bounds and limits of Theorem~\ref{nfib:thm:transfer}
and Assumptions~\ref{ass:structure-abstract-weighted-regions} and~\ref{ass:limit-framework}. Suppose
$u_n\in\Omega_n\subset C_n$ and that the control conditions of
Definition~\ref{def:weight} and $(\PS)_\ell^Q(\{\Omega_n\})$ hold on
these regions.
Then for some $n_j\to\infty$ and $u\in U_\infty$,
\[
 j_{n_j}u_{n_j}\longrightarrow u\quad\text{in } Z,\qquad
 D_\infty J(u)[\varphi]=0\quad(\varphi\in X_{\mathrm{alg}}).
\]
Under compatibility of values $J_\infty(u)=\ell$.
\end{cor}
\begin{proof}
By Theorem~\ref{nfib:thm:transfer} and Lemma~\ref{lem:weight-controls-all},
\[
 \Theta_n(u_n)\le3Q_n(u_n)
 \big(\max\{1,t_n^{-1}\}b_n+d_n\big)\longrightarrow0 .
\]
Since $J_n(u_n)\to\ell$ and $u_n\in\Omega_n$, these points form
a weighted PS sequence at $\ell$ in the prescribed regions.
The local condition of Definition~\ref{def:local-PSQ} and
Assumption~\ref{ass:limit-framework} yield the conclusion by
Theorem~\ref{thm:weighted-PS-compactness}\textup{(i)}.
\end{proof}

For comparison, relative compactness of this particular sequence
in $Z$ suffices if $J\in C^1$ near its cluster points,
$X_{\rm alg}$ is dense in $Z$, and along every subsequence
$j_{n_j}u_{n_j}\to u$ there holds
\[
 J_{n_j}(u_{n_j})\to J(u),\qquad
 J'_{n_j}(u_{n_j})[i_{k,n_j}v]\to J'(u)[j_kv]
 \quad(v\in X_k,\ k\ge1).
\]
Indeed,
\[
 |J'(u)[j_kv]|\le
 \limsup_j\mu_{n_j}(u_{n_j})\norm{v}_k=0 .
\]
Hence $J(u)=\ell$, and $J'(u)=0$ by density of $X_{\rm alg}$.
This argument uses only the selected points. To verify
Definition~\ref{def:local-PSQ} on the prescribed regions, one needs
finite coverings for $F_m(\ell;\Omega)$ and a bound on $(T_n)$
along every weighted PS sequence at $\ell$ in these regions.
\endgroup

\section*{Concluding remarks}
\addcontentsline{toc}{section}{Concluding remarks}
The three companion papers discussed in Section~\ref{subsec:motivation}
use different estimates to pass to the limit. In the $N$-body
problem we fix the frequency and the constants in the estimates
before increasing the Fourier cutoff $m$. The weight absorbs a
factor that grows exponentially with $m$. An a priori estimate
in terms of the projected residual bounds
\[
 T_m(v)=\sum_k e^{s|k|}(1+|k|)^q|v_k|
\]
along every weighted PS sequence in the prescribed balls, for a
fixed $s>0$. We set $T_m=+\infty$ outside these balls. If $T_m(v)\le A$,
the projection onto the modes $|k|\ge L$ satisfies
\[
 \|\Pi_{\{|k|\ge L\}}v\|_{H^q}\le A e^{-sL}.
\]
The remaining modes range over a bounded set in a finite-dimensional
space. These estimates verify Definition~\ref{def:tame} in the closed
subspace of $H^q$ where the angle component has mean zero.
The bound along every weighted PS sequence now yields the finite
coverings by the sufficient condition following
Definition~\ref{def:local-PSQ}.

The selected points have bounded action values. We pass to a
subsequence along which these values converge to $c$. By compatibility
of the actions and their first variations,
Theorem~\ref{thm:weighted-PS-compactness}\textup{(i)} yields a further
subsequence converging strongly in $H^q$ to a point of action $c$.
The first variation vanishes on all trigonometric polynomials
whose angle component has mean zero. Invariance of the unrestricted
action under translations of the torus parameter supplies the missing
equations for constant angle variations. Uniqueness in the prescribed
ball with the phase fixed identifies all subsequential limits.
Since the argument applies to every subsequence, the entire sequence
converges in $H^q$.

For the elliptic equation, comparison of successive approximate
minimizers makes the increments summable in a fixed analytic norm,
so the entire sequence converges. In the Klein--Gordon chain, weighted
compactness yields the periodic component of a breather. Spatially
localized modes supply the remaining frequencies.

Theorem~\ref{fr:endpoint} distinguishes two ways of controlling
almost critical points. Under its hypotheses, the condition
$\liminf_{n\to\infty}Q_n/a_n>0$ characterizes finite coverings
at each radius, with $m$ allowed to depend on the radius. This
is precisely the threshold for subsequential compactness at $c$.
If \eqref{fr:fixed-sublevels} holds at each fixed level, the
stronger condition $Q_n/a_n\to\infty$ characterizes the existence
of a common compactness control at $c$ on $\{\Omega_n\}$.

For coalescing minimax values the gap $g_n$ also restricts the
growth of the weights. By Corollary~\ref{fr:weight-gap}, if we can
meet the first threshold with $Q_ng_n\to0$, we can meet the second
with the same gaps. In the setting of
Proposition~\ref{prop:fixed-band-level-gap}, either choice permits
$\varepsilon_n\ge g_n$ with $Q_n\varepsilon_n\to0$.
Under the hypotheses of Lemma~\ref{lem:topological-multiplicity-contradiction},
the resulting deformation moves points by $o(1)$ in $Z$ and the
part of each nearly optimal set within distance $2\rho$ of
$K_c^\infty$ has index at least $r+1$ whenever both intersections
in that lemma are admissible. This estimate holds for every fixed
$\rho>0$ and all sufficiently large $n$.

\Needspace{6\baselineskip}
\phantomsection

\end{document}